\documentclass[11pt,a4paper]{article}

\usepackage[margin=1in]{geometry}
\usepackage[T1]{fontenc}
\usepackage{lmodern}
\usepackage{microtype}

\usepackage{amsmath,amssymb,amsthm,mathtools}
\usepackage{array}
\usepackage{tikz}
\usepackage[numbers,sort&compress]{natbib}
\usepackage[hidelinks,bookmarksnumbered]{hyperref}
\usepackage{bookmark}

\hypersetup{
  pdftitle={Risk and bias of least squares in convex and Lipschitz regression},
  pdfauthor={Xingzhou Wang}
}

\allowdisplaybreaks[2]

\newcommand{\E}{\mathbb E}
\newcommand{\PP}{\mathbb P}
\newcommand{\R}{\mathbb R}
\newcommand{\N}{\mathbb N}
\newcommand{\Z}{\mathbb Z}
\newcommand{\F}{\mathcal F}
\newcommand{\G}{\mathcal G}
\newcommand{\B}{\mathcal B}
\newcommand{\X}{\mathcal X}
\newcommand{\M}{\mathfrak M}

\newcommand{\ind}{\mathbf 1}
\newcommand{\Lip}{\operatorname{Lip}}
\newcommand{\dist}{\operatorname{dist}}
\newcommand{\diam}{\operatorname{diam}}
\newcommand{\osc}{\operatorname{osc}}
\newcommand{\Var}{\operatorname{Var}}
\newcommand{\sgn}{\operatorname{sgn}}
\newcommand{\Bias}{\mathfrak b}

\newcommand{\avg}[2]{(#1)_{#2}}
\newcommand{\ip}[2]{\langle #1,#2\rangle_n}
\newcommand{\up}[1]{\lceil #1\rceil_{\!2}}
\newcommand{\step}[1]{\par\smallskip\noindent\textit{#1.}\enspace\ignorespaces}
\newcommand{\arx}[1]{\href{https://arxiv.org/abs/#1}{arXiv:#1}}

\numberwithin{equation}{section}

\newtheorem{theorem}{Theorem}
\newtheorem{proposition}{Proposition}
\newtheorem{lemma}{Lemma}
\newtheorem{corollary}{Corollary}

\title{Risk and bias of least squares\\
       in convex and Lipschitz regression}

\author{Xingzhou Wang\\
  \normalsize Department of Statistics, North Carolina State University\\
  \normalsize\texttt{xwang268@ncsu.edu}}

\date{}

\begin{document}

\maketitle

\begin{abstract}
We study least squares under Gaussian errors and random design
with density $0<p_-\le p\le p_+<\infty$.
Consider $L$-Lipschitz regression on $[0,1]^d$ ($m=1$) and
convex regression ($m=2$) with bounded slopes on convex bodies
(with or without a value bound) or bounded values alone on polytopes.
The minimax squared prediction risk has order $q_m=n^{-2m/(d+2m)}$.
The worst-case least squares risk $\sup_f R_n(f)$ has order
$q_m$, $\sqrt{(\log n)/n}$ and $n^{-m/d}$ for $d<2m$, $d=2m$
and $d>2m$, respectively.
For $d\ge2m$, at suitable $f_n$ all minimizers incur loss
of this order with high probability.
For the convex classes above, both rates also hold on every
fixed interior convex body, where piecewise affine $f_n$
attain the worst-case order in squared bias for $d\ge4$.
In Lipschitz regression, projecting bin means under the same
constraint attains $q_1$ for all $d$.
For each $d\ge2$, we construct a fixed $f(x)=g(x_1)$ with
$\limsup_{n\to\infty}R_n(f)/q_1=\infty$.
For $f_0(x)=Lx_1$, we obtain sharp risk and squared bias rates
in all dimensions, with $R_n(f_0)/q_1\to\infty$ exactly for $d\ge6$.
A uniform $O(q_1)$ pointwise variance bound implies that squared
bias is asymptotic to risk whenever $q_1=o(R_n(f))$.


\end{abstract}

\section{Introduction}\label{intro}

One attraction of shape constraints in nonparametric regression
is that they can reduce the need for tuning \cite{sam}.
We study least squares estimation under convexity constraints
and under a prescribed Lipschitz bound $L$.
In either setting, minimizing the residual sum of squares over
the specified function class requires no choice of bandwidth.
We determine in which dimensions least squares attains the
minimax rate under squared prediction loss and quantify the
extent of its suboptimality in the remaining dimensions.
We also examine the contribution of squared bias to prediction
risk at specific regression functions.

In both models the fitted values are unique, although
predictions away from the design points need not be.
Given observations $(X_i,Y_i)_{i=1}^n$, the fitted values
$\widehat z$ in Lipschitz regression solve the quadratic
program
\begin{equation}\label{qp}
 \min_{z\in\R^n}\sum_{i=1}^n(Y_i-z_i)^2
 \qquad\text{subject to}\qquad
 |z_i-z_j|\le L|X_i-X_j|
 \quad(1\le i,j\le n).
\end{equation}
One $L$-Lipschitz extension is
$x\mapsto\min_{1\le i\le n}\{\widehat z_i+L|x-X_i|\}$
\cite{mcshane}.
Under convexity alone, the constraints in \eqref{qp}
are replaced by
\[
 z_i+p_i^\top(X_j-X_i)\le z_j,\qquad 1\le i,j\le n,
\]
for some $p_1,\ldots,p_n\in\R^d$
\cite[Lemmas 2.2 and 2.5]{ss}.
Section~\ref{projection} gives the additional constraints
imposed by bounds on slopes or function values.

Let $P$ denote the design distribution and $f$ the
regression function. For a measurable subset $A$ of the
design domain, we consider the prediction risk
\[
 R_n(f;A)=\E_f\!\left[\int_A
 \{\widehat f_n(x)-f(x)\}^2\,dP(x)\right],
\]
where the expectation is over both the design and the
noise. The least squares fit $\widehat f_n$ uses all
$n$ observations, including those with $X_i\notin A$.
We compare its worst-case risk over each function class
with the minimax risk under the same loss.

\step{Interior risk in convex regression}
Under convexity alone, the least squares estimator can
have large subgradients at the boundary of the design
domain $D$ \cite{liao}. For $d\ge5$ and uniform random
design, Kur, Gao, Guntuboyina and~Sen
\cite[extended version, Theorem~3.1 and Section~5.5]{kg}
showed that least squares fails to attain the minimax
rate in three convex regression models with bounds on
slopes, function values or both. They asked whether
this suboptimality persists away from the boundary.
For each of the three function classes $\mathcal F$
in Theorem~\ref{conv}, restricting the loss to any
fixed convex body $A\subset\operatorname{int}D$
changes neither the minimax rate nor the worst-case
rate of least squares.
On both $A$ and $D$, least squares fails to attain
the minimax rate if and only if $d\ge4$.
For each such $A$ and $d\ge4$, we construct a sequence
of piecewise affine convex functions $\mu_n\in\mathcal F$
such that, for every jointly measurable least squares
estimator $\widehat f_n$ over $\mathcal F$,
\[
 \int_A\{\E_{\mu_n}\widehat f_n(x)-\mu_n(x)\}^2\,dP(x)
 \asymp \sup_{f\in\mathcal F}R_n(f;D)
 \asymp
 \begin{cases}
  \sqrt{\log n/n},&d=4,\\
  n^{-2/d},&d\ge5.
 \end{cases}
\]

\step{Risk in Lipschitz regression}
Kur et al.\ \cite[extended version, Section~5.6]{kg}
also asked whether least squares attains the minimax
rate in every dimension under a Lipschitz constraint
alone. On $Q=[0,1]^d$, removing convexity while retaining
the Lipschitz bound lowers the critical dimension for
suboptimality from four to two. Write $\mathcal L_a$
for the class of $a$-Lipschitz functions on $Q$.
For least squares over $\mathcal L_L$, Theorem~\ref{lip}
gives, uniformly over $0\le\delta\le\delta_0$ for some
$\delta_0>0$,
\[
 \sup_{f\in\mathcal L_{(1-\delta)L}}R_n(f;Q)
 \asymp
 \begin{cases}
  n^{-2/3},&d=1,\\
  \sqrt{\log n/n},&d=2,\\
  n^{-1/d},&d\ge3.
 \end{cases}
\]
The minimax risk over $\mathcal L_{(1-\delta)L}$
has order $n^{-2/(d+2)}$ uniformly over the same
range of $\delta$.

How much of this suboptimality can occur at a single
fixed function? For each $d\ge2$, Proposition~\ref{fixed}
gives a fixed $f\in\mathcal L_L$ of the form $f(x)=g(x_1)$
such that
\[
 \limsup_{n\to\infty}n^{2/(d+2)}R_n(f;Q)=\infty.
\]
For $d\ge3$, one can choose $g$ with repeated changes
of slope so that the risk is within logarithmic factors
of the worst-case risk for all sufficiently large $n$.
At $f_0(x)=Lx_1$, fitting noise in the remaining
coordinates requires a local reduction in slope along
the first coordinate. Theorem~\ref{linear} determines
the order of the risk at $f_0$ in every dimension.
In particular,
\[
 R_n(f_0;Q)\asymp n^{-4/(3d-1)},\qquad d\ge4.
\]
The ratio of this risk to the minimax risk over
$\mathcal L_L$ diverges if and only if $d\ge6$.

\step{Why bias enters}
For a fixed fitting class, let $2\Phi(\mu)$ denote
the expected reduction in mean squared residuals
relative to predicting the true regression function
$\mu\in L^2(P)$. Write $P_n$ for the empirical
distribution of the design points. For deterministic
$v\in L^2(P)$ vanishing outside $A$,
Section~\ref{projection} gives
\[
 \Delta:=\Phi(\mu+v)-\Phi(\mu)
 \le \left.\frac{d}{dt}\Phi(\mu+tv)\right|_{t=0}
 =\E_\mu[P_n\{(\widehat f_n-\mu)v\}].
\]
We increase $\Phi$ by introducing curvature in an
interior cube (Section~\ref{interior}) or by locally
reducing the slope of $f_0$ (Section~\ref{lineproof}).
In both constructions, for jointly measurable fits,
replacing $P_n$ by $P$ changes the right-hand side
by $o(\Delta)$, giving
\[
 \int_A\{\E_\mu\widehat f_n(x)-\mu(x)\}^2\,dP(x)
 \ge (1-o(1))\frac{\Delta^2}{\|v\|_{L^2(P)}^2}.
\]

For Lipschitz regression, a leave-one-out argument in Section~\ref{proofvar} bounds the pointwise variance,
accounting for randomness in both the design and the noise. For $d\ge6$, the integrated squared bias at $f_0$ is asymptotically equivalent to $R_n(f_0;Q)$.

\subsection{Relation to earlier work}
Birg\'e and Massart \cite[Theorem~4]{bm} constructed
nonconvex classes of regression functions on which
least squares fails to attain the minimax rate.
Divergence of the entropy integral alone does not
determine whether least squares attains the minimax
rate \cite{krg,han}. For convex, uniformly bounded
function classes under random design, Kur and Rakhlin
\cite[full version, Theorem~3.1]{kr} obtained risk
lower bounds in terms of local and global Gaussian
complexities.

For the three convex regression models in
Theorem~\ref{conv}, the full-domain minimax risk under
uniform random design has order $n^{-4/(d+4)}$.
The corresponding worst-case rates of least squares
were known up to logarithmic factors
\cite[extended version, Tables~2 and~5]{kg}.
With a common bound on function values, each of the
three classes has $L^2(P)$ metric entropy of order
$\varepsilon^{-d/2}$ \cite{bron,gw}. The corresponding
entropy integral diverges precisely when $d\ge4$.

For least squares over uniformly bounded convex
functions on a polytope, Han and Wellner
\cite[Theorem~3.6 and Remark~3.7]{hw} obtained
worst-case risk upper bounds of order $n^{-1/2}\log n$
for $d=4$ and $n^{-2/d}$ for $d\ge5$. They left open
whether a logarithmic factor is necessary in dimension
four. Theorem~\ref{conv} shows that the sharp factor
is $\sqrt{\log n}$. For $d\ge5$, Kur et al.\
\cite[extended version, Theorem~3.1]{kg} established
a lower bound of order $n^{-2/d}(\log n)^{-4(d+1)/d}$
under their assumptions on the domain and the function
class. We obtain a matching lower bound of order
$n^{-2/d}$ even when the loss is restricted to a
fixed interior convex body.

Following Kur et al.\
\cite[extended version, Lemma~3.2]{kg}, we use a
piecewise affine convex approximation $\mu$ to a
quadratic function. We construct $\mu$ as the pointwise
maximum of tangent planes to the quadratic at the
points of a regular grid. For a prescribed interior
cube $A$, we add tangent planes at all points of a
smaller cube $U\subset\operatorname{int}A$. The resulting
convex function $\nu$ agrees with the quadratic on $U$
and, for a sufficiently fine grid, with $\mu$ on
$D\setminus A$.

For fixed $d\ge5$ and a known design density bounded
above and away from zero, Kur and Putterman
\cite[revised version, Theorems~2 and~3]{kp} give
polynomial-time estimators attaining the minimax rate
up to logarithmic factors for Lipschitz convex functions
on convex bodies and bounded convex functions on
polytopes.

Schmidt-Hieber and Zamolodtchikov \cite{sz} established
local convergence rates for least squares in univariate
Lipschitz regression. For $d\ge2$ and each fixed
$0<\delta\le\delta_0$, the risk upper bound in
Theorem~\ref{lip}, with a constant allowed to depend
on $\delta$, follows from Peng's sup-norm bound
\cite[Corollary~1]{peng} by squaring and using
$\|\widehat f_n-f\|_\infty\le|\bar\xi|+2L\sqrt d$
on the exceptional event, where $\bar\xi$ is the
sample mean of the errors. For the full class
$\mathcal L_L$, Peng's local multiplier bound
\cite[Lemma~2]{peng} yields \eqref{noise} for $m=1$
after treating the constant term separately.

For $d\ge3$, Peng \cite[Theorem~3 and Appendix~B.4]{peng}
used triangular waves to establish a sup-norm lower
bound of order $n^{-1/(2d)}$. This alone does not
give a prediction risk lower bound of order $n^{-1/d}$,
since a Lipschitz error of height $a$ can have squared
$L^2(P)$ norm of order $a^{d+2}$. In
Section~\ref{waveproof}, we use the inequality
\[
 |v(t,y)-v(s,y)|^3
 \le 128L\int_s^t v(u,y)^2\,du,
 \qquad v=\widehat f_n-f,
\]
on each half-period $[s,t]$ of the wave, with
$y=(x_2,\ldots,x_d)$. This allows us to adapt Peng's
gradient energy and Gaussian process bounds
\cite[(B.33)--(B.34)]{peng} to integrated squared
error. We also adapt the local tent construction
in \cite[(B.39)]{peng}.

In dimension two, we combine perturbations across
scales while preserving the Lipschitz constraint.
The resulting rate $\sqrt{\log n/n}$ also arises
in the minimum average matching distance between
two independent uniform samples on the unit square
\cite{akt,bl}. To obtain the fixed-function results,
we place waves of different periods on disjoint slabs
and compare fits that agree outside a slab selected
according to $n$.

Bal\'azs \cite[Theorem~1]{bal} obtained a near-minimax
risk bound for a regularized delta-convex estimator.
With $L$ specified, Section~\ref{gridfit} shows that
projecting bin means onto the Lipschitz constraints
at the bin centers and extending the fitted values
attains the minimax rate in every dimension.

Chatterjee \cite{chat} and Kur, Rakhlin and Guntuboyina
\cite{krg} used localized Gaussian processes to study
the norm of the least squares error. Comparing
$\Phi(\mu+v)$ with $\Phi(\mu)$ gives a lower bound
on the expected empirical inner product
$\E_\mu P_n\{(\widehat f_n-\mu)v\}$.
Kur, Putterman and Rakhlin
\cite[revised version, Theorems~1, 3 and~5]{var}
obtained integrated variance bounds under fixed and
random designs and identified conditions under which
suboptimality is due to bias. For Lipschitz least
squares with a free intercept, Theorem~\ref{variance}
bounds $\Var_f\{\widehat f_n(x)\}$ at each $x\in Q$,
accounting for randomness in both the design and
the noise.

\section{Prediction risk and bias}\label{results}

Let $\X\subset\R^d$ be a convex body, that is, a compact
convex set with nonempty interior. We observe
$(X_i,Y_i)_{i=1}^n$ satisfying
\begin{equation}\label{model}
 \begin{gathered}
 Y_i=f(X_i)+\xi_i,\qquad i=1,\ldots,n,\\
 X=(X_i)_{i=1}^n\sim P^{\otimes n},\qquad
 \xi=(\xi_i)_{i=1}^n\sim N(0,\sigma^2 I_n),\qquad
 X\perp\xi,\quad \sigma>0,\\
 P(dx)=p(x)\ind_{\X}(x)\,dx,\qquad
 0<p_-\le p(x)\le p_+<\infty
 \quad\text{for Lebesgue-a.e. }x\in\X.
 \end{gathered}
\end{equation}
Unless otherwise stated, the density bounds in
\eqref{model} apply to both regression problems.
Kur et al.\ \cite[extended version, Section~5.3]{kg}
note that their results for convex regression under
uniform random design extend to densities satisfying
these bounds.

Let $P_n=n^{-1}\sum_{i=1}^n\delta_{X_i}$ denote the
empirical distribution of the design points. For
$H\in\{P,P_n\}$, write $Hu=\int u\,dH$ whenever the
integral is defined. For measurable $A\subseteq\X$, set
\[
 \|u\|_{H,A}^2=H(\ind_A|u|^2),\qquad
 \|u\|_{2,A}^2=\int_A|u(x)|^2\,dx.
\]
For $a,b\in\R^n$, define
\[
 \ip{a}{b}=n^{-1}a^\top b,\qquad
 \|a\|_n^2=\ip{a}{a}.
\]
In empirical inner products and norms, we identify a
function $u$ with its vector of evaluations
$u(X)=(u(X_1),\ldots,u(X_n))^\top$.
We write $n$ in place of $P_n$ in subscripts and omit
$A$ when $A=\X$. The notation $|\cdot|$ denotes the
Euclidean norm, Lebesgue measure or cardinality,
as appropriate.

Let $\widehat f_n$ be a least squares estimator over $\F$, so that
\[
 \widehat f_n\in\M_n
 :=\operatorname*{arg\,min}_{g\in\F}\|Y-g(X)\|_n^2.
\]
For $f\in\G\subseteq\F$, define the prediction risk and integrated
squared bias at $f$ and the worst-case and minimax risks over $\G$ by
\begin{equation}\label{riskdef}
 \begin{aligned}
 R_n(f;A)&=\E_f\|\widehat f_n-f\|_{P,A}^2,
 &\Bias_n(f;A)&=\|\E_f\widehat f_n-f\|_{P,A}^2,\\
 R_n(\G;A)&=\sup_{f\in\G}R_n(f;A),
 &M_n(\G;A)&=\inf_{\widetilde f}\sup_{f\in\G}
   \E_f\|\widetilde f-f\|_{P,A}^2.
 \end{aligned}
\end{equation}
Here $\E_f$ denotes expectation under the joint law $\PP_f$ of
$(X,Y)$ in \eqref{model}, averaging over both design and noise.
The infimum is over all measurable estimators based on $(X,Y)$,
with no restriction to $\F$.

The risk bounds hold for any rule selecting $\widehat f_n\in\M_n$
provided that $\|\widehat f_n-f\|_{P,A}^2$ is measurable under $\PP_f$
for each $f$ under consideration. For bias and variance results,
we require $\widehat f_n(x)$ to be jointly measurable in $(X,Y)$
and $x$ with respect to the product of the Borel $\sigma$-fields
completed separately under $\PP_f$ and $P$, respectively.
For each class $\F$ considered in Theorems~\ref{conv}
and~\ref{lip}, Appendix~\ref{meas} constructs a jointly
measurable selection from $\M_n$. For the classes and
regions in \eqref{C} and \eqref{L}, it also proves
$M_n(\G;A)\le R_n(\G;A)$ for any fixed selection rule
whose loss is measurable under $\PP_f$ for every
$f\in\G$.

On a probability space $(\Omega,\mathcal A,\PP)$, we write
$\PP_*(E)=\sup\{\PP(B):B\in\mathcal A,\ B\subseteq E\}$
for the inner probability of $E\subseteq\Omega$.

We use the notation
\[
 \|g\|_{\infty,A}=\sup_{x\in A}|g(x)|,\qquad
 \osc_A g=\sup_{x,y\in A}|g(x)-g(y)|,\qquad
 t_+=\max\{t,0\}.
\]
All logarithms are natural unless otherwise specified.
Throughout, we set $a_n=\log(en)$.

For nonnegative sequences $(s_n)$ and $(t_n)$, we write
$s_n\lesssim t_n$ (equivalently, $t_n\gtrsim s_n$)
if $s_n\le C t_n$ for some constant $C>0$ and all
sufficiently large $n$. We write $s_n\asymp t_n$ if
$s_n\lesssim t_n$ and $t_n\lesssim s_n$, and
$s_n\sim t_n$ if $t_n>0$ eventually and $s_n/t_n\to1$.
Unless otherwise stated, constants may depend on $d$,
the fixed domains, $p_-$, $p_+$, $\sigma$ and the bounds
defining the function classes, but not on $n$.

\subsection{Worst-case rates}

For a convex body $D\subseteq\R^d$, let $\mathcal C(D)$ denote
the class of real-valued convex functions on $D$.
For $L,B>0$, define
\[
 \begin{aligned}
 \mathcal L_L(D)
 &=\{g\colon D\to\R: |g(x)-g(y)|\le L|x-y|
     \text{ for all } x,y\in D\},\\
 \mathcal C_L(D)
 &=\mathcal C(D)\cap\mathcal L_L(D),\\
 \mathcal C^B(D)
 &=\{g\in\mathcal C(D):\|g\|_{\infty,D}\le B\},\\
 \mathcal C_L^B(D)
 &=\mathcal C_L(D)\cap\mathcal C^B(D).
 \end{aligned}
\]

Set $m=2$ for convex regression and $m=1$ for Lipschitz
regression. In the next two theorems, the minimax risk has
order $q_m$ and the worst-case risk of least squares has
order $b_m$, where
\begin{equation}\label{rates}
 q_m=n^{-2m/(d+2m)},\qquad
 b_m=
 \begin{cases}
 q_m,&d<2m,\\
 \sqrt{a_n/n},&d=2m,\\
 n^{-m/d},&d>2m.
 \end{cases}
\end{equation}
For $m=2$, we use Moreau envelopes with Lipschitz
gradients (see Appendix~\ref{moreau}) without assuming
that the convex functions themselves are differentiable.

\begin{theorem}\label{conv}
Suppose that \eqref{model} holds with $\X=D$, and fix a convex
body $D_0\subset\operatorname{int}D$.
Let $\F$ be either $\mathcal C_L(D)$ or $\mathcal C_L^B(D)$.
If $D$ is a polytope, we also allow $\F=\mathcal C^B(D)$.
Then
\begin{equation}\label{C}
 R_n(\F;D_0)\asymp R_n(\F)\asymp b_2,\qquad
 M_n(\F;D_0)\asymp M_n(\F)\asymp q_2.
\end{equation}
If $d\ge4$, there exists a deterministic sequence $(\mu_n)$
of piecewise affine functions in $\F$ such that
\[
 \Bias_n(\mu_n;D_0)\asymp b_2
\]
for every jointly measurable least squares estimator over $\F$.

Moreover, $M_n(\mathcal C^B(D);D_0)\asymp q_2$
for every convex body $D$.
\end{theorem}

For $\mathcal C^B(D)$, the full-domain rates depend on the
geometry of $D$. If $d\ge4$ and $P$ is uniform on a Euclidean
ball $D$, the minimax risk is of order $n^{-2/(d+1)}$
\cite[Theorems~2.3 and~2.5]{hw}, and least squares attains
this rate \cite[Theorem~2 and Remark~2]{kdr}.
Restricting the loss to any fixed convex body
$D_0\subset\operatorname{int}D$ gives the faster minimax
rate $n^{-4/(d+4)}$ by Theorem~\ref{conv}.

For Lipschitz regression, let $\X=Q=[0,1]^d$ and write
$\mathcal L_L=\mathcal L_L(Q)$.
For $0\le\delta<1$, set
$\G_\delta=\mathcal L_{(1-\delta)L}(Q)$.
We fit by least squares over $\F=\mathcal L_L$ with an
unrestricted intercept and evaluate the worst-case risk
over $\G_\delta$.

\begin{theorem}\label{lip}
Suppose that \eqref{model} holds with $\X=Q$.
There exists a constant $\delta_0\in(0,1/2)$ such that
\begin{equation}\label{L}
 R_n(\G_\delta)\asymp b_1,\qquad
 M_n(\G_\delta)\asymp q_1
\end{equation}
uniformly for $0\le\delta\le\delta_0$.
\end{theorem}

For the classes $\G$ and regions $A$ in \eqref{C}
and \eqref{L},
\[
 \frac{R_n(\G;A)}{M_n(\G;A)}
 \asymp\frac{b_m}{q_m}
 =
 \begin{cases}
 1,&d<2m,\\
 \sqrt{a_n},&d=2m,\\
 n^{m(d-2m)/[d(d+2m)]},&d>2m.
 \end{cases}
\]
Thus least squares attains the minimax rate if and only
if $d<2m$.

The minimax rates in both theorems remain unchanged if
we restrict the regression functions to be $C^\infty$
without imposing additional uniform bounds on their
derivatives. For comparison, under classical smoothness
assumptions of order $m$, Stone \cite[Theorem~1]{stone}
obtained the optimal $L^2$ convergence rate
$n^{-m/(d+2m)}=\sqrt{q_m}$.

\begin{corollary}\label{hp}
Suppose that $d\ge2m$. In the setting of \eqref{C}, take
$A_*=D_0$ and let $f_n=\mu_n$ be the piecewise affine
function constructed in Section~\ref{interior}.
In the setting of \eqref{L}, take $A_*=Q$ and let
$f_n=f_{n,\delta}\in\G_\delta$ be the triangular wave
constructed in Section~\ref{fixedproof}.

There exist constants $c,C>0$ and $n_0\in\N$, independent
of $\delta\in[0,\delta_0]$ in the Lipschitz case, such that
for all $n\ge n_0$,
\begin{equation}\label{HP}
 \PP_{f_n,*}\!\left\{
 c b_m\le\|g-f_n\|_{P,A_*}^2
 \le\|g-f_n\|_P^2\le C b_m
 \quad\text{for all }g\in\M_n
 \right\}
 \ge 1-Ce^{-cnb_m^2}.
\end{equation}
Moreover, for every deterministic $f\in\F$,
\[
 \PP_{f,*}\!\left\{
 \|g-f\|_P^2\le C b_m
 \quad\text{for all }g\in\M_n
 \right\}
 \ge 1-Ce^{-cnb_m^2}
\]
with the same constants.
\end{corollary}

Since $nb_m^2=a_n$ when $d=2m$ and
$nb_m^2=n^{1-2m/d}$ when $d>2m$, the event in
\eqref{HP} has inner probability tending to one.
On this event, the squared prediction loss at $f_n$
is of the same order as the corresponding worst-case
risk on both $A_*$ and $\X$, simultaneously for all
least squares minimizers.

\subsection{Risk at a fixed function}

The lower bounds in Corollary~\ref{hp} use regression
functions that vary with $n$. We now consider Lipschitz
regression at fixed functions of the form $f(x)=h(x_1)$.

\begin{proposition}
\label{fixed}
In the setting of Theorem~\ref{lip}, fix $d\ge2$ and
$\delta\in[0,\delta_0]$. There exists a fixed nonlinear
function $f_\circ\in\G_\delta$ depending only on $x_1$
such that
\begin{equation}\label{waves}
 \begin{aligned}
 d=2:\quad&
 \sqrt{n_k}\,R_{n_k}(f_\circ)\gtrsim k,
 \qquad n_k=\lceil e^{k^6}\rceil,\\
 d\ge3:\quad&
 R_n(f_\circ)\gtrsim\frac{n^{-1/d}}{(\log n)^2}.
 \end{aligned}
\end{equation}
In particular, when $d=2$,
$\limsup_{n\to\infty}\sqrt n\,R_n(f_\circ)=\infty$.

For $d\ge3$, there exists another such function
$f_+\in\G_\delta$ satisfying
\begin{equation}\label{plus}
 R_n(f_+)\gtrsim
 \frac{n^{-1/d}}{\log n\,(\log\log n)^2}.
\end{equation}

For each of these functions $f$, under any coupling
of the samples across $n$ with regression function $f$,
there is an event of probability one on which the
corresponding lower bounds in \eqref{waves} and
\eqref{plus} hold with $R_n(f)$ replaced by
$\inf_{g\in\M_n}\|g-f\|_P^2$.
\end{proposition}

\begin{theorem}\label{linear}
In the setting of Theorem~\ref{lip} with $\delta=0$,
let $f_0(x)=Lx_1$. Then
\begin{equation}\label{S}
 \begin{gathered}
 R_n(f_0)
 \asymp\E_{f_0}\|\widehat f_n-f_0\|_n^2
 \asymp\Bias_n(f_0)
 \asymp B_n,\\
 B_n=
 \begin{cases}
 a_n/n,&d=1,\\
 (a_n/n)^{3/4},&d=2,\\
 a_n/\sqrt n,&d=3,\\
 n^{-4/(3d-1)},&d\ge4.
 \end{cases}
 \end{gathered}
\end{equation}
\end{theorem}

Although $f_0$ depends only on $x_1$, we compare its risk
with the minimax risk over the full Lipschitz class
$\mathcal L_L$ on $Q$. By \eqref{L} and \eqref{S},
\[
 \frac{R_n(f_0)}{M_n(\mathcal L_L)}
 \asymp\frac{B_n}{q_1}
 =
 \begin{cases}
 a_n n^{-1/3},&d=1,\\
 a_n^{3/4}n^{-1/4},&d=2,\\
 a_n n^{-1/10},&d=3,\\
 n^{2(d-5)/[(d+2)(3d-1)]},&d\ge4.
 \end{cases}
\]
The ratio tends to zero for $d\le4$, is of constant order
for $d=5$ and tends to infinity for $d\ge6$.

If the regression function is known to depend only on
$x_1$, least squares over $\mathcal L_L([0,1])$ has
worst-case risk of order $n^{-2/3}$. The marginal
density of the first coordinate also lies between $p_-$
and $p_+$, so Theorem~\ref{lip} applies with $d=1$ and
$\delta=0$.

For example, when $d=6$,
\[
 M_n(\mathcal L_L)\asymp n^{-1/4},\qquad
 R_n(f_0)\asymp n^{-4/17},\qquad
 R_n(\mathcal L_L)\asymp n^{-1/6}.
\]
Thus the risk of least squares at $f_0$ is smaller than
its worst-case risk but exceeds the minimax risk by a
factor of order $n^{1/68}$. The estimator in
Section~\ref{gridfit} has risk $O(n^{-1/4})$ uniformly
over $\mathcal L_L$. Since the exponent $1/68$ is small,
the rates alone do not imply a substantial improvement
at moderate sample sizes.

\begin{theorem}\label{variance}
In \eqref{model}, take $\X=Q$ and allow $P$ to be any
probability measure on $Q$. Let $\widehat f_n$ be a jointly
measurable least squares estimator over $\mathcal L_L$
and set $e=\widehat f_n-f$. For every $n\ge1$ and
$f\in\mathcal L_L$,
\begin{equation}\label{V}
 \begin{aligned}
 \Var_f\{P_n(\varphi e)\}
 &\le \frac{C}{n}P(\varphi^2),\\
 \Var_f\{\widehat f_n(x)\}
 &\le C\left(h^2+\frac{1}{nP(B(x,h))}\right),
 \end{aligned}
\end{equation}
where $C$ depends only on $d$, $L$ and $\sigma$.
The first bound holds for every deterministic
$\varphi\in L^2(P)$. The second holds for every $x\in Q$
and $0<h\le1$ such that $P(B(x,h))>0$, where $B(x,h)$
is the closed Euclidean ball of radius $h$ centered at $x$.

If $P$ has a density $p$ satisfying $p\ge p_->0$ almost
everywhere on $Q$, then
\begin{equation}\label{V1}
 \sup_{f\in\mathcal L_L}\sup_{x\in Q}
 \Var_f\{\widehat f_n(x)\}\lesssim q_1.
\end{equation}
\end{theorem}

Under the same density lower bound, Fubini's theorem
and \eqref{V1} give, for every measurable $A\subseteq Q$,
\begin{equation}\label{bv}
 0\le R_n(f;A)-\Bias_n(f;A)
 =\int_A\Var_f\{\widehat f_n(x)\}\,dP(x)
 \lesssim P(A)q_1.
\end{equation}
Consequently,
\[
 P(A)q_1=o(R_n(f;A))
 \quad\Longrightarrow\quad
 \Bias_n(f;A)\sim R_n(f;A),
\]
provided that $R_n(f;A)>0$ eventually.
Both $f$ and $A$ may depend on $n$.

Under \eqref{model}, this equivalence holds on $Q$ for
the triangular waves in Corollary~\ref{hp} and, more
generally, on the corresponding slabs in Lemma~\ref{slab}.
It also holds on $Q$ for the functions in
Proposition~\ref{fixed}, along the subsequence $(n_k)$
when $d=2$ and along the full sequence when $d\ge3$.
For $f_0(x)=Lx_1$ and $d\ge6$, \eqref{S} gives
\[
 0\le 1-\frac{\Bias_n(f_0)}{R_n(f_0)}
 \lesssim \frac{q_1}{B_n}
 =n^{-2(d-5)/[(d+2)(3d-1)]}.
\]

To quantify the effect of averaging, let
$\widehat f_n^{(1)},\ldots,\widehat f_n^{(k)}$ be
independent copies of $\widehat f_n$, each based on
$n$ observations, and set
$\bar f_{n,k}=k^{-1}\sum_{j=1}^k\widehat f_n^{(j)}$.
By independence,
\[
 \E_f\|\bar f_{n,k}-f\|_{P,A}^2
 =\Bias_n(f;A)
 +\frac{1}{k}\{R_n(f;A)-\Bias_n(f;A)\}.
\]
Hence, whenever $\Bias_n(f;A)\sim R_n(f;A)$,
\[
 \sup_{k\ge1}
 \left\{1-\frac{\E_f\|\bar f_{n,k}-f\|_{P,A}^2}
 {R_n(f;A)}\right\}
 =1-\frac{\Bias_n(f;A)}{R_n(f;A)}
 \longrightarrow0.
\]
This comparison keeps the sample size per estimator
fixed at $n$, with $kn$ observations in total.

\subsection{Averaging before fitting}\label{gridfit}

Under \eqref{model} with $\X=Q$, local averaging before fitting
yields an $L$-Lipschitz estimator that attains the minimax rate
$q_1$ in every dimension.
Hong, Ghoukasian and Kratsios \cite[(1.2)]{hong} split the sample
to compute local averages at random reference points and take
the midpoint of the upper and lower Lipschitz envelopes.
We use the full sample to compute bin means on a regular grid
and impose the constraints in \eqref{qp} at the bin centers.

Partition $Q$ into cubes $C$ of side
$h=1/\lceil n^{1/(d+2)}\rceil$ with centers $x_C$.
Let $N_C=\sum_{i=1}^n\ind_C(X_i)$ and let $U_C$ be the mean
of the responses in $C$ if $N_C>0$ and the overall sample
mean otherwise. Solve \eqref{qp} for the pairs $(x_C,U_C)$,
giving each cell equal weight. For the resulting fitted values
$z=(z_C)_C$, set
\[
 \widetilde f(x)=\min_C\{z_C+L|x-x_C|\},\qquad x\in Q.
\]
Then $\widetilde f\in\mathcal L_L$ and
$\widetilde f(x_C)=z_C$ for every $C$.

Fix $f\in\mathcal L_L$ and write $\theta_C=f(x_C)$ and
$\pi_C=P(C)\asymp h^d$. Since $|x-x_C|\le\sqrt d\,h/2$
for $x\in C$ and $\diam Q=\sqrt d$,
\[
 \E_f[(U_C-\theta_C)^2\mid X]\le
 \begin{cases}
 dL^2h^2/4+\sigma^2/N_C,&N_C>0,\\
 dL^2+\sigma^2/n,&N_C=0.
 \end{cases}
\]
The binomial distribution of $N_C$ gives
\[
 \PP(N_C=0)\le e^{-n\pi_C},\qquad
 \E\frac{1}{N_C\vee1}
 \le 2\E\frac{1}{N_C+1}
 =\frac{2\{1-(1-\pi_C)^{n+1}\}}{(n+1)\pi_C}.
\]
Thus $\E_f|U_C-\theta_C|^2\lesssim h^2+(nh^d)^{-1}$
uniformly over $C$ and $f$.

Since $\theta=(\theta_C)_C$ is feasible, Euclidean projection
gives $|z-\theta|^2\le |U-\theta|^2$, where $U=(U_C)_C$.
For $x\in C$, the Lipschitz bounds on $\widetilde f$ and $f$
give $|\widetilde f(x)-f(x)|\le |z_C-\theta_C|+L\sqrt d\,h$.
Hence
\begin{align*}
 \E_f\|\widetilde f-f\|_P^2
 &\le 2\sum_C\pi_C\E_f|z_C-\theta_C|^2+2dL^2h^2\\
 &\lesssim h^d\E_f|z-\theta|^2+h^2\\
 &\le h^d\sum_C\E_f|U_C-\theta_C|^2+h^2
 \lesssim h^2+(nh^d)^{-1}\asymp q_1.
\end{align*}
The bound is uniform over $\mathcal L_L$.
By \eqref{L}, $\widetilde f$ attains the minimax rate over
$\G_\delta$ uniformly for $0\le\delta\le\delta_0$.
The quadratic program has $h^{-d}\asymp n^{d/(d+2)}$
variables, one per cell.

\section{The gain from fitting noise}\label{projection}

We use the same projection inequality in two ways.
For the upper bounds, we show that, when the true regression
function $\mu$ belongs to $\F$, the reduction in mean squared
residuals relative to predicting $\mu$ is at least
$\|\widehat f_n-\mu\|_n^2$.
For the lower bounds, we compare $\Phi$ at two regression
functions $\mu$ and $\nu$ to obtain a lower bound on the
expected empirical inner product
$\E_\mu[P_n\{(\widehat f_n-\mu)(\nu-\mu)\}]$.

\subsection{Fitted values and extensions}

Fix the design $X$. For each of the fitting classes $\F$
in Theorems~\ref{conv} and~\ref{lip}, the set
\[
 K_X=\{g(X):g\in\F\}\subseteq\R^n
\]
is nonempty and convex. To prove that it is closed, let
$g_j\in\F$ satisfy $g_j(X)\to z$.
The functions $g_j$ are uniformly bounded on $\X$.
Indeed, in the models with a free intercept,
\[
 \sup_j\|g_j\|_\infty
 \le \sup_j|g_j(X_1)|+L\diam\X<\infty,
\]
and in the remaining models $\|g_j\|_\infty\le B$.
Set $g(x)=\limsup_{j\to\infty}g_j(x)$.
Then $g(X)=z$, and $g$ inherits the imposed bounds
on the function values and the Lipschitz constant.
If the $g_j$ are convex, then for $x,y\in D$ and
$t\in[0,1]$,
\[
 \begin{aligned}
 g((1-t)x+ty)
 &\le\limsup_{j\to\infty}\{(1-t)g_j(x)+tg_j(y)\}\\
 &\le(1-t)g(x)+tg(y).
 \end{aligned}
\]
Thus $g\in\F$ and $z\in K_X$.
Let $\Pi_{K_X}$ denote the Euclidean projection onto $K_X$.
The fitted vector $\widehat f_n(X)=\Pi_{K_X}Y$ is therefore
unique, although its extension to $\X$ need not be.

For $\F=\mathcal L_L$, the set $K_X$ is precisely the
feasible set in \eqref{qp}. Indeed, for any feasible $z$,
both
\[
 x\mapsto\min_{1\le i\le n}\{z_i+L|x-X_i|\},
 \qquad
 x\mapsto\max_{1\le i\le n}\{z_i-L|x-X_i|\}
\]
are $L$-Lipschitz extensions of $z$.

For convex regression, all $X_i$ lie in
$\operatorname{int}D$ almost surely under \eqref{model}.
On this event, $z\in K_X$ if and only if there exist
$p_1,\ldots,p_n\in\R^d$ such that the affine functions
$\lambda_i(x)=z_i+p_i^\top(x-X_i)$ satisfy, for all
$1\le i,j\le n$,
\[
 \begin{aligned}
 &\lambda_i(X_j)\le z_j,\\
 &|p_i|\le L
 &&\text{if }\F\in\{\mathcal C_L(D),\mathcal C_L^B(D)\},\\
 &z_i\ge-B,\qquad\sup_{x\in D}\lambda_i(x)\le B
 &&\text{if }\F\in\{\mathcal C^B(D),\mathcal C_L^B(D)\}.
 \end{aligned}
\]
For necessity, take $p_i$ to be a subgradient at $X_i$
of any $g\in\F$ satisfying $g(X)=z$
(see Appendix~\ref{meas}).
Conversely, set $g(x)=\max_i\lambda_i(x)$ and, when
a value bound is imposed, replace $g$ by $\max\{g,-B\}$.
Then $g\in\F$ and $g(X)=z$.
If $D$ is a polytope, it suffices to check
$\lambda_i(x)\le B$ at the vertices of $D$.

\subsection{One inequality for two means}

We use the same design $X$ and noise vector $\xi$ at both means.
For $m\in\R^n$, let $e_m=\Pi_{K_X}(m+\xi)-m$.
For a regression function $f$, write $e_f=\widehat f_n-f$
when $Y=f(X)+\xi$.
By uniqueness of the fitted vector and Appendix~\ref{meas},
$e_f(X)=e_{f(X)}$ is measurable for every choice of minimizer.
Define
\begin{equation}\label{criterion}
 \begin{aligned}
 Z_A(u)&=\frac1n\sum_{i:X_i\in A}\xi_i u(X_i),\qquad
 Z=Z_\X,\qquad F(u)=Z(u)-\tfrac12\|u\|_n^2,\\
 I_m&=F(e_m)=\max_{z\in K_X}F(z-m)
 =\tfrac12\{\|\xi\|_n^2-\dist_n(m+\xi,K_X)^2\}.
 \end{aligned}
\end{equation}
Here $Z(u)=\ip{\xi}{u}$ for vectors, $I_f=I_{f(X)}$
for functions, and $\dist_n$ denotes distance in $\|\cdot\|_n$.
Thus $2I_m$ is the reduction in mean squared residuals
relative to predicting $m$.
Since $0\in K_X$,
\[
 \|\xi-e_m\|_n=\dist_n(m+\xi,K_X)\le\|m+\xi\|_n.
\]
In particular, $e_f(X)$ is square integrable and $I_f$
is integrable for $f\in L^2(P)$.

For $m+v+T\in K_X$, the projection inequality at $m+e_m$
gives
\[
 0\ge\ip{\xi-e_m}{v+T-e_m}
 =\ip{\xi-e_m}{v}+F(T)-I_m+\tfrac12\|T-e_m\|_n^2.
\]
Equivalently,
\begin{equation}\label{gain}
 F(T)+Z(v)+\tfrac12\|T-e_m\|_n^2
 \le I_m+\ip{e_m}{v}.
\end{equation}
The vector $T$ may depend on the data.
For $m\in K_X$, taking $v=T=0$ gives
$\|e_m\|_n^2\le 2I_m$.

Now fix $m,v\in\R^n$ conditional on $X$ and write
\[
 \Phi_X(m)=\E_\xi I_m,\qquad
 \Phi(f)=\E_X\Phi_X(f(X)),\quad f\in L^2(P).
\]
Taking $T=e_{m+v}$ in \eqref{gain} and using $m+e_m$
as a candidate in the maximization defining $I_{m+v}$ give
\[
 I_{m+v}\le I_m+\ip{e_m-\xi}{v}
 =F(e_m-v)+\tfrac12\|v\|_n^2
 \le I_{m+v}+\tfrac12\|v\|_n^2.
\]
Taking expectations over $\xi$ yields
\[
 0\le\Phi_X(m)+\ip{\E_\xi e_m}{v}-\Phi_X(m+v)
 \le\tfrac12\|v\|_n^2.
\]
Hence $\Phi_X$ is concave and has gradient $\E_\xi e_m$
with respect to the empirical inner product.

Let $\mu,\nu\in L^2(P)$ be deterministic and suppose that
$v=\nu-\mu$ vanishes outside $A$. Then
\begin{equation}\label{direction}
 \begin{aligned}
 I_\nu-I_\mu+Z(v)&\le P_n(e_\mu v),\\
 \Phi(\nu)-\Phi(\mu)&\le\E_\mu P_n(e_\mu v)
 \le\bigl(\E_\mu\|e_\mu\|_{n,A}^2\bigr)^{1/2}\|v\|_P.
 \end{aligned}
\end{equation}
The last inequality follows from Cauchy--Schwarz and
$\E\|v\|_n^2=\|v\|_P^2$.
Averaging the two-sided bound for $\Phi_X$ over $X$
with $m=\mu(X)$ and increment $tv(X)$ gives the derivative
in Section~\ref{intro}, with remainder bounded in absolute
value by $t^2\|v\|_P^2/2$.

In the second line of \eqref{direction}, we may replace
$\Phi(\nu)$ by $\E F(T)$ for any measurable random vector
$T$ satisfying $\nu(X)+T\in K_X$ almost surely.
Indeed, $F(T)\le I_\nu\le\|\xi\|_n^2/2$, so $\E F(T)$
is well defined, possibly equal to $-\infty$.

Suppose $\mu\in\F$ and $R_n(\mu;A)<\infty$.
For a jointly measurable fit,
$\E_\mu P|e_\mu v|\le R_n(\mu;A)^{1/2}\|v\|_P$,
so Fubini's theorem gives
$\E_\mu P(e_\mu v)=P[(\E_\mu e_\mu)v]$.
Consequently,
\begin{equation}\label{transfer}
 \E_\mu P_n(e_\mu v)
 \le \Bias_n(\mu;A)^{1/2}\|v\|_P
      +\E_\mu|(P_n-P)(e_\mu v)|.
\end{equation}
If only the loss on $A$ is measurable, we use
$|P(e_\mu v)|\le\|e_\mu\|_{P,A}\|v\|_P$
before taking expectations. For any measurable majorant
$H\ge |(P_n-P)(e_\mu v)|$, this gives
\[
 \E_\mu P_n(e_\mu v)
 \le R_n(\mu;A)^{1/2}\|v\|_P+\E_\mu H.
\]
Retaining the sign of the empirical inner product in
\eqref{direction} allows us to bound the squared bias
itself via \eqref{transfer}.

\subsection{The common risk upper bound}\label{upper}

Fix $f\in\F$ and write $\bar\xi=n^{-1}\sum_{i=1}^n\xi_i$.
In the models with a value bound, set
$(c,f^*,g^*)=(0,f,\widehat f_n)$.
With a free intercept, fix $x_*\in\X$ and set
\[
 c=\bar\xi,\qquad f^*=f-f(x_*),\qquad
 g^*=\widehat f_n-f(x_*)-c.
\]
In the latter case, minimizing over constant shifts of
$\widehat f_n$ gives $P_n(\widehat f_n-f)=\bar\xi$.
Hence $P_ng^*=P_nf^*$ and
\[
 \|f^*\|_\infty\le L\diam\X,\qquad
 \|g^*\|_\infty\le |P_nf^*|+L\diam\X\le 2L\diam\X.
\]
Thus in both cases $f^*,g^*$ belong to the fixed class
$\B=\{g\in\F:\|g\|_\infty\le\Gamma\}$, with $\Gamma=B$
under a value bound and $\Gamma=2L\diam\X$ otherwise.

Let $e_*=g^*-f^*=\widehat f_n-f-c$. Then $cP_ne_*=0$.
Since $f+c\in\F$, the projection inequality gives
$\ip{Y-\widehat f_n(X)}{e_*}\ge0$. It follows that
\begin{equation}\label{basic}
 \|e_*\|_n^2\le Z(e_*)-cP_ne_*=Z(e_*)\le 2S,\qquad
 S=\sup_{u\in\B}|Z(u)|.
\end{equation}

We use two estimates. The first compares the population
and empirical norms. Put $\alpha=d/m$ and
$r_n=n^{-1/(2+\alpha)}=\sqrt{q_m}$.
For a fixed measurable $A\subseteq\X$, define
\[
 \begin{aligned}
 D_{+,A}&=\sup_{g,h\in\B}
   \bigl(\|g-h\|_{P,A}-2\|g-h\|_{n,A}\bigr)_+,\\
 D_{-,A}&=\sup_{g,h\in\B}
   \bigl(\|g-h\|_{n,A}-2\|g-h\|_{P,A}\bigr)_+.
 \end{aligned}
\]
Using $L^2(P)$ brackets for $\B$, Appendix~\ref{entropy}
shows that, for either sign,
\begin{equation}\label{normcomp}
 \E D_{\pm,A}^2\lesssim q_m,\qquad
 \PP(D_{\pm,A}>t)\le 2e^{-c_0nt^2}
 \qquad(t\ge Cr_n).
\end{equation}

The second estimate controls the noise. For $d\ge 2m$,
\begin{equation}\label{noise}
 \|S\|_{L^2(X,\xi)}\lesssim\sigma b_m.
\end{equation}
For $m=1$, the proof of \eqref{slabnoise} in
Appendix~\ref{multiscale} gives the same bound
conditionally on any design in $Q$.
For $m=2$, see Appendix~\ref{moreau}.
With a Lipschitz constraint, the proof of \eqref{noise}
for convex regression requires only the upper density
bound $p\le p_+$.

At the critical dimension $d=2m$, adding separate bounds
over $J\asymp\log n$ dyadic scales would give
$\sigma J/\sqrt n$.
The key step is to sum the kernels over scales before
taking the $L^2$ norm.
On a fixed cube $B_0$, the representation \eqref{rep}
expresses a function value as an average plus a weighted
integral of derivatives of order $m$ and a remainder.
For $m=1$ we average function values.
For $m=2$ we apply the representation to Moreau envelopes
and average their first-order Taylor polynomials.
The resulting kernel $L_x$ satisfies
\[
 \|L_x\|_{2,B_0}^2
 \lesssim\sum_{j=0}^{J-1}2^{j(d-2m)}=J
 \qquad(d=2m),
\]
so the integral contributes at most a constant times
$\sigma\sqrt{J/n}\asymp\sigma b_m$.
Appendix~\ref{multiscale} proves \eqref{rep} and constructs
the perturbations used in the matching lower bounds.

Combining \eqref{basic}--\eqref{noise} gives, for $d\ge 2m$
and uniformly over $f\in\F$,
\begin{align*}
 \|\widehat f_n-f\|_P
 &\le 2\|e_*\|_n+D_++|c|
 \le 2\sqrt{2S}+D_++|\bar\xi|,\\
 R_n(f)
 &\lesssim \E S+\E D_+^2+\E\bar\xi^2
 \lesssim \sigma b_m+q_m+\sigma^2/n\lesssim b_m.
\end{align*}

Replacing $(X_i,\xi_i)$ by an independent copy
$(X_i',\xi_i')$ changes $S$ by at most
$\Gamma(|\xi_i|+|\xi_i'|)/n$.
Since $\E S\lesssim b_m$, applying \eqref{replace}
in Appendix~\ref{meas} with $H\equiv\Gamma$ gives
\[
 \PP(S>Cb_m)\le 2e^{-c_0nb_m^2}.
\]
Since $q_m=o(b_m)$, \eqref{normcomp} and a Gaussian
tail bound give
\[
 \PP(D_+\vee|\bar\xi|>\sqrt{b_m})\le Ce^{-c_0nb_m}.
\]
For each deterministic $f\in\F$, the measurable event
$\{S\le Cb_m,\ D_+\vee|\bar\xi|\le\sqrt{b_m}\}$
implies $\|g-f\|_P^2\le C'b_m$ for every $g\in\M_n$.
This proves the upper bound in \eqref{HP}.

For $d<2m$, Appendix~\ref{small} localizes \eqref{basic}
to obtain $R_n(f)\lesssim q_m$ uniformly over $f\in\F$.
Appendix~\ref{entropy} also proves the minimax bounds
in all dimensions.

\section{Interior bias in convex regression}\label{interior}

For $d\ge4$, we prove the lower bounds on the risk and squared
bias of convex least squares in Theorem~\ref{conv} and on its
realized loss in Corollary~\ref{hp}. Write $b=b_2$.
We construct a piecewise affine truth $\mu$ and a second mean
$\nu$ that agree outside a fixed cube in $\operatorname{int}D_0$.
On each grid cell, $g-\mu$ is convex for every $g\in\F$.
The function $\nu$ is quadratic on a smaller cube, where it
admits smooth perturbations of either sign.
To apply \eqref{direction}, we choose the grid spacing so that
$\Phi(\nu)-\Phi(\mu)\gtrsim b$ while
$\|\nu-\mu\|_\infty\lesssim\sqrt b$.

\subsection{Changing the mean inside a cube}

Fix closed axis-aligned cubes $V,U,Q_0$ of positive side length
with $V\subset\operatorname{int}U$, $U\subset\operatorname{int}Q_0$
and $Q_0\subset\operatorname{int}D_0$.
For $0<h\le1$, let $G_h=h(\Z+1/2)^d$.
For $a>0$ and $S\in\{G_h,G_h\cup U\}$, define
\begin{equation}\label{planes}
 \begin{aligned}
 q(x)&=|x|^2,\qquad
 \lambda_z(x)=2z^\top x-|z|^2=q(x)-|x-z|^2,\\
 F_S(x)&=a\max_{z\in S}\lambda_z(x)
       =a\{q(x)-\dist(x,S)^2\},\\
 \mu&=F_{G_h},\qquad \nu=F_{G_h\cup U}.
 \end{aligned}
\end{equation}
The affine function $\lambda_z$ is tangent to $q$ at $z$.
Since $S$ is closed, the maximum is attained at any nearest
point of $S$ to $x$. In particular, for $z\in G_h$,
$\mu=a\lambda_z$ on $C_z\cap D$, where $C_z=z+[-h/2,h/2]^d$.
Only finitely many such cells meet $D$.

For either choice of $S$, $\dist(x,S)\le\sqrt d\,h/2$,
so $aq-adh^2/4\le F_S\le aq$.
Put $M_D=\sup_{x\in D}|x|+\sqrt d/2$.
For $x,y\in D$ and any maximizer $z$ at $x$, we have
$|z|\le M_D$ and
\[
 \|F_S\|_\infty\le aM_D^2,\qquad
 F_S(x)-F_S(y)\le 2az^\top(x-y)\le2aM_D|x-y|.
\]
Choose $a>0$ independently of $h$ so that $aM_D^2\le B/2$
and $2aM_D\le L/2$ whenever the respective constraints are
imposed. As maxima of affine functions, both means are convex
and hence belong to $\F$.

By \eqref{planes},
$v(x):=\nu(x)-\mu(x)
=a\{\dist(x,G_h)^2-\dist(x,U)^2\}_+$.
Thus, whenever $\sqrt d\,h/2<\dist(U,Q_0^c)$,
\begin{equation}\label{localmeans}
 \nu=aq\quad\text{on }U,\qquad
 0\le v\le adh^2/4\quad\text{on }D,\qquad
 v=0\quad\text{on }D\setminus Q_0.
\end{equation}

\step{Gain at $\nu$}
We use the constructions in Appendix~\ref{multiscale} with $m=2$.
For $d=4$, apply Lemma~\ref{bump} on $V$.
For $d>4$, divide each side of $V$ into $\lceil n^{1/d}\rceil$
equal parts and use the smooth profile in the single-scale
construction following \eqref{onescale}.
In either case we obtain a random
$T\in C_c^\infty(\operatorname{int}V)$, extended by zero to $D$,
with measurable $T(X)$ and $\E Z(T)\gtrsim b$.
Almost surely,
\[
 \max_{0\le i\le2}\|D^iT\|_\infty\lesssim1,\qquad
 \|T\|_\infty^2\lesssim
 \begin{cases}
 n^{-1/2}/a_n,&d=4,\\
 n^{-4/d},&d>4.
 \end{cases}
\]
For a sufficiently small fixed $\gamma>0$, both
$\nu\pm\gamma T$ satisfy the imposed value and Lipschitz
bounds, and
\[
 D^2(\nu\pm\gamma T)=2aI_d\pm\gamma D^2T\succeq aI_d
 \qquad\text{on }\operatorname{int}U.
\]
At every point of $D\setminus\operatorname{int}U$, both
functions agree locally with $\nu$ since
$\operatorname{supp}T\subset\operatorname{int}V$.
Their restrictions to every line segment in $D$ are therefore
locally convex and hence convex. So $\nu\pm\gamma T\in\F$.

Since $\E\|T\|_n^2\le\E\|T\|_\infty^2=o(b)$,
\eqref{criterion} gives
\begin{equation}\label{curved}
 \begin{aligned}
 \Phi(\nu)&\ge \E F(\gamma T)
 =\gamma\E Z(T)-\tfrac12\gamma^2\E\|T\|_n^2\\
 &\ge c_1\gamma b-o(b)\ge c_0 b
 \end{aligned}
\end{equation}
for all sufficiently large $n$, with $c_0>0$ independent of $h$.

\subsection{Gain at the piecewise affine mean}

Fix $A\ge1$ and $0<\theta<1/4$, and set $h^4=Ab$.
We will show that
\begin{equation}\label{flat}
 \Phi(\mu)\le C_*b\{\theta+\theta^{-d}/A\}+o_{A,\theta}(b),
\end{equation}
where $C_*$ is independent of $A$ and $\theta$.
The proof applies \eqref{noise} on each interior grid cell
after controlling the supremum of $|g-\mu|$ there.

Under $\mu$, let $g_0=\widehat f_n-c$, with $c$ as in
Section~\ref{upper}. With a free intercept, $P_ng_0=P_n\mu$,
so $\|g_0\|_\infty\le\|\mu\|_\infty+L\diam D$.
Since $\|\mu\|_\infty\le aM_D^2$, we may enlarge $\Gamma$
in the definition of $\B$, independently of $A$ and $\theta$,
so that $g_0,\mu\in\B$. In either case,
\[
 I_\mu=F(g_0-\mu)+c\{\bar\xi-P_n(g_0-\mu)\}-\tfrac12c^2
      =F(g_0-\mu)+\tfrac12c^2.
\]

\step{A uniform bound on each cell}
For $g\in\B$, put $e=g-\mu$ and $R=\|e\|_P$.
Let $\mathcal I$ consist of the grid cells $C$ for which
the concentric cube $3C$ of side $3h$ lies in
$\operatorname{int}D$. All sums over $C$ below are over
$\mathcal I$. The cell faces have zero $P$-measure and,
almost surely, zero $P_n$-measure.
Since each point belongs to at most $4^d$ of the cubes $3C$,
\[
 p_C=P(C)\asymp h^d,\qquad
 E_C^2=\frac1{p_C}\int_{3C}e^2\,dP,\qquad
 \sum_C p_C E_C^2\le4^d R^2.
\]

Fix $x\in C$. Since $x+[-h,h]^d\subseteq3C$ even for
$x\in\partial C$, we may define
\[
 M_u(s)=\frac1{(2h)^d}\int_{[-h,h]^d}u(x+sy)\,dy,
 \qquad |s|\le1.
\]
For $u=g,\mu$, the function $M_u$ is even and convex,
with $M_u(0)=u(x)$. Using $aq-adh^2/4\le\mu\le aq$
and $M_q(1)=q(x)+dh^2/3$, we obtain
\begin{align*}
 2M_g(\theta)-M_g(2\theta)&\le g(x)\le M_g(\theta),\\
 0\le M_\mu(s)-\mu(x)
 &\le s\{M_\mu(1)-\mu(x)\}
 \le \tfrac7{12}asdh^2,\qquad 0\le s\le1.
\end{align*}
By Cauchy--Schwarz and the density lower bound,
\[
 |M_e(j\theta)|^2
 \le\frac{p_C E_C^2}{p_-(2j\theta h)^d}
 \lesssim\theta^{-d}E_C^2,\qquad j=1,2.
\]
Subtracting $\mu(x)$ from the bounds on $g(x)$ gives
\begin{equation}\label{height}
 \begin{aligned}
 2M_e(\theta)-M_e(2\theta)-\tfrac76 a\theta dh^2
 &\le e(x)\le M_e(\theta)+\tfrac7{12}a\theta dh^2,\\
 \|e\|_{\infty,C}
 &\lesssim\theta^{-d/2}E_C+\theta h^2.
 \end{aligned}
\end{equation}

\step{Summing over the cells}
Since $\mu$ is affine on $C$, the restriction of $e$ to $C$
is convex. Put
\[
 w_C=\sup_{\substack{u\in\mathcal C(C)\\
                      \|u\|_{\infty,C}\le1}}|Z_C(u)|,\qquad
 W^2=\sum_C\frac{w_C^2}{p_C}.
\]
By homogeneity, Cauchy--Schwarz and \eqref{height},
\begin{equation}\label{sumcells}
 \begin{aligned}
 \left|\sum_C Z_C(e)\right|
 &\le\sum_C w_C\|e\|_{\infty,C}
 \le W\left(\sum_C p_C\|e\|_{\infty,C}^2\right)^{1/2}\\
 &\lesssim W(\theta^{-d/2}R+\theta h^2).
 \end{aligned}
\end{equation}

Let $\beta=1-2/d$ and $\rho_n=bn^{2/d}$.
Writing $b_2(k,d)$ for the rate in \eqref{rates} at sample
size $k$, we have $k b_2(k,d)\le\rho_n k^\beta$
for $1\le k\le n$.
Let $N_C=nP_n(C)\sim\operatorname{Bin}(n,p_C)$.
Conditional on $N_C=k\ge1$, the $k$ design points in $C$,
rescaled to the unit cube, are independent with common
density between $p_-/p_+$ and $p_+/p_-$.
Since $Z_C$ is normalized by $n$, applying \eqref{noise}
on the unit cube gives
\[
 n^2\E(w_C^2\mid N_C=k)
 \lesssim k^2 b_2(k,d)^2\le\rho_n^2 k^{2\beta}.
\]
The bound extends to small $k$ by
$nw_C\le\sum_{i:X_i\in C}|\xi_i|$, and $w_C=0$ if $N_C=0$.
Since $np_C\asymp nh^d\gtrsim\sqrt n$, Jensen's inequality
and the binomial second moment give
\begin{equation}\label{cellnoise}
 \begin{aligned}
 n^2\E w_C^2
 &\lesssim \rho_n^2\E N_C^{2\beta}
 \le\rho_n^2\{np_C+(np_C)^2\}^{\beta}
 \lesssim n^2b^2p_C^{2\beta},\\
 \E W^2
 &\lesssim b^2\sum_Cp_C^{2\beta-1}
 =b^2\sum_Cp_C\,p_C^{-4/d}
 \lesssim b^2/h^4=b/A.
 \end{aligned}
\end{equation}

The remaining region $S_0=D\setminus\bigcup_{C\in\mathcal I}C$
lies within distance $2\sqrt d\,h$ of $\partial D$.
Appendix~\ref{boundary} shows that
\[
 \E\sup_{g\in\B}|Z_{S_0}(g-\mu)|=o_A(b).
\]
By \eqref{normcomp}, $R^2\le8\|e\|_n^2+2D_+^2$.
Combining this with \eqref{sumcells} and completing the
square in $R$ gives
\begin{align*}
 F(e)
 &\le |Z_{S_0}(e)|+\tfrac18D_+^2
      +K\theta h^2W+K\theta^{-d/2}WR-\tfrac1{16}R^2\\
 &\le |Z_{S_0}(e)|+\tfrac18D_+^2
      +K\theta h^2W+4K^2\theta^{-d}W^2.
\end{align*}
Both inequalities hold simultaneously for all $g\in\B$,
with $K$ independent of $A$ and $\theta$.
Taking $g=g_0$, bounding the boundary term by the supremum
above and taking expectations, we obtain
\[
 \Phi(\mu)\le K\theta h^2\E W
 +4K^2\theta^{-d}\E W^2+O(q_2+n^{-1})+o_A(b).
\]
By \eqref{cellnoise}, $h^2\E W\lesssim\sqrt{Ab}\sqrt{b/A}=b$.
Since $q_2+n^{-1}=o(b)$, this proves \eqref{flat}.

\subsection{From the gain difference to interior bias}\label{signed}

Choose $t>4$ such that $2C_*/t\le c_0/4$ and set
$\theta=t^{-1}$ and $A=t^{d+1}$. Then
$\theta+\theta^{-d}/A=2/t$.
Since $h^4=Ab$, \eqref{localmeans}, \eqref{curved} and
\eqref{flat} give, for all sufficiently large $n$,
\begin{equation}\label{gap}
 \begin{aligned}
 \Delta&:=\Phi(\nu)-\Phi(\mu)
 \ge c_0b-2C_*b/t-o(b)\ge c_0b/2,\\
 \|v\|_P&\le\|v\|_\infty\le adh^2/4\lesssim\sqrt b.
 \end{aligned}
\end{equation}
Write $e=e_\mu=\widehat f_n-\mu$ under $\mu$.
Since $v$ vanishes outside $Q_0$, \eqref{direction} gives
\[
 \E_\mu\|e\|_{n,Q_0}^2
 \ge \Delta^2/\|v\|_P^2\gtrsim b.
\]
To bound the squared bias, we retain the sign of $P_n(ev)$
when passing from $P_n$ to $P$.

Use the same $X,\xi$ at both means $u\in\{\mu,\nu\}$.
With a free intercept, enlarge $\Gamma$ in the definition
of $\B$ to at least $aM_D^2+L\diam D+1$.
By the centering argument of Section~\ref{upper}, in all
three models and for every choice of minimizer,
\[
 u,\ u+e_u-c\in\B,\qquad
 |\bar\xi|\le1\quad\Longrightarrow\quad u+e_u\in\B.
\]
Put
\[
 \Lambda=\sup_{g\in\B}|(P_n-P)(gv)|,\qquad
 J_u=\sup_{g\in\B}F(g-u),\quad u\in\{\mu,\nu\}.
\]
These suprema are measurable by the countable approximation
in Appendix~\ref{meas}. Appendix~\ref{boundary} and
\eqref{gap} give
$\E\Lambda\lesssim b\|v\|_\infty\lesssim b^{3/2}$.

\step{Squared bias}
For a jointly measurable fit, $\E(c\mid X)=0$ gives
\[
 \bigl|\E_\mu[(P_n-P)(ev)]\bigr|
 =\bigl|\E_\mu[(P_n-P)\{(e-c)v\}]\bigr|
 \le 2\E\Lambda,
\]
since $e-c=(\widehat f_n-c)-\mu$.
By \eqref{direction}, Fubini's theorem and Cauchy--Schwarz,
\begin{equation}\label{PB}
 \begin{aligned}
 c_0b/2\le\Delta
 &\le\E_\mu P_n(ev)
 \le P[(\E_\mu e)v]+2\E\Lambda\\
 &\le C\sqrt b\,\Bias_n(\mu;Q_0)^{1/2}+O(b^{3/2}).
 \end{aligned}
\end{equation}
Thus $\Bias_n(\mu;D_0)\ge\Bias_n(\mu;Q_0)\gtrsim b$.
The matching upper bound follows from Jensen's inequality
and Section~\ref{upper}.

\step{Realized loss}
For $u\in\{\mu,\nu\}$, we have $cP_ne_u=c\bar\xi=c^2$.
Consequently,
\[
 I_u-\tfrac12c^2=F(e_u-c)\le J_u\le I_u,
 \qquad J_u=I_u\quad\text{if }|\bar\xi|\le1.
\]
Set $H=J_\nu-J_\mu+Z(v)-2\Lambda$.
Since $\E Z(v)=0$ and $\E c^2\le\sigma^2/n$,
\[
 \E H\ge\Delta-\sigma^2/(2n)-2\E\Lambda\ge c_2b
\]
for some $c_2>0$ and all sufficiently large $n$.
Let $H^{(i)}$ denote the value of $H$ after replacing
$(X_i,\xi_i)$ by an independent copy $(X_i',\xi_i')$.
Uniform boundedness of $\B$ and $v$ gives
\[
 |H-H^{(i)}|\le C(2+|\xi_i|+|\xi_i'|)/n.
\]
By \eqref{replace} and a Gaussian tail bound, the event
\[
 \mathcal E=\{H\ge c_2b/2,\ |\bar\xi|\le1\}
 \quad\text{satisfies}\quad
 \PP(\mathcal E^c)\le Ce^{-c_3nb^2}.
\]
On $\mathcal E$, every $g\in\M_n$ under $\mu$ belongs to $\B$.
Hence \eqref{direction} gives, simultaneously for all such $g$,
\[
 \begin{aligned}
 c_2b/2
 &\le H=I_\nu-I_\mu+Z(v)-2\Lambda\\
 &\le P_n\{(g-\mu)v\}-2\Lambda
 \le P\{(g-\mu)v\}\\
 &\le \|g-\mu\|_{P,Q_0}\|v\|_P
 \le C\sqrt b\,\|g-\mu\|_{P,D_0}.
 \end{aligned}
\]
Intersecting $\mathcal E$ with the measurable event in
Section~\ref{upper} proves \eqref{HP} for convex regression.
The lower bound on $R_n(\mu;D_0)$ follows even for a rule
with measurable loss only.
The truth attaining these bounds is the piecewise affine
grid approximation $\mu=\mu_n$.

\section{Lipschitz regression on a slab}\label{waveproof}

In this section and Section~\ref{lineproof}, we divide the
responses and the regression function by $L$ and write
$\sigma$ for the rescaled noise standard deviation $\sigma/L$.
The fit is then over $\mathcal L_1$.
Returning to the original scale multiplies the fitted
function by $L$ and both the prediction risk and the
squared bias by $L^2$.

For $d\ge2$, set $b=b_1$ and $Q'=[0,1]^{d-1}$, and write
$x=(t,y)\in[0,1]\times Q'$.
Consider a slab
\[
 A=[a,a+w]\times Q',\qquad
 w=2^{-j},\quad j=0,1,\ldots,\qquad 0\le a\le1-w.
\]
The fit uses the full sample.
We compare functions in $\mathcal L_1$ that agree on
$Q\setminus A$, so the contributions from observations
outside $A$ cancel in the difference between their
least squares criteria.

\subsection{A local lower bound}

Fix a sufficiently large power of two $K\ge2$ and choose
the half-period $r$ so that
\begin{equation}\label{period}
 \sqrt b/K\le r\le 2\sqrt b/K,\qquad
 w/(2r)\in\N=\{1,2,\ldots\}.
\end{equation}
For $0\le\delta\le\delta_0$, let $f$ be any function in
$\mathcal L_{1-\delta}$ satisfying
\begin{equation}\label{wave}
 f(t,y)=(1-\delta)\dist(t-a,2r\Z),
 \qquad (t,y)\in A.
\end{equation}
On $A$, this is a translated and rescaled version of the
triangular wave used by Peng \cite[(B.30)]{peng}.
It has period $2r$ and height $(1-\delta)r$.
Since $w/(2r)$ is an integer, the wave vanishes on both
faces $t=a$ and $t=a+w$.

The interval for $r$ in \eqref{period} contains a number
of the form $2^{-\ell}$ for some $\ell\in\N$.
For such a choice of $r$, every dyadic width
$w\ge2r$ satisfies the divisibility condition.
Since $\sqrt b=o((\log n)^{-2})$, this includes all
dyadic widths $w\ge c(\log n)^{-2}$ for any fixed $c>0$
and all sufficiently large $n$.

\begin{lemma}\label{slab}
There exist constants $c,c_*,\eta>0$, $\varepsilon\in(0,1)$
and $\delta_0\in(0,1/2)$, a power of two $K\ge2$ and an
integer $n_0$ with the following property.
For $n\ge n_0$ and $0\le\delta\le\delta_0$, fix a deterministic
slab $A$ as above, a half-period $r$ satisfying \eqref{period}
and a deterministic $f\in\mathcal L_{1-\delta}$ satisfying
\eqref{wave}. There is a measurable event of probability at
least $1-2e^{-cnb^2/w}$ on which every $g\in\M_n$ satisfies,
with $v=g-f$,
\begin{equation}\label{W5}
 \begin{gathered}
 \int_A v^2>c_*w^3\quad\text{or}\quad
 \int_A|\nabla v|^2>\varepsilon w/4,\\
 \|v\|_{P,A}^2>p_-\eta^2r^2w\gtrsim wb.
 \end{gathered}
\end{equation}
In particular, $R_n(f;A)\gtrsim wb$ uniformly over these
choices whenever the loss on $A$ is measurable.
\end{lemma}

Small prediction loss on $A$ forces both integrals in the
first line of \eqref{W5} to be small. We show that, with high
probability, every such candidate can be improved by changing
it only on $A$. The construction preserves the global Lipschitz
bound even for a single period, $w=2r$.

\step{From integrated error to gradient energy}
If $\Lip(v)\le2$ on $Q$ and $M=\|v\|_\infty$, then $|v|\ge M/2$
within distance $(1\wedge M)/4$ of a maximizer of $|v|$.
The cube $Q$ contains an orthant of this ball.
The resulting bound is sharp for small $M$, as the
following comparison with a cone shows.
\[
 \|v\|_P^2\gtrsim M^2(1\wedge M)^d,\qquad
 \|(M-|\cdot-x_0|)_+\|_P^2\asymp M^{d+2}
 \quad(M\downarrow0,\ x_0\in Q^\circ).
\]
Thus a sup-norm lower bound of order $n^{-1/(2d)}$ alone
gives only $n^{-(d+2)/(2d)}=o(q_1)$ for $d\ge3$.
We instead control the change in $v$ over each half-period.

Fix $g\in\mathcal L_1$ and put $v=g-f$. For each half-period
$I=[\ell_I,r_I]$, write $\epsilon_I$ for the sign of the
slope of $f$ on $I$ and set
$D_I(y)=|v(r_I,y)-v(\ell_I,y)|$.
At one endpoint of $I$, the absolute error is at least
$D_I(y)/2$.
Since $\Lip(v)\le2$ and $D_I(y)\le2r$, we have
$|v(\cdot,y)|\ge D_I(y)/4$ on an adjacent subinterval of
length $D_I(y)/8$ in $I$. Integration followed by H\"older's
inequality over the $w/r$ half-periods and $Q'$ gives
\[
 D_I(y)^3\le128\int_I v(t,y)^2\,dt,\qquad
 \sum_I\int_{Q'}D_I(y)\,dy
 \le (w/r)^{2/3}\left(128\int_A v^2\right)^{1/3}.
\]
In the original units, the first bound reads
$D_{I,L}(y)^3\le128L\int_I v_L(t,y)^2\,dt$,
where $v_L=Lv$ and $D_{I,L}=LD_I$.

By Rademacher's theorem, $|\nabla g|\le1$ almost everywhere.
Using the expansion in Peng \cite[(B.33)]{peng} and absolute
continuity of $v(\cdot,y)$ on each half-period, we obtain
\begin{equation}\label{energy}
 \begin{aligned}
 \int_A|\nabla v|^2
 &=\int_A|\nabla g|^2-(1-\delta)^2w\\
 &\quad-2(1-\delta)\sum_I\epsilon_I
       \int_{Q'}[v(r_I,y)-v(\ell_I,y)]\,dy\\
 &\le 2\delta w+2\sum_I\int_{Q'}D_I(y)\,dy\\
 &\le 2\delta w+C(w/r)^{2/3}\left(\int_A v^2\right)^{1/3}.
 \end{aligned}
\end{equation}
Combining \eqref{energy} with $p\ge p_-$ almost everywhere
and $2r\le w$ yields
\begin{equation}\label{W2}
 \|v\|_{P,A}^2\le p_-\eta^2r^2w
 \quad\Longrightarrow\quad
 \left\{
 \begin{aligned}
 \int_A v^2&\le\eta^2r^2w\le\eta^2w^3/4,\\
 \int_A|\nabla v|^2&\le(2\delta+C\eta^{2/3})w.
 \end{aligned}
 \right.
\end{equation}
Thus the first line of \eqref{W5} implies the second provided
$\eta^2\le4c_*$ and $2\delta_0+C\eta^{2/3}\le\varepsilon/4$.

\step{Noise at low gradient energy}
For $M,G,L_*\ge0$, let
\[
 \mathcal U(M,G,L_*)=
 \{u:A\to\R:\ \|u\|_{2,A}\le M\sqrt w,\
 \|\nabla u\|_{2,A}\le G\sqrt w,\ \Lip(u)\le L_*\}.
\]
Let $(W,\lambda)$ be either $(Z_A,\sigma)$ or
$((P_n-P)(\ind_A\,\cdot),1)$.
For $\mathcal U=\mathcal U(M,G,L_*)$ and $0<h\le w/2$,
Appendix~\ref{multiscale} proves
\begin{equation}\label{slabnoise}
 \E\sup_{u\in\mathcal U}|W(u)|
 \le C\lambda w\left\{
 \frac{M}{\sqrt{nw^d}}+\frac{G}{\sqrt n}F_{d,1}(w,h)+L_*h
 \right\},
\end{equation}
where
\[
 F_{d,1}(w,h)=
 \begin{cases}
 \sqrt{\log(ew/h)},&d=2,\\
 h^{1-d/2},&d>2.
 \end{cases}
\]
For fixed $\varepsilon\in(0,1)$, set $h=(\varepsilon/n)^{1/d}$
and define
\[
 \mathcal H_2=\mathcal U(w,\sqrt\varepsilon,3),\qquad
 \mathcal H=\{u\in\mathcal H_2:\|u\|_{\infty,A}\le w\}.
\]
Uniformly over $w\ge2\sqrt b/K$, we have
$h/w\le b/w\le K\sqrt b/2=o(1)$ and
\[
 \frac{w}{b\sqrt{nw^d}}=
 \begin{cases}
 a_n^{-1/2},&d=2,\\
 (b/w)^{(d-2)/2},&d>2
 \end{cases}
 =o(1).
\]
For $d=2$, $\log(ew/h)\le a_n$ once $n\ge\varepsilon^{-1}$.
For $d>2$, $\sqrt{\varepsilon/n}\,F_{d,1}(w,h)=h$.
In either case,
$\sqrt{\varepsilon/n}\,F_{d,1}(w,h)+3h\le4b\varepsilon^{1/d}$.
It follows from \eqref{slabnoise} that
\begin{equation}\label{low}
 \E\sup_{u\in\mathcal H_2}|Z_A(u)|
 \le C\sigma wb\,\varepsilon^{1/d}+o(wb).
\end{equation}
The constant $C$ is independent of $\varepsilon$ and $K$.
For fixed $\varepsilon$ and $K$, the remainder is uniform
over all admissible slabs.

\step{A perturbation that fits the noise}
Let $\mathcal T$ consist of all $T\in\mathcal L_{1/2}$
that vanish outside $A^\circ$ and satisfy $\|T\|_\infty\le t_n$,
where, for a sufficiently large fixed $C_0$,
\[
 t_n=
 \begin{cases}
 C_0 n^{-1/4}/\sqrt{a_n},&d=2,\\
 b,&d>2.
 \end{cases}
 \qquad t_n^2=o(b),\qquad t_n=o(r).
\]
Fix any deterministic union $A'\subseteq A$ of axis-aligned cubes of side
$w/2$ with disjoint interiors and $|A'|\ge2^{-d}w$.
In particular, we may take $A'=A$.
There is a random $T\in\mathcal T$ vanishing outside
$(A')^\circ$ such that $V=Z_A(T)\ge0$ and
\begin{equation}\label{W4}
 \begin{gathered}
 c_1\sigma wb\le \E V\le\|V\|_{L^2}\lesssim\sigma wb,\\
 \PP\{V\ge c_1\sigma wb/2\}
 \ge\frac{(\E V)^2}{4\E V^2}\gtrsim1.
 \end{gathered}
\end{equation}
The constant $c_1$ is independent of $K$.
For $d=2$, we have $w/2\ge n^{-1/4}a_n^{1/4}/K\ge n^{-1/4}$
eventually. Apply Lemma~\ref{bump} with $m=1$ on $A'$ and
take half the resulting perturbation.

For $d>2$, choose $q\in[b/2,b]$ of the form $2^{-k}$. Since $w/2$ is
also a power of two and $q=o(w)$, we can tile $A'$ by cubes $C$ of side
$q$ for all large $n$. We adapt the tent construction in
Peng \cite[(B.39)]{peng} by choosing the sign in each cell
from the weighted sum of all its noise variables. Set
\[
 \psi_C(x)=\ind_C(x)\dist(x,\partial C),\qquad
 T=\tfrac12\sum_C\sgn\{Z_C(\psi_C)\}\psi_C,\qquad
 V=\tfrac12\sum_C|Z_C(\psi_C)|.
\]
The tents vanish on the cell faces, so splitting a segment
at these faces gives $\Lip(T)\le1/2$. Also
$\|T\|_\infty\le q/4$. Since $nq^d\asymp1$,
\eqref{onescale} and the triangle inequality give
\[
 \E V\asymp\sigma |A'|q,\qquad
 \|V\|_{L^2}\le\tfrac12\sum_C\|Z_C(\psi_C)\|_{L^2}
 \lesssim\sigma |A'|q.
\]
In both cases, Cauchy--Schwarz gives the probability bound
in \eqref{W4} via
\[
 \tfrac12\E V\le \E[V\ind_{\{V\ge\E V/2\}}]
 \le\|V\|_{L^2}\,\PP\{V\ge\E V/2\}^{1/2}.
\]

\step{Preserving the Lipschitz constraint}
Fix any $T\in\mathcal T$ and any $g\in\mathcal L_1$ such that
$v=g-f$ satisfies
\[
 \int_A v^2\le c_*w^3,\qquad
 \int_A|\nabla v|^2\le\varepsilon w/4.
\]
For $c_*\le1$, these bounds give $v|_A\in\mathcal H_2$
but do not ensure $\|v\|_{\infty,A}\le w$.
We replace $g$ by $T$ away from the two end faces of $A$
and the points where $|v|$ is large. For $0<\tau<1/4$, put
\[
 s=\tau w,\qquad E=\{a,a+w\}\times Q',\qquad
 S=\{x\in A:|v(x)|\ge s\}.
\]
Write $[z]_\ell^h=(z\vee\ell)\wedge h$ for clipping to
$[\ell,h]$ and take $\dist(x,\varnothing)=\infty$.
On $A$, define
\begin{equation}\label{clip}
 \begin{aligned}
 D(x)&=\max\{0,s-\tfrac12\dist(x,E),w-\tfrac12\dist(x,S)\},\\
 v_s&=[v]_{-s}^s,\qquad
 u=[T-f]_{v_s-D}^{v_s+D},\qquad
 \widetilde g=g+T-f-u.
 \end{aligned}
\end{equation}
Set $\widetilde g=g$ on $Q\setminus A$.

On $E$, $T=f=0$ and $D\ge s\ge|v_s|$, so $u=0$ and
$\widetilde g=g$. On $S$,
\[
 |v_s-(T-f)|\le s+r+t_n<w=D
\]
for all large $n$, since $2r\le w$ and $t_n=o(r)$.
Thus $\widetilde g=g$ on a relative neighborhood of $S$ in
$A$. On $A\setminus S$, $v_s=v$ and
\[
 \widetilde g=T+v-[T-f]_{v-D}^{v+D}=[g]_{T-D}^{T+D}.
\]
Both $T-D$ and $T+D$ are $1$-Lipschitz, as
$\Lip(D)\le1/2$. So $\widetilde g$ is locally
$1$-Lipschitz on $A$. By compactness, each segment in $A$ admits a finite
subdivision on which this bound holds piecewise. Summing
along the segment and using agreement with $g$ on $E$ gives
$\widetilde g\in\mathcal L_1$ on $Q$.

The function $u$ lies between $v_s$ and $T-f$, and
$\widetilde g$ lies between $g$ and $T$ on $A$. Consequently,
\[
 \|u\|_{\infty,A}\le s\vee(r+t_n)\le w,\qquad
 \|u\|_{2,A}\le w\sqrt w,\qquad
 u^2\vee(\widetilde g-f)^2\le v^2+(r+t_n)^2.
\]
Moreover, \eqref{clip} gives
$\Lip(u)\le\max\{3/2,2+1/2\}=5/2$.

It remains to control the gradient of $u$.
For $B\subseteq A$ write
$B_\lambda=\{x\in A:\dist(x,B)\le\lambda\}$.
Outside $E_{2s}\cup S_{2w}$ we have $D=0$ and $u=v$.
For $x\in S_{2w}$, choose $z\in S$ with $|x-z|\le2w$.
Since $\Lip(v)\le2$,
\[
 A\cap B(z,s/4)\subseteq
 A\cap B(x,3w)\cap\{|v|\ge s/2\}.
\]
The set on the left contains an orthant of $B(z,s/4)$.
Integrating in $x$ and applying Fubini's theorem gives
\[
 c_ds^{d+2}|S_{2w}|
 \le\int_{S_{2w}}\int_{A\cap B(x,3w)} v(y)^2\,dy\,dx
 \le C_dw^d\int_A v^2\le C_dc_*w^{d+3}.
\]
Thus $|S_{2w}|\le C_dc_*\tau^{-d-2}w$. Since $|E_{2s}|\le4s$,
\begin{align*}
 \int_A|\nabla u|^2
 &\le\int_A|\nabla v|^2+9(4s+|S_{2w}|)\\
 &\le w\{\varepsilon/4+36\tau+C_dc_*\tau^{-d-2}\}
 \le\varepsilon w
\end{align*}
provided $36\tau\le\varepsilon/4$ and
$C_dc_*\le\varepsilon\tau^{d+2}/2$. This proves
$u\in\mathcal H$.

Under the stronger hypothesis on the left of \eqref{W2},
we also have
$\|u\|_{2,A}^2\le\{\eta^2r^2+(r+t_n)^2\}w
\le(1+\eta)^2r^2w$ eventually.
If $w\gtrsim a_n^{-2}$, the same hypothesis gives
$\|v\|_{\infty,A}<w/a_n$ for all large $n$. Otherwise the
preceding ball argument would give
$c_d(w/a_n)^{d+2}\le\int_Av^2\lesssim bw=o((w/a_n)^{d+2})$.

\step{A uniform lower bound on the improvement}
Write $\widetilde g_T$ for the competitor in \eqref{clip}.
Since $\widetilde g_T=g$ off $A$, \eqref{criterion} gives
\begin{align*}
 F(\widetilde g_T-f)-F(v)
 &= Z_A(T-f-u)
    -\tfrac12 P_n\bigl(\ind_A[(\widetilde g_T-f)^2-v^2]\bigr)\\
 &\ge Z_A(T-f)-|Z_A(u)|-\tfrac12(r+t_n)^2P_n(A).
\end{align*}
Since $u\in\mathcal H$ for every such $g$ and $T$,
\[
 \sup_{T\in\mathcal T}\{F(\widetilde g_T-f)-F(v)\}
 \ge\sup_{T\in\mathcal T}Z_A(T-f)
 -\sup_{u\in\mathcal H}|Z_A(u)|-\tfrac12(r+t_n)^2P_n(A)
 =:\Delta.
\]
The lower bound $\Delta$ does not depend on $g$.
It is measurable since the two suprema defining it can be
taken over countable dense subsets in the uniform norm.

As $f$ is deterministic, $\E Z_A(f)=0$. By \eqref{low},
\eqref{W4}, $P(A)\le p_+w$ and \eqref{period},
\[
 \frac{\E\Delta}{wb}
 \ge c_1\sigma-C\sigma\varepsilon^{1/d}
     -\frac{p_+(r+t_n)^2}{2b}-o(1)
 \ge c_1\sigma-C\sigma\varepsilon^{1/d}
     -\frac{2p_+}{K^2}-o(1).
\]
Choose $\varepsilon$ sufficiently small and then $K$
sufficiently large that $\E\Delta\ge c_1\sigma wb/2$
for all large $n$. Choose $\tau$ and then $c_*\le1$ as
above, followed by $\eta$ and $\delta_0$ as required
after \eqref{W2}.

On $A$, both $|T-f|$ and $|u|$ are bounded by $w$ for
$T\in\mathcal T$ and $u\in\mathcal H$. Replacing
$(X_i,\xi_i)$ by an independent copy changes $\Delta$
by at most
\[
 \frac{Cw}{n}\bigl\{(1+|\xi_i|)\ind_A(X_i)
              +(1+|\xi_i'|)\ind_A(X_i')\bigr\}.
\]
Apply \eqref{replace} with $H=Cw\ind_A$ and
$t=c_1\sigma wb/4$. Since $PH^2\lesssim w^3$ and
$b\le w$ eventually,
\[
 \PP\{\Delta\le c_1\sigma wb/4\}
 \le 2\exp\{-cn\min(b^2/w,b)\}=2e^{-cnb^2/w}.
\]
On the complementary event, each candidate satisfying both
integral upper bounds admits a strict improvement and hence
cannot minimize the empirical loss. Thus \eqref{W5} holds
simultaneously for all $g\in\M_n$.
Since $nb^2/w\ge nb^2\to\infty$, integration gives the
claimed risk bound. If only the full loss is measurable,
the same event gives $R_n(f)\gtrsim wb$.

\subsection{From triangular waves to fixed regression functions}
\label{fixedproof}

Fix $\delta\in[0,\delta_0]$ and take $K$ as in
Lemma~\ref{slab}. Write $b_1(n)$ for $b_1$ when we need
to indicate the sample size explicitly. Set
\[
 j(n)=\lfloor\log_2(1/\sqrt b)\rfloor,\qquad
 r_j=2^{-j}/K.
\]
Then $\sqrt b\le2^{-j(n)}<2\sqrt b$ and
$(2r_{j(n)})^{-1}=K2^{j(n)-1}\in\N$.
Taking $A=Q$ and $r=r_{j(n)}$ in \eqref{wave} gives,
in the original units,
\[
 f_n(t,y)=L(1-\delta)\dist(t,2r_{j(n)}\Z),\qquad
 \|f_n\|_\infty^2\le4L^2b/K^2.
\]
Since $f_n\in\G_\delta$, Lemma~\ref{slab} gives the
lower bound for $R_n(\G_\delta)$ in \eqref{L} for
$d\ge2$ and the lower bound in \eqref{HP} for
Lipschitz regression.

To construct a fixed regression function, we place
triangular waves of different periods on a sequence
of slabs with disjoint interiors. Only the choice of
slab in the proof will depend on the sample size.

For $k\ge3$, take $\omega_k=k^2$ for $f_\circ$ in
dimensions $d\ge2$ and $\omega_k=k(\log k)^2$ for
$f_+$ in dimensions $d\ge3$. Set
\[
 \ell_k=\lceil\log_2\omega_k\rceil,\qquad
 w_k=2^{-\ell_k},\qquad
 j_k=
 \begin{cases}
 j(n_k),\quad n_k=\lceil e^{k^6}\rceil,&d=2,\\
 k,&d\ge3.
 \end{cases}
\]
Since $(2\omega_k)^{-1}<w_k\le\omega_k^{-1}$,
$\sum_k\omega_k^{-1}<\infty$ and
$j_k/\log k\to\infty$, we may choose $k_0$ such that
\[
 \sum_{k\ge k_0}w_k<1,\qquad
 M_k=\frac{w_k}{2r_{j_k}}
     =K2^{j_k-\ell_k-1}\in\N
 \quad(k\ge k_0).
\]
Define consecutive slabs by
\[
 s_k=\sum_{\ell=k_0}^{k-1}w_\ell,\qquad
 A_k=[s_k,s_{k+1}]\times Q',
\]
and put
\[
 \begin{aligned}
 z_{k,i}&=s_k+2ir_{j_k},
             &&0\le i\le M_k,\\
 E_*&=[0,1]\setminus
 \bigcup_{k\ge k_0}\bigcup_{i=0}^{M_k-1}
 (z_{k,i},z_{k,i+1}),\\
 f(t,y)&=L(1-\delta)\dist(t,E_*).
 \end{aligned}
\]
The distance to $E_*$ is $1$-Lipschitz and equals the
distance to the nearer endpoint on each removed
interval. Hence $f\in\G_\delta$ and
\[
 f(t,y)=L(1-\delta)\dist(t-s_k,2r_{j_k}\Z),
 \qquad (t,y)\in A_k.
\]
In particular, $f_\circ$ depends only on the first
coordinate, as does $f_+$ when $d\ge3$.

For $d=2$, apply Lemma~\ref{slab} to $f/L$ on $A_k$
at sample size $n_k$. For $d\ge3$, apply it on
$A_{j(n)}$ at sample size $n$.
In both cases the half-period satisfies \eqref{period}.
Returning to the original scale gives
\[
 \begin{aligned}
 d=2:\quad
 \sqrt{n_k}\,R_{n_k}(f_\circ)
 &\gtrsim w_k\sqrt{a_{n_k}}
 \asymp k^{-2}k^3=k\to\infty,\\
 d\ge3:\quad
 R_n(f)
 &\gtrsim w_{j(n)}n^{-1/d}
 \asymp\frac{n^{-1/d}}{\omega_{j(n)}}.
 \end{aligned}
\]
Since $j(n)=\lfloor(\log_2 n)/(2d)\rfloor$ for $d\ge3$,
the two choices of $\omega_k$ give \eqref{waves}
and \eqref{plus}.

Finally, since $w_k\le1$, the failure probabilities
in Lemma~\ref{slab} for the preceding choices of slabs
are bounded by
\[
 \begin{cases}
 2\exp\{-c n_k b_1(n_k)^2\}
 =2e^{-ca_{n_k}}\le2e^{-ck^6},&d=2,\\
 2\exp\{-c n b_1(n)^2\}
 =2e^{-cn^{1-2/d}},&d\ge3.
 \end{cases}
\]
Both bounds are summable. Under any coupling of the
samples across $n$, the first Borel--Cantelli lemma
therefore gives an event of probability one on which
the corresponding lower bounds hold with $R_n(f)$
replaced by
\[
 \inf_{g\in\M_n}\|g-f\|_P^2,
\]
along the subsequence $(n_k)$ for $d=2$ and for all
sufficiently large $n$ for $d\ge3$.
This completes the proof of Proposition~\ref{fixed}.

\section{A line of maximal slope}\label{lineproof}

We now prove Theorem~\ref{linear}. As in
Section~\ref{waveproof}, we work in the normalized model
with Lipschitz bound one and write $\sigma$ for the
rescaled noise standard deviation. Let $\mu(x)=x_1$.

The triangular waves used to establish the worst-case
lower bound in Section~\ref{fixedproof} have vanishing
amplitude. By contrast, the distance from $\mu$ to the
class of constant functions is bounded away from zero.
Indeed, for any $T\in L^2(P)$,
\[
 \begin{aligned}
 \inf_{c\in\R}\|\mu-c\|_P^2
 &\ge p_-\inf_{c\in\R}\int_0^1(t-c)^2\,dt
 =\frac{p_-}{12},\\
 \inf_{c\in\R}\|\mu-c-T\|_P
 &\ge\inf_{c\in\R}\|\mu-c\|_P-\|T\|_P
 \ge\sqrt{p_-/12}-\|T\|_P.
 \end{aligned}
\]
To obtain a nearby mean that admits perturbations of
either sign, we lower the slope on selected intervals.
We first bound the expected gain $\Phi(\mu)$ at the
original slope.

It suffices to prove
\begin{equation}\label{scaledline}
 \E\|e_\mu\|_P^2
 \asymp\E\|e_\mu\|_n^2
 \asymp\|\E e_\mu\|_P^2
 \asymp B_n,
\end{equation}
since returning to the original scale multiplies all
three quantities by $L^2$.

\subsection{Monotonicity and transverse variation}

For $g\in\mathcal L_1$, put
\[
 e=g-\mu,\qquad
 R=\|e\|_{2,Q}\le p_-^{-1/2}\|e\|_P.
\]
Write $x=(t,y)$ with $t=x_1$ and $y\in Q'$,
omitting the transverse coordinates when $d=1$.
For $0\le s<t\le1$ and $y,z\in Q'$, the Lipschitz
constraint gives
\begin{equation}\label{drop}
 \begin{aligned}
 e(t,y)-e(s,z)
 &\le\sqrt{(t-s)^2+|y-z|^2}-(t-s)\\
 &=\frac{|y-z|^2}
 {\sqrt{(t-s)^2+|y-z|^2}+t-s}
 \le\frac{|y-z|^2}{2(t-s)}.
 \end{aligned}
\end{equation}
Taking $y=z$ shows that $e$ is nonincreasing along
each line parallel to the first coordinate axis.
For $y\ne z$, the quadratic dependence on $|y-z|$
in \eqref{drop} also restricts the transverse
variation of $e$.

We will construct nonnegative random variables $U,V$,
depending only on $(X,\xi)$, such that almost surely,
simultaneously for all $g\in\mathcal L_1$,
\begin{equation}\label{slopeZ}
 |Z(e)|\le
 \begin{cases}
 U\|e\|_n,&d=1,\\
 UR+V,&d\ge2,
 \end{cases}
 \qquad
 \E U^2+\E V\lesssim B_n.
\end{equation}

\step{One dimension}
For $d=1$, the Lipschitz constraint is equivalent to
\[
 g\in\mathcal L_1
 \quad\Longleftrightarrow\quad
 0\le(-e)(t)-(-e)(s)\le2(t-s)
 \quad(0\le s<t\le1).
\]
The monotonicity of $-e$ follows from the linear
shift in \cite[(2)]{tak} applied to $-g$.
The additional upper bound on the increments gives
the constraints of isotonic regression under a
Lipschitz constraint \cite[(18)--(19)]{yw}.

For the upper bound in \eqref{slopeZ}, monotonicity
alone suffices. Relabel the observations, including
the noise variables, so that $X_1\le\cdots\le X_n$.
Then
\[
 e(X)\in\mathcal K
 =\{z\in\R^n:z_1\ge\cdots\ge z_n\}.
\]
For $\epsilon\in\{-1,1\}$, set
$z_\epsilon=\Pi_{\mathcal K}(\epsilon\xi)$.
Since $z_\epsilon+t e(X)\in\mathcal K$ for every
$t\ge0$, the projection inequality gives
\[
 \epsilon Z(e)
 \le\ip{z_\epsilon}{e}
 \le\|z_\epsilon\|_n\|e\|_n.
\]
Take
\[
 U=\max_{\epsilon\in\{-1,1\}}\|z_\epsilon\|_n,
 \qquad V=0.
\]
Conditional on the design, the reordered noise vector
still has distribution $N(0,\sigma^2I_n)$.
Reversing the coordinate order maps $\mathcal K$
onto the cone of nondecreasing sequences.
The formula for the statistical dimension of this
cone \cite[(1.18) and (1.21) in the arXiv version]{bellec}
therefore gives
\[
 \E_\xi U^2
 \le\sum_{\epsilon\in\{-1,1\}}
      \E_\xi\|z_\epsilon\|_n^2
 =\frac{2\sigma^2}{n}\sum_{i=1}^n\frac1i
 \le\frac{2\sigma^2a_n}{n}.
\]
This proves \eqref{slopeZ} for $d=1$.

\step{Oscillations on a band}
Suppose $d\ge2$ and put $D=d-1$.
The coarsest cell averages in the construction below
account for the unrestricted intercept, so we work
directly with $e$.

Consider a band $A=[w,2w]\times Q'$ with
$0<w\le1/4$. Define $A_w(y)\ge0$ and $R_w\ge0$ by
\[
 A_w(y)^2=\int_{w/4}^{3w}e(t,y)^2\,dt,\qquad
 R_w^2=\int_{Q'}A_w(y)^2\,dy.
\]
For $w/2\le t\le5w/2$, monotonicity gives
$|e(s,y)|\ge|e(t,y)|$ on $[t-w/4,t]$ if
$e(t,y)\ge0$ and on $[t,t+w/4]$ otherwise.
Both intervals lie in $[w/4,3w]$. Hence
\begin{equation}\label{bandheight}
 |e(t,y)|\le\frac{2A_w(y)}{\sqrt w}
 \quad(w/2\le t\le5w/2),\qquad
 \int_{Q'}A_w(y)\,dy\le R_w.
\end{equation}

Partition $[w,2w]$ into intervals $I=[a,b]$ of
common length $\lambda\le w/2$, with $w/\lambda\in\N$.
Let $B\subseteq Q'$ be nonempty with
$\diam B\le\sqrt D\,s$. For $t\in I$ and $y,z\in B$,
two applications of \eqref{drop} give
\[
 e(b+\lambda,z)-\frac{Ds^2}{2\lambda}
 \le e(t,y)
 \le e(a-\lambda,z)+\frac{Ds^2}{2\lambda}.
\]
Put
\[
 D_I(z)=e(a-\lambda,z)-e(b+\lambda,z)\ge0.
\]
For each fixed $z\in B$, the preceding bounds hold
throughout $I\times B$. Moreover, each enlarged
interval $[a-\lambda,b+\lambda]$ consists of three
consecutive intervals of length $\lambda$, so each
increment is counted at most three times when
summing over $I$. Together with \eqref{bandheight},
this gives
\begin{equation}\label{row}
 \begin{aligned}
 \osc_{I\times B}e
 &\le\inf_{z\in B}D_I(z)+\frac{Ds^2}{\lambda},\\
 \sum_I\int_{Q'}D_I(y)\,dy
 &\le3\int_{Q'}[e(w-\lambda,y)-e(2w+\lambda,y)]\,dy\\
 &\le\frac{12R_w}{\sqrt w}.
 \end{aligned}
\end{equation}

For the reflected band
$[1-2w,1-w]\times Q'$, apply the same argument to
\[
 -e(1-t,y)=1-g(1-t,y)-t,
\]
which satisfies \eqref{drop} since
$(t,y)\mapsto1-g(1-t,y)$ belongs to $\mathcal L_1$.
We use $R_w$ for the corresponding quantity on each
side, with the band understood from the context.

Summing over the bands on both sides with dyadic
widths $w=2^{-j}$, $j\ge2$, gives
\[
 \sum_A R_w^2\le8R^2.
\]
Indeed, for each $t>0$, the condition
$w/4\le t\le3w$ is equivalent to $t/3\le w\le4t$,
which allows at most four dyadic widths.
The same multiplicity bound holds for the reflected
bands.

\subsection{A noise bound on anisotropic grids}

We now prove \eqref{slopeZ} for $d\ge2$.
For $x>0$, write $\up{x}$ for the smallest integer
power of two greater than or equal to $x$. Define
\begin{equation}\label{gridscale}
 \begin{aligned}
 d=2:\quad
 &z=\up{(a_n/n)^{1/4}},\qquad \rho=z^{3/2},\\
 d\ge3:\quad
 &z=1,\qquad r=\up{n^{-1/(3d-1)}},\qquad \rho=r^2,\\
 &J_n=
 \begin{cases}
 a_n,&d=3,\\
 1,&d\ne3,
 \end{cases}
 \qquad w_{\min}=\up{\rho^{2/3}}.
 \end{aligned}
\end{equation}
By \eqref{S}, $B_n\asymp\rho^2J_n$.

Use the bands of the preceding subsection and their
reflections, with widths
\[
 w=2^jw_{\min}\le1/4,\qquad j=0,1,\ldots,
\]
together with the two end strips
\[
 [0,w_{\min}]\times Q',\qquad
 [1-w_{\min},1]\times Q'.
\]
For each end strip set $w=w_{\min}$ and $j=0$.
For all sufficiently large $n$, these regions partition
$Q$ up to common faces.
Throughout this subsection, $A$ denotes a band or an
end strip. We use half-open cells for summation and
their closures for oscillations.

\step{Choice of the grid}
Consider a rectangular grid on $A$ with side lengths
$(\ell,h,\ldots,h)$, where $\ell\le w/2$.
Write $v=\ell h^D$ for the cell volume and
$o_C=\osc_C e$ for the oscillation on a cell $C$.
On a band, applying \eqref{row} to each cell
$C=I\times B$ and using
$|B|\inf_{z\in B}D_I(z)\le\int_B D_I(z)\,dz$ gives
\begin{equation}\label{sumosc}
 \begin{aligned}
 \sum_C v o_C
 &\le\ell\sum_I\int_{Q'}D_I(y)\,dy
      +\frac{Dwh^2}{\ell}\\
 &\le\frac{12\ell R_w}{\sqrt w}
      +\frac{Dwh^2}{\ell}.
 \end{aligned}
\end{equation}

The two terms in \eqref{sumosc} determine the relative
side lengths of the cells. At the reference value
$R_w=\rho$, we balance them by requiring, before
rounding,
\[
 \frac{\ell\rho}{\sqrt w}
 =\frac{wh^2}{\ell}=\rho^2\gamma,
\]
where $\gamma$ may depend on $w$. Solving for
$\ell$ and $h$ gives
\[
 \ell=\rho\sqrt w\,\gamma,\qquad
 h=\rho^{3/2}w^{-1/4}\gamma,\qquad
 \ell h^D=\rho^{(3d-1)/2}w^{(3-d)/4}\gamma^d.
\]
We choose $\gamma$ so that this volume is independent
of $w$, and round both side lengths upwards to
powers of two. Specifically, set
\begin{equation}\label{ells}
 \begin{gathered}
 \theta=\frac{d-3}{4d},\qquad
 \gamma=(w/z)^\theta\le1,\\
 \ell=\up{\rho\sqrt w\,\gamma},\qquad
 h=\up{\rho^{3/2}w^{-1/4}\gamma},\\
 \frac{\ell}{\sqrt w}\asymp\rho\gamma,\qquad
 \frac{wh^2}{\ell}\asymp\rho^2\gamma,\\
 nv\asymp
 n\rho^{(3d-1)/2}w^{(3-d)/4}\gamma^d
 \asymp
 \begin{cases}
 a_n,&d=2,\\
 1,&d\ge3.
 \end{cases}
 \end{gathered}
\end{equation}
Indeed, $w^{(3-d)/4}\gamma^d=z^{(3-d)/4}$.
For $d=2$, we have $w_{\min}=z$ and
$nz^4\asymp a_n$, whereas for $d\ge3$,
$nr^{3d-1}\asymp1$. Since we round upwards,
$nv\ge a_n$ for $d=2$ and $nv\ge1$ for $d\ge3$.

Uniformly over the regions $A$,
\[
 \frac{\ell}{w}\lesssim\frac{\rho}{\sqrt w}=o(1),
 \qquad
 \frac h\ell\asymp\sqrt\rho\,w^{-3/4}\lesssim1.
\]
For each $A$, define
\[
 K=K(w)=\log_2\{w/(2\ell)\},\qquad
 \ell_k=2^k\ell,\qquad h_k=2^kh,
 \qquad 0\le k\le K.
\]
Since $w,\ell,h$ are powers of two and
\[
 \ell_K=w/2,\qquad
 h_K=\frac{wh}{2\ell}
 \asymp\sqrt\rho\,w^{1/4}<1
\]
for all sufficiently large $n$, the grids with side
lengths $(\ell_k,h_k,\ldots,h_k)$ tile $A$ exactly
at every level.

On an end strip, $w=w_{\min}\asymp\rho^{2/3}$ and
$h\asymp\ell$. Hence $\Lip(e)\le2$ gives
\[
 \sum_C v o_C\lesssim w\ell
 \lesssim\rho^2\gamma.
\]

\step{Noise within each region}
Let $e_k$ be the function equal to the Lebesgue
average of $e$ on each level-$k$ cell. On an end
strip set $R_w=0$.
Appendix~\ref{edges} constructs, for each $A$, a
nonnegative random variable $V_A$ such that
simultaneously for all $g\in\mathcal L_1$,
\begin{equation}\label{band}
 \begin{aligned}
 |Z_A(e-e_K)|
 &\le C\sigma T_j
 \left\{\frac{\ell R_w}{\sqrt w}
              +\frac{wh^2}{\ell}\right\}+V_A,\\
 \E V_A&\lesssim\sigma\rho^2\gamma,\qquad
 T_j=
 \begin{cases}
 j+1,&d=2,\\
 1,&d\ge3.
 \end{cases}
 \end{aligned}
\end{equation}

For $d\ge3$, the proof controls the total noise
weight over consecutive cells in a transverse
direction. For a union $I\times B$ of such cells,
\eqref{row} implies
\[
 D_I(y)\ge
 \osc_{I\times B}e-\frac{Ds^2}{\lambda}
 \qquad(y\in B),
\]
where $\lambda=|I|$ and $\diam B\le\sqrt D\,s$.
In dimension two, summing separate bounds over
the grid levels introduces an additional logarithmic
factor. We instead sum the signed coefficients of
each difference between adjacent cell averages
over all levels before taking absolute values.

\step{The coarsest cell averages}
Let $\mathcal D$ be the collection of all coarsest
cells over the bands and end strips. Write
\[
 \avg{e}{C}=\frac1{|C|}\int_C e,\qquad
 W_*^2=\sum_{C\in\mathcal D}\frac{Z_C(1)^2}{|C|}.
\]
By Cauchy--Schwarz and Jensen's inequality,
\begin{align*}
 \sum_A|Z_A(e_K)|
 &\le\sum_{C\in\mathcal D}|Z_C(1)|\,|\avg{e}{C}|\\
 &\le W_*
 \left(\sum_{C\in\mathcal D}|C|\avg{e}{C}^2\right)^{1/2}
 \le W_*R.
\end{align*}
Each region $A$ contains $2h_K^{-D}$ coarsest
cells. Since $\E Z_C(1)^2=\sigma^2P(C)/n$,
\begin{align*}
 \E W_*^2
 &=\frac{\sigma^2}{n}
   \sum_{C\in\mathcal D}\frac{P(C)}{|C|}\\
 &\le\frac{p_+\sigma^2}{n}\sum_A2h_K^{-D}\\
 &\lesssim\frac{\sigma^2}{n}
       \rho^{-D/2}w_{\min}^{-D/4}\\
 &\lesssim\frac{\sigma^2}{n}\rho^{-2D/3}
 \lesssim\sigma^2\rho^2.
\end{align*}
The last inequality follows from
$n\rho^{2+2D/3}\gtrsim1$. Indeed, for $d=2$,
$n\rho^{2+2D/3}=nz^4\asymp a_n$.
For $d\ge3$,
\[
 2+\frac{2D}{3}\le\frac{3d-1}{2},\qquad
 n\rho^{(3d-1)/2}=nr^{3d-1}\asymp1.
\]

\step{Summing over the regions}
For $q=1,2$, we have
\[
 \sum_A(T_j\gamma)^q\lesssim J_n.
\]
Indeed, for $d=2$,
$T_j\gamma=(j+1)2^{-j/8}$.
For $d=3$, each region has weight one and the
number of regions is of order $a_n$.
For $d\ge4$, $\theta>0$ and the sum over dyadic
widths is bounded by a convergent geometric series.

Using $\sum_A R_w^2\le8R^2$ and Cauchy--Schwarz,
we obtain
\[
 \sum_A T_j\gamma R_w
 \le\left(8\sum_A T_j^2\gamma^2\right)^{1/2}R
 \lesssim\sqrt{J_n}\,R.
\]
Combining \eqref{ells} and \eqref{band} with the
bound on the coarsest cell averages gives
\begin{align*}
 |Z(e)|
 &\le\sum_A|Z_A(e_K)|+\sum_A|Z_A(e-e_K)|\\
 &\le W_*R
      +C\sigma\rho\sum_A T_j\gamma R_w
      +C\sigma\rho^2\sum_A T_j\gamma
      +\sum_A V_A\\
 &\le\bigl(W_*+C\sigma\rho\sqrt{J_n}\bigr)R
      +C\sigma\rho^2J_n+\sum_A V_A.
\end{align*}
Thus we may take
\[
 U=W_*+C\sigma\rho\sqrt{J_n},\qquad
 V=C\sigma\rho^2J_n+\sum_A V_A.
\]
Since $T_j\ge1$,
\[
 \sum_A\E V_A
 \lesssim\sigma\rho^2\sum_A\gamma
 \lesssim\sigma\rho^2J_n.
\]
Consequently,
\[
 \E U^2+\E V\lesssim\rho^2J_n\asymp B_n,
\]
which proves \eqref{slopeZ} for $d\ge2$.

\subsection{A criterion for the risk and bias lower bounds}

We now take $e=e_\mu$. To transfer a lower bound on
$\E P_n(ev)$ to the population inner product
$P[(\E e)v]$, we need a more precise comparison of
empirical and population norms than the factor of
two in \eqref{normcomp}. Appendix~\ref{normone}
constructs a nonnegative random variable $W$,
depending only on the design, such that
\begin{equation}\label{Wnorm}
 \big|\|u\|_n-\|u\|_P\big|
 \le\Lip(u)W
 \quad\text{for all Lipschitz }u:Q\to\R,\qquad
 \E W^2=o(B_n).
\end{equation}

\step{An upper bound on the expected gain}
Since $\Lip(e)\le2$, \eqref{Wnorm} gives
\[
 \|e\|_{2,Q}
 \le p_-^{-1/2}\|e\|_P
 \le p_-^{-1/2}(\|e\|_n+2W).
\]
For $d\ge2$, combining \eqref{gain} and \eqref{slopeZ}
with this bound yields
\begin{align*}
 \tfrac12\|e\|_n^2
 &\le I_\mu
 =Z(e)-\tfrac12\|e\|_n^2\\
 &\le p_-^{-1/2}U(\|e\|_n+2W)
      +V-\tfrac12\|e\|_n^2\\
 &\le C(U^2+W^2)+V.
\end{align*}
For $d=1$, \eqref{slopeZ} gives directly
\[
 \tfrac12\|e\|_n^2
 \le I_\mu
 \le U\|e\|_n-\tfrac12\|e\|_n^2
 \le\tfrac12 U^2.
\]
Taking expectations and using \eqref{Wnorm} once more,
we obtain, in every dimension,
\begin{equation}\label{Phiup}
 \begin{aligned}
 \tfrac12\E\|e\|_n^2
 &\le\Phi(\mu)\le C_0B_n,\\
 \E\|e\|_P^2
 &\le2\E\|e\|_n^2+8\E W^2
 \lesssim B_n.
 \end{aligned}
\end{equation}

\step{A sufficient condition for the lower bounds}
We show that it suffices to construct a deterministic
function $v$ and a random function $T$ with measurable
$T(X)$ such that, for fixed constants $C_v,C_*>0$,
\begin{equation}\label{target}
 \begin{gathered}
 \mu+v+T\in\mathcal L_1\quad\text{a.s.},\qquad
 \Lip(v)\le C_v,\qquad
 \|v\|_P^2\le C_*B_n,\\
 \E F(T)\ge(C_0+1)B_n.
 \end{gathered}
\end{equation}
Indeed, by \eqref{direction} and \eqref{Phiup},
\begin{align*}
 B_n
 &\le\E F(T)-\Phi(\mu)\\
 &\le\E P_n(ev)\\
 &\le(\E\|e\|_n^2)^{1/2}\|v\|_P
 \le\sqrt{C_*B_n}\,(\E\|e\|_n^2)^{1/2}.
\end{align*}
Hence $\E\|e\|_n^2\ge B_n/C_*$.
Moreover, the reverse triangle inequality in $L^2$
and \eqref{Wnorm} give
\[
 \left|(\E\|e\|_P^2)^{1/2}
       -(\E\|e\|_n^2)^{1/2}\right|
 \le2(\E W^2)^{1/2}
 =o(\sqrt{B_n}).
\]
Together with \eqref{Phiup}, this proves
\[
 \E\|e\|_P^2\asymp\E\|e\|_n^2\asymp B_n.
\]

\step{The squared bias}
Suppose now that the fit is jointly measurable.
To retain the lower bound on the signed inner product
when replacing $P_n$ by $P$, use the polarization
identity
\[
 4ev=(e+v)^2-(e-v)^2.
\]
Since $\Lip(e\pm v)\le2+C_v$, \eqref{Wnorm} gives
\begin{align*}
 4\E|(P_n-P)(ev)|
 &\le\sum_\pm
 \E\big|\|e\pm v\|_n^2-\|e\pm v\|_P^2\big|\\
 &\le(2+C_v)\E\!\left[
 W\sum_\pm(\|e\pm v\|_n+\|e\pm v\|_P)
 \right]\\
 &\lesssim(\E W^2)^{1/2}\sqrt{B_n}
 =o(B_n).
\end{align*}
The last inequality follows from Cauchy--Schwarz,
\eqref{Phiup}, \eqref{target} and
$\E\|v\|_n^2=\|v\|_P^2$.

By Fubini's theorem,
$\E P(ev)=P[(\E e)v]$. Consequently,
\[
 B_n-o(B_n)
 \le P[(\E e)v]
 \le\|\E e\|_P\|v\|_P
 \le\sqrt{C_*B_n}\,\|\E e\|_P.
\]
Thus $\|\E e\|_P^2\gtrsim B_n$, while Jensen's
inequality and \eqref{Phiup} give
\[
 \|\E e\|_P^2\le\E\|e\|_P^2\lesssim B_n.
\]
This establishes \eqref{scaledline} whenever
\eqref{target} holds.

\subsection{Lowering the slope}

We now construct $v$ and $T$ satisfying \eqref{target}.
Throughout, we may take $C_v=1$. Fix a power of two
$M\ge8$, to be chosen sufficiently large at the end
of the proof. The constants in the lower bounds on
$\E F(T)$ below are independent of $M$, although the
threshold for $n$ may depend on $M$.

\step{The plane}
For $d=2$, recall that $\rho=z^{3/2}$ and
$B_n\asymp z^3$. Set
\[
 w=Mz,\qquad A=[0,w]\times[0,1],\qquad
 v(t)=(w-t)_+.
\]
Then $\Lip(v)\le1$, $\mu+v=\max\{w,t\}$ and
\[
 \|v\|_P^2
 \le p_+\int_0^w(w-t)^2\,dt
 =\frac{p_+w^3}{3}
 \lesssim M^3B_n.
\]
Since $w$ is a power of two and
$n^{-1/4}\le w\le1$ for all sufficiently large $n$,
we may tile $A$ by squares of side $w$.
Lemma~\ref{bump} with $m=1$ gives a random
$T\in C_c^\infty(A^\circ)$, extended by zero
outside $A$, such that
\begin{equation}\label{planetent}
 \begin{gathered}
 \Lip(T)\le1,\qquad T|_{\partial A}=0,\\
 \|T\|_\infty^2\lesssim n^{-1/2}a_n^{-1}=o(z^2),
 \qquad \E Z(T)\gtrsim\sigma wz^2.
 \end{gathered}
\end{equation}
The function $\mu+v+T$ equals $w+T$ on $A$ and
$t$ on $Q\setminus A$. Both pieces are $1$-Lipschitz
and agree at $t=w$, so splitting any segment at
the interface gives $\mu+v+T\in\mathcal L_1$
almost surely.

By the deterministic bound on $\|T\|_\infty$
in \eqref{planetent},
\begin{align*}
 \E\|T\|_n^2
 &\lesssim n^{-1/2}a_n^{-1}\E P_n(A)\\
 &\le p_+wn^{-1/2}a_n^{-1}
 =o(wz^2).
\end{align*}
Consequently,
\[
 \E F(T)
 =\E Z(T)-\tfrac12\E\|T\|_n^2
 \gtrsim wz^2
 =Mz^3
 \gtrsim MB_n.
\]

\step{The remaining dimensions}
For $d=1$, put $\rho=n^{-1/2}$.
For $d\ge3$, retain the definition of $\rho$ in
\eqref{gridscale}. Let
\[
 \mathcal W=
 \begin{cases}
 \{16^{-j}:j=0,1,\ldots,\ 16^{-j}\ge\sqrt\rho\},
       &d=1,3,\\
 \{1\},&d\ge4.
 \end{cases}
\]
Since $|\mathcal W|\asymp a_n$ for $d=1,3$,
we have $B_n\asymp\rho^2|\mathcal W|$ in all
these dimensions.

On each interval $I_w=[w/2,w]$, we lower the slope
of $\mu$ by
\[
 \eta_w=M^2\rho w^{-3/2}
 \le M^2\rho^{1/4}=o(1).
\]
Specifically, define
\[
 v(t)=\sum_{w\in\mathcal W}
       \eta_w|I_w\cap[t,1]|.
\]
The intervals $I_w$ are disjoint, so $\Lip(v)\le1$
for all sufficiently large $n$. Moreover, $\mu+v$
has slope $1-\eta_w$ on $I_w$ and slope one
outside these intervals.

Each summand in $v(t)$ is bounded by
$M^2\rho w^{-1/2}\ind_{\{t\le w\}}$.
The nonzero upper bounds form a geometric progression
with ratio four as $w$ decreases. Hence
\[
 v(t)^2
 \le\frac{16}{9}M^4\rho^2
 \sum_{w\in\mathcal W}w^{-1}\ind_{\{t\le w\}}.
\]
Integrating gives
\[
 \|v\|_P^2
 \lesssim M^4\rho^2|\mathcal W|
 \lesssim M^4B_n.
\]

\step{Construction of the perturbation}
Peng \cite[(B.39)]{peng} uses tents on cubes
containing exactly one design point, with that point
in the concentric cube of half the side length.
Here we use every cell and determine the sign of
each tent from the weighted sum of the noise
variables in that cell. The regression function
generating the observations remains $\mu$.

For each $w\in\mathcal W$, partition
$I_w\times[0,1]^{d-1}$ into rectangular cells with
side lengths $(\ell,h,\ldots,h)$ and volume
$V_w=\ell h^{d-1}$, where
\[
 \begin{array}{c|ccc}
       &\ell&h&V_w\\ \hline
 d=1   &w/(2M)&1&\ell\\
 d\ge3 &\rho\sqrt w&\rho^{3/2}w^{-1/4}&r^{3d-1}.
 \end{array}
\]
For $d=1$, the partition consists of $M$ intervals
and $nV_w\ge n^{3/4}/(2M)$.
For $d\ge3$, either $d=3$ or $w=1$, so
\[
 V_w
 =r^{3d-1}w^{(3-d)/4}
 =r^{3d-1},\qquad
 1\le nV_w<2^{3d-1}.
\]
Moreover,
\[
 \frac{\ell}{w}\le\rho^{3/4},\qquad
 h\le\rho^{11/8}.
\]
Since $r$ is a power of two and each $w$ is a
power of $16$, all side lengths are powers of two.
Thus the cells tile each band exactly for all
sufficiently large $n$.

For a constant $c>0$ to be specified, set
\[
 a_w=\frac{cM\rho^2\sqrt{nV_w}}{w}.
\]
For each cell $C$ with center $z_C$ and side lengths
$(s_1,\ldots,s_d)=(\ell,h,\ldots,h)$, define
\[
 T_C(x)=a_w\left(
 1-2\max_{1\le i\le d}\frac{|x_i-z_{C,i}|}{s_i}
 \right)_+,\qquad
 T=\sum_C\sgn\{Z(T_C)\}T_C,
\]
where the sum extends over the cells in all bands.

\step{Feasibility}
The following ratios control the slopes of the tents
and their contribution to the quadratic term in $F$.
\[
 \begin{array}{c|ccc}
 &\dfrac{a_w}{\eta_w\ell}
 &\dfrac{a_w}{\sqrt{\eta_w}h}
 &a_w\sqrt{nV_w}\\[6pt] \hline
 d=1
 &c\sqrt{2/M}
 &\text{--}
 &c/2\\[3pt]
 d\ge3
 &c\sqrt{nV_w}/M
 &c\sqrt{nV_w}
 &cM\rho^2nV_w/w
 \end{array}
\]
For $d\ge3$, the last entry satisfies
\[
 a_w\sqrt{nV_w}
 \le 2^{3d-1}cM\rho^{3/2}=o(1)
\]
uniformly over $w\in\mathcal W$ for fixed $M$.

Choose $c>0$ sufficiently small, independently of
$M$, so that the first two ratios, whenever defined,
are at most $1/8$. On each affine piece of a tent,
at most one partial derivative is nonzero. Hence
\[
 |\partial_1T|\le\frac{2a_w}{\ell}
 \le\frac{\eta_w}{4},\qquad
 |\nabla_yT|\le\frac{2a_w}{h}
 \le\frac{\sqrt{\eta_w}}4,
\]
with the second bound omitted for $d=1$.
Since $0\le\eta_w\le1$ for all sufficiently large $n$,
we obtain on each affine piece in the band
\begin{align*}
 |\nabla(\mu+v+T)|^2
 &\le(1-3\eta_w/4)^2+\eta_w/16\\
 &=1-\frac{\eta_w(23-9\eta_w)}{16}
 \le1.
\end{align*}
Outside the bands, $T=0$ and $\mu+v$ has slope one.
The tents vanish on all cell faces, so $\mu+v+T$
is continuous. Splitting each segment at the
boundaries of the affine pieces gives
$\mu+v+T\in\mathcal L_1$ almost surely.

\step{The expected gain}
Each $T_C$ is bounded by $a_w$ and is at least
$a_w/2$ on the concentric rectangle with half the
side lengths of $C$, whose volume is $2^{-d}V_w$.
Since $nV_w\ge1$ for all sufficiently large $n$,
\eqref{onescale} gives
\[
 \E|Z(T_C)|\ge c_1\sigma a_w\sqrt{V_w/n},
 \qquad
 \E\|T_C\|_n^2=PT_C^2\le p_+V_wa_w^2,
\]
where $c_1>0$ is independent of $M$ and $w$.
Consequently,
\begin{align*}
 \E|Z(T_C)|-\tfrac12\E\|T_C\|_n^2
 &\ge\frac{V_wa_w}{\sqrt{nV_w}}
 \left(c_1\sigma-\tfrac12p_+a_w\sqrt{nV_w}\right)\\
 &\ge c_2\frac{V_wa_w}{\sqrt{nV_w}}
\end{align*}
for some $c_2>0$ independent of $M$ and $w$.
For $d=1$, the last inequality follows by decreasing
$c$ if necessary, since $a_w\sqrt{nV_w}=c/2$.
For $d\ge3$, it follows from
$a_w\sqrt{nV_w}=o(1)$ uniformly over $\mathcal W$.

Distinct tents have disjoint interiors and vanish
on their boundaries. Thus
\[
 Z(T)=\sum_C|Z(T_C)|,\qquad
 \|T\|_n^2\le\sum_C\|T_C\|_n^2.
\]
Each band contains $w/(2V_w)$ cells. Summing the
preceding bounds gives
\begin{align*}
 \E F(T)
 &\ge\sum_{w\in\mathcal W}
       \frac{w}{2V_w}
       \frac{c_2V_wa_w}{\sqrt{nV_w}}\\
 &=\tfrac12c_2cM\rho^2|\mathcal W|
 \gtrsim MB_n.
\end{align*}

In every dimension, the construction gives
$\Lip(v)\le1$, $\|v\|_P^2\lesssim M^4B_n$ and
$\E F(T)\ge c_3MB_n$ for some $c_3>0$ independent
of $M$. Choose $M$ sufficiently large that
$c_3M\ge C_0+1$. Then \eqref{target} holds with
$C_v=1$ and a fixed $C_*$ that may depend on $M$.
This proves \eqref{scaledline} and hence
Theorem~\ref{linear} after rescaling.

\section{Variance bounds for Lipschitz least squares}
\label{proofvar}

We prove Theorem~\ref{variance} in the original units.
Throughout this section, $P$ may be any probability
measure on $Q$, and $f\in\mathcal L_L$.
To account for randomness in both the design and the
noise, we delete one observation at a time and refit.
The key step is to control, at each fixed design point,
the cumulative effect of all $n$ deletions.

\subsection{Order preservation and the effect of deleting
one observation}

Let $\pi_X=\Pi_{K_X}$ denote the Euclidean projection
onto the feasible set in \eqref{qp}. We first show
that $\pi_X$ preserves the coordinatewise order.
Suppose $y,z\in\R^n$ satisfy $y\le z$ coordinatewise,
and put $p=\pi_X(y)$ and $q=\pi_X(z)$.
Since the coordinatewise minimum and maximum preserve
the pairwise Lipschitz constraints, both $p\wedge q$
and $p\vee q$ belong to $K_X$. Hence
\[
 \begin{aligned}
 0&\le |y-p\wedge q|^2+|z-p\vee q|^2
       -|y-p|^2-|z-q|^2\\
 &=-2\sum_{j:p_j>q_j}(z_j-y_j)(p_j-q_j)
 \le0.
 \end{aligned}
\]
Uniqueness of the projection gives $p=p\wedge q\le q$.

Since $K_X$ is invariant under addition of a constant
vector, translation equivariance and minimization
over constant shifts give
\[
 \pi_X(y+c\ind)=\pi_X(y)+c\ind,\qquad
 \sum_{j=1}^n\{\pi_X(y)\}_j=\sum_{j=1}^n y_j.
\]
Let $e=\widehat f_n-f$, $e_j=e(X_j)$ and
$B=2L\sqrt d$. Since $\Lip(e)\le2L$, for every
$x\in Q$ we have
\begin{equation}\label{shift}
 \begin{gathered}
 P_ne=\bar\xi,\qquad
 |e(x)-\bar\xi|
 \le\frac1n\sum_{j=1}^n|e(x)-e_j|
 \le B,\\
 \E_\xi e(x)^2\le2B^2+2\sigma^2/n.
 \end{gathered}
\end{equation}

\step{Deleting one observation}
Suppose $n\ge2$. For each $i$, delete $(X_i,Y_i)$,
refit on the remaining observations and extend the
fitted vector to $Q$ by the minimum formula following
\eqref{qp}. Denote the resulting estimator by
$\widehat f^{(-i)}$ and put
$e^{(-i)}=\widehat f^{(-i)}-f$.

Fix $i$ and define
\[
 \begin{aligned}
 m_i&=\frac1{n-1}\sum_{k\ne i}\xi_k,\qquad
 w_i=\xi_i-m_i,\qquad
 r_k=\xi_k-m_i\quad(k\ne i),\\
 b_i&=e^{(-i)}(X_i)-m_i,\qquad
 \Delta_{ij}=e_j-e^{(-i)}(X_j).
 \end{aligned}
\]
Write $\PP^0$ and $\E^0$ for probability and
expectation conditional on $X$ and $(r_k)_{k\ne i}$.
By translation equivariance of both the projection
and the extension, $b_i$ is fixed under this
conditioning. Applying \eqref{shift} to the sample
with observation $i$ removed gives $|b_i|\le B$.

For $k\ne i$,
\[
 \E_\xi(w_i r_k)
 =-\frac{\sigma^2}{n-1}+\frac{\sigma^2}{n-1}=0.
\]
Joint Gaussianity therefore gives
\[
 w_i\sim N\left(0,\frac{n\sigma^2}{n-1}\right)
 \quad\text{under }\PP^0.
\]

For $s\in\R$, define the response vector $y^{(i)}(s)$
and the corresponding fitted errors by
\[
 y_k^{(i)}(s)=f(X_k)+
 \begin{cases}
 r_k,&k\ne i,\\
 s,&k=i,
 \end{cases}
 \qquad
 h_{ij}(s)=\{\pi_X(y^{(i)}(s))\}_j-f(X_j).
\]
Since $y^{(i)}(w_i)=Y-m_i\ind$, translation
equivariance gives
\[
 h_{ij}(w_i)=e_j-m_i.
\]
At $s=b_i$, consider the feasible vector
\[
 q_j=\widehat f^{(-i)}(X_j)-m_i,\qquad 1\le j\le n.
\]
Its restriction to the remaining observations
minimizes their residual sum of squares, and
$q_i=y_i^{(i)}(b_i)$. Thus $q$ also minimizes the
full residual sum of squares. By uniqueness,
\[
 h_{ij}(b_i)=e^{(-i)}(X_j)-m_i.
\]

Order preservation implies that every $h_{ij}$ is
nondecreasing. Moreover, preservation of the sum
and $\sum_{k\ne i}r_k=0$ give
\[
 \sum_{j=1}^n h_{ij}(s)=s.
\]
Consequently, the differences
$\Delta_{ij}=h_{ij}(w_i)-h_{ij}(b_i)$ are either
all nonnegative or all nonpositive, and
\begin{equation}\label{deletion}
 \begin{aligned}
 \sum_{j=1}^n|\Delta_{ij}|
 &=\left|\sum_{j=1}^n
   \{h_{ij}(w_i)-h_{ij}(b_i)\}\right|\\
 &=|w_i-b_i|
 =|Y_i-\widehat f^{(-i)}(X_i)|.
 \end{aligned}
\end{equation}

\step{Summing over deletions at a fixed coordinate}
Fix $j$. For each $i$, set
\[
 a_i=|w_i|\vee B,\qquad
 H_{ij}(t)=t\{h_{ij}(t)-h_{ij}(-t)\},
 \qquad t\ge0.
\]
By monotonicity and preservation of the sum,
\[
 0\le h_{ij}(t)-h_{ij}(s)\le t-s
 \qquad(s\le t).
\]
Thus $H_{ij}$ is nonnegative and nondecreasing,
with $H_{ij}(t)\le2t^2$. Since both $w_i$ and $b_i$
belong to $[-a_i,a_i]$, we have
\[
 |w_i-b_i|\,|\Delta_{ij}|
 \le2a_i\{h_{ij}(a_i)-h_{ij}(-a_i)\}
 =2H_{ij}(a_i).
\]

Let $G\sim N(0,\sigma^2)$ and put
$p_0=\PP(|G|\ge B)>0$. The conditional distribution
of $w_i$ gives $\PP^0(|w_i|\ge B)\ge p_0$.
On $\{|w_i|<B\}$, $H_{ij}(a_i)=H_{ij}(B)$.
Hence, by monotonicity and symmetry,
\begin{align*}
 \E^0 H_{ij}(a_i)
 &\le\E^0[H_{ij}(|w_i|)\mid |w_i|\ge B]\\
 &\le\frac1{p_0}\E^0 H_{ij}(|w_i|)\\
 &=\frac2{p_0}\E^0[w_i h_{ij}(w_i)].
\end{align*}
Taking expectations over the centered noises
$(r_k)_{k\ne i}$ and using $h_{ij}(w_i)=e_j-m_i$
gives
\[
 \E_\xi[|w_i-b_i|\,|\Delta_{ij}|]
 \le\frac4{p_0}\E_\xi[w_i(e_j-m_i)].
\]

The term involving the fitted error $e_j$ cancels
upon summation over $i$. Indeed,
\[
 w_i=\frac{n}{n-1}(\xi_i-\bar\xi),\qquad
 m_i=\bar\xi-\frac{w_i}{n},\qquad
 \sum_{i=1}^n w_i=0,
\]
and therefore
\[
 \sum_{i=1}^n w_i(e_j-m_i)
 =(e_j-\bar\xi)\sum_{i=1}^n w_i
   +\frac1n\sum_{i=1}^n w_i^2
 =\frac1n\sum_{i=1}^n w_i^2.
\]
It follows that
\begin{equation}\label{V2}
 \begin{aligned}
 \sum_{i=1}^n
 \E_\xi[|w_i-b_i|\,|\Delta_{ij}|]
 &\le\frac4{p_0n}\sum_{i=1}^n\E_\xi w_i^2\\
 &=\frac{4n\sigma^2}{p_0(n-1)}
 \le\frac{8\sigma^2}{p_0}.
 \end{aligned}
\end{equation}
This bound holds for every design and every
$j\in\{1,\ldots,n\}$.

\subsection{From weighted empirical errors to pointwise variance}

\step{Weighted empirical errors}
For a deterministic $\varphi\in L^2(P)$, put
\[
 I_j=\varphi(X_j),\qquad
 S=\sum_{j=1}^n I_j e_j=nP_n(\varphi e).
\]
For $n=1$, we have $S=\varphi(X_1)\xi_1$ and hence
$\Var S=\sigma^2P(\varphi^2)$.
Suppose now that $n\ge2$ and define
\[
 S^{(-i)}=\sum_{j\ne i}I_j e^{(-i)}(X_j),\qquad
 D_i=S-S^{(-i)}.
\]
By \eqref{shift}, applied to the full and reduced samples,
$S$ and $S^{(-i)}$ are square integrable.
Since $S^{(-i)}$ depends only on the observations other
than the $i$th, the Efron--Stein inequality \cite{efron},
in the form given in \cite[Theorem~3.1]{blm}, yields
\[
 \Var S\le\sum_{i=1}^n\E D_i^2.
\]
By the definition of $\Delta_{ij}$, the Cauchy--Schwarz
inequality and \eqref{deletion},
\[
 \begin{aligned}
 D_i
 &=I_i e^{(-i)}(X_i)+\sum_{j=1}^n I_j\Delta_{ij},\\
 \left|\sum_{j=1}^n I_j\Delta_{ij}\right|^2
 &\le\left(\sum_{j=1}^n|\Delta_{ij}|\right)
       \left(\sum_{j=1}^n I_j^2|\Delta_{ij}|\right)\\
 &=|w_i-b_i|\sum_{j=1}^n I_j^2|\Delta_{ij}|.
 \end{aligned}
\]
Since $|e^{(-i)}(X_i)|\le B+|m_i|$ and
$\E[I_i^2m_i^2]=P(\varphi^2)\sigma^2/(n-1)$,
summing over $i$ and applying \eqref{V2} at each fixed
$j$ gives
\[
 \begin{aligned}
 \Var S
 &\le 2\sum_{i=1}^n\E[I_i^2(B+|m_i|)^2]\\
 &\quad+2\sum_{j=1}^n\E_X\!\left[
 I_j^2\sum_{i=1}^n
 \E_\xi\{|w_i-b_i|\,|\Delta_{ij}|\}\right]\\
 &\lesssim nP(\varphi^2).
 \end{aligned}
\]
Dividing by $n^2$ proves the first inequality in
\eqref{V}.

\step{Pointwise variance}
Fix $x\in Q$ and $0<h\le1$. Take
\[
 A=Q\cap B(x,h),\qquad
 \varphi=\ind_A,\qquad p_h=P(A)>0,\qquad
 N=\sum_{j=1}^n I_j\sim\operatorname{Bin}(n,p_h).
\]
We normalize by the expected count $np_h$ so that the
resulting statistic is defined even when $N=0$.
Since $\Lip(e)\le2L$,
\[
 \begin{aligned}
 \left|\frac{S}{np_h}-e(x)\right|
 &\le\frac1{np_h}\sum_{j=1}^n
 I_j|e_j-e(x)|
 +\left|\frac{N}{np_h}-1\right||e(x)|\\
 &\le2Lh\,\frac{N}{np_h}
 +\left|\frac{N}{np_h}-1\right||e(x)|.
 \end{aligned}
\]
Conditional on $X$, the count $N$ is fixed and
$\E_\xi e(x)^2\lesssim1$ by \eqref{shift}.
Using
\[
 \E\left(\frac{N}{np_h}-1\right)^2
 =\frac{1-p_h}{np_h},
\]
we obtain
\[
 \begin{aligned}
 \E\left(\frac{S}{np_h}-e(x)\right)^2
 &\lesssim h^2\E\left(\frac{N}{np_h}\right)^2
 +\E\left(\frac{N}{np_h}-1\right)^2\\
 &\lesssim h^2\left(1+\frac1{np_h}\right)
 +\frac1{np_h}
 \lesssim h^2+\frac1{np_h}.
 \end{aligned}
\]
The first inequality in \eqref{V}, with
$P(\varphi^2)=p_h$, now gives
\[
 \begin{aligned}
 \Var_f\{\widehat f_n(x)\}
 &=\Var_f\{e(x)\}\\
 &\le\frac{2\Var S}{(np_h)^2}
 +2\E\left(\frac{S}{np_h}-e(x)\right)^2\\
 &\lesssim h^2+\frac1{np_h}.
 \end{aligned}
\]
This proves the second inequality in \eqref{V}.

If $p\ge p_->0$ almost everywhere on $Q$, then
$p_h\gtrsim h^d$ uniformly over $x\in Q$ and
$0<h\le1$. Indeed, $Q\cap B(x,h)$ contains an
axis-aligned cube of side $h/(2\sqrt d)$ with $x$
as a vertex. Taking $h=n^{-1/(d+2)}$ gives
\eqref{V1} and completes the proof of
Theorem~\ref{variance}.

\step{Consequences for the squared bias}
We return to the design assumptions in \eqref{model}.
For every slab $A$ and regression function $f$ covered
by Lemma~\ref{slab}, after restoring the original scale,
we have $P(A)\le p_+w$ and $R_n(f;A)\gtrsim wb_1$,
even when the slab contains only one period.
Thus \eqref{bv} gives
\[
 \begin{aligned}
 0\le1-\frac{\Bias_n(f;A)}{R_n(f;A)}
 &\lesssim\frac{P(A)q_1}{R_n(f;A)}
 \lesssim\frac{q_1}{b_1}\\
 &=
 \begin{cases}
 a_n^{-1/2},&d=2,\\
 n^{-(d-2)/[d(d+2)]},&d\ge3
 \end{cases}
 \longrightarrow0.
 \end{aligned}
\]
Consequently,
$\Bias_n(f;A)\sim R_n(f;A)\gtrsim wb_1$.

For the fixed functions in Proposition~\ref{fixed},
the construction in Section~\ref{fixedproof} gives,
when $d=2$,
\[
 \frac{n_k^{-1/2}}{R_{n_k}(f_\circ)}
 \lesssim k^{-1}\longrightarrow0.
\]
For $d\ge3$, \eqref{waves} and \eqref{plus} give
\[
 \begin{aligned}
 \frac{q_1}{R_n(f_\circ)}
 &\lesssim n^{-(d-2)/[d(d+2)]}(\log n)^2,\\
 \frac{q_1}{R_n(f_+)}
 &\lesssim n^{-(d-2)/[d(d+2)]}
 \log n\,(\log\log n)^2.
 \end{aligned}
\]
Both bounds tend to zero. Finally, for the line
$f_0(x)=Lx_1$ and $d\ge6$, \eqref{S} yields
\[
 \frac{q_1}{R_n(f_0)}
 \asymp n^{-2(d-5)/[(d+2)(3d-1)]}
 \longrightarrow0.
\]
Applying \eqref{bv} with $A=Q$ proves the remaining
asymptotic equivalences between squared bias and risk.

\appendix
\section*{Appendices}

\section{Perturbations and differences of averages}
\label{multiscale}

For bounds on empirical processes indexed by classes of
smooth functions, see Kloeckner \cite{kl} and Schreuder
\cite{sch}. At the critical dimension $d=2m$, the factor
$\sqrt{\log n}$ arises in both our lower and upper bounds.
For the lower bound, we combine perturbations over
$J\asymp\log n$ scales while keeping the supremum norm
of the $m$th derivative of their sum of order at most
$\sqrt J$. For the upper bound, we represent point
evaluations through differences of averages over nested
cubes. The resulting integral kernel has squared $L^2$
norm of order at most $J$.

\subsection{Perturbations at a single scale}

\step{A single cell}
Under the density bounds in \eqref{model}, let
$C\subseteq\X$ be a deterministic rectangle of volume
$v$ with $nv\ge c_*>0$. Let $u_C$ be a deterministic
measurable function satisfying
\[
 |u_C|\le a\ind_C,\qquad
 |u_C|\ge ca\quad\text{on }G_C,
\]
where $a>0$, $c>0$ is fixed and $G_C\subseteq C$ is a
deterministic measurable set with $|G_C|\ge cv$.
Put
\[
 B_C=Z(u_C),\qquad N_C=nP_n(G_C),\qquad
 \mu_C=\E N_C=nP(G_C)\asymp nv.
\]
Conditional on $X$, the variable $B_C$ is centered
Gaussian with variance $\sigma^2P_nu_C^2/n$. Hence
\[
 \begin{aligned}
 \E B_C^2
 &=\frac{\sigma^2}{n}Pu_C^2
 \asymp\frac{\sigma^2a^2v}{n},\\
 \E_\xi|B_C|
 &=\sigma\sqrt{\frac{2P_nu_C^2}{\pi n}}
 \gtrsim\frac{\sigma a\sqrt{N_C}}{n}.
 \end{aligned}
\]
Since $N_C\sim\operatorname{Bin}(n,P(G_C))$,
H\"older's inequality gives
\[
 \mu_C
 \le(\E\sqrt{N_C})^{2/3}(\E N_C^2)^{1/3}
 \le(\E\sqrt{N_C})^{2/3}
    (\mu_C^2+\mu_C)^{1/3}.
\]
Consequently,
\begin{equation}\label{onescale}
 \begin{gathered}
 \E\sqrt{N_C}
 \ge\frac{\mu_C}{\sqrt{1+\mu_C}}
 \gtrsim\sqrt{nv},\\
 \E|B_C|\asymp\|B_C\|_{L^2}
 \asymp\sigma a\sqrt{v/n}.
 \end{gathered}
\end{equation}
The implicit constants depend only on $c_*,c,p_-$
and $p_+$.

\step{A collection of cubes}
Let $m\in\{1,2\}$. For a cube $C=z_C+[0,s]^d$, set
\[
 u_C(x)=s^m b\left(\frac{x-z_C}{s}\right),
\]
where $b:\R^d\to\R$ is a bounded measurable function
supported on $[0,1]^d$, vanishes on its boundary and
is bounded away from zero in absolute value on a set
of positive Lebesgue measure. A smooth choice is
\[
 b(x)=\omega\left(1-16
       \left|x-\tfrac12\ind\right|^2\right),
 \qquad
 \omega(t)=
 \begin{cases}
 e^{-1/t},&t>0,\\
 0,&t\le0.
 \end{cases}
\]
In particular, this choice satisfies
$b\in C_c^\infty((0,1)^d)$.

Let $\mathcal D$ be a nonempty deterministic collection
of cubes in $\X$ with disjoint interiors and common side
length $s\asymp n^{-1/d}$. Put
\[
 A=\bigcup_{C\in\mathcal D}C,\qquad
 T=\sum_{C\in\mathcal D}\sgn(B_C)u_C.
\]
Since the functions $u_C$ vanish on the cell faces,
\[
 \|T\|_\infty\le s^m\|b\|_\infty,\qquad
 V:=Z_A(T)=\sum_{C\in\mathcal D}|B_C|.
\]
Applying \eqref{onescale} with $v=s^d$ and
$a=s^m\|b\|_\infty$, and using
$|\mathcal D|=|A|s^{-d}$, we obtain
\[
 \begin{aligned}
 \E V
 &=\sum_{C\in\mathcal D}\E|B_C|
 \asymp\frac{\sigma|A|s^{m-d/2}}{\sqrt n}
 \asymp\sigma|A|n^{-m/d},\\
 \|V\|_{L^2}
 &\le\sum_{C\in\mathcal D}\|B_C\|_{L^2}
 \lesssim\sigma|A|n^{-m/d}.
 \end{aligned}
\]
Thus $\E V\asymp\|V\|_{L^2}$, and the Paley--Zygmund
inequality gives
\[
 \PP\{V\ge\E V/2\}
 \ge\frac{(\E V)^2}{4\E V^2}\gtrsim1.
\]

For the smooth profile above,
$T\in C_c^\infty(A^\circ)$ and
\[
 \|D^iT\|_\infty
 \le s^{m-i}\|D^ib\|_\infty,
 \qquad 0\le i\le m,
\]
where $D^0T=T$ and derivative arrays are equipped with
the Euclidean norm.

For $m=1$, we may alternatively take
\[
 u_C(x)=\ind_C(x)\dist(x,\partial C).
\]
Each $u_C$ is $1$-Lipschitz and vanishes on $\partial C$.
Splitting any line segment at the cell faces gives
$\Lip(T)\le1$.

\subsection{Multiscale perturbations at the critical dimension}

\begin{lemma}\label{bump}
Let $m\in\{1,2\}$, $d=2m$ and $c_0>0$.
Let $A\subseteq\X$ be a deterministic union of
axis-aligned cubes with disjoint interiors and common
side length $a\ge n^{-1/(4m)}$. Suppose that
$|A|\ge c_0n^{-1/(4m)}$ and that the density bounds
in \eqref{model} hold on $A$.

For all sufficiently large $n$, there exists a random
function $T\in C_c^\infty(A^\circ)$ satisfying
\begin{equation}\label{criticalbump}
 \begin{gathered}
 \|D^mT\|_\infty\le1,\qquad
 \|D^iT\|_\infty
 \lesssim\frac{n^{-(m-i)/(4m)}}{\sqrt{a_n}}
 \quad(0\le i<m),\\
 Z_A(T)\ge0,\qquad
 \E Z_A(T)\asymp\|Z_A(T)\|_{L^2}
 \asymp\sigma|A|\sqrt{a_n/n},\\
 \PP\{Z_A(T)\ge c\sigma|A|\sqrt{a_n/n}\}
 \ge1-C\exp(-c'n^{1/5}).
 \end{gathered}
\end{equation}
The derivative bounds and the inequality $Z_A(T)\ge0$
hold almost surely. All constants and the threshold for
$n$ depend only on $m,c_0,p_-$ and $p_+$.

The result also applies to a fixed cube in rotated
coordinates. Taking $c_0=1$, it applies to any slab
$[a_0,a_0+w]\times[0,1]^{d-1}$ of dyadic width
$w\ge n^{-1/(4m)}$ contained in $\X$, since such a
slab can be tiled by cubes of side $w$. In particular,
the width condition holds for $w\ge(\log n)^{-4}$
and all sufficiently large $n$.
\end{lemma}

\begin{proof}
We combine perturbations over $J\asymp\log n$ scales.
Choosing their signs separately maximizes the contribution
of each perturbation to the noise term, but the supremum
norm of the resulting $m$th derivative may be of order
$J$. We use a stopping rule to reduce this bound to
order $\sqrt J$ while retaining a fixed fraction of the
cubes at each scale. For a related stopping argument
in planar Poisson matching, see Huesmann, Mattesini and
Otto \cite[(2.42)--(2.46)]{hmo}.

\step{Dyadic partitions}
Subdivide the original cubes by successively bisecting
each coordinate until the first side length $s_1$
satisfying
\[
 \tfrac12 n^{-1/(4m)}<s_1\le n^{-1/(4m)}.
\]
Set $s_j=2^{1-j}s_1$ and let $J$ be the largest
integer such that $s_J\ge n^{-2/(5m)}$.
Write $\mathcal D_j$ for the resulting partition of
$A$ into cubes of side $s_j$ and
$M_j=|\mathcal D_j|$. Since $d=2m$,
\[
 \begin{gathered}
 J=\frac{3}{20m}\log_2 n+O(1),\qquad
 n^{1/5}\le ns_j^d\le n^{1/2},\\
 M_j=|A|s_j^{-d}
 \ge c_0n^{1/2-1/(4m)}
 \ge c_0n^{1/4},
 \qquad 1\le j\le J.
 \end{gathered}
\]

For each $C=z_C+[0,s_j]^d\in\mathcal D_j$, use the
smooth profile $b$ from the preceding subsection and put
\[
 u_C(x)=s_j^m b\left(\frac{x-z_C}{s_j}\right),
 \qquad B_C=Z(u_C).
\]
By \eqref{onescale} and $d=2m$,
\[
 \E|B_C|\asymp\|B_C\|_{L^2}
 \asymp\sigma s_j^m\sqrt{\frac{s_j^d}{n}}
 =\frac{\sigma|C|}{\sqrt n},
\]
uniformly over all cubes and levels.

\step{An $L^2$ bound for the derivatives}
For arbitrary coefficients $\alpha_C\in[-1,1]$, define
\[
 V_j=\sum_{C\in\mathcal D_j}\alpha_C D^mu_C,
 \qquad U_j=\sum_{i=1}^j V_i,\qquad U_0=0.
\]
Since each $u_C$ is compactly supported in $C^\circ$,
integration of its derivatives gives
\[
 \int_C V_j(x)\,dx=0,\qquad C\in\mathcal D_j.
\]
By scaling, there is a constant $C_b>0$, depending
only on the profile and the dimension, such that
\[
 \|V_j\|_\infty\le C_b,\qquad
 \|DV_j\|_\infty\le\frac{C_b}{\sqrt d\,s_j}.
\]
Consequently, for $C\in\mathcal D_j$ and $i<j$,
\[
 \osc_C V_i\le C_b\frac{s_j}{s_i}
 =C_b2^{i-j},\qquad
 \osc_C U_{j-1}
 \le C_b\sum_{i<j}2^{i-j}\le C_b.
\]

Let $x_C$ denote the center of $C$.
Using the vanishing integral of $V_j$ on each
$C\in\mathcal D_j$, we obtain, for $i<j$,
\[
 \begin{aligned}
 \left|\int_A\langle V_i,V_j\rangle\right|
 &=
 \left|\sum_{C\in\mathcal D_j}
 \int_C\langle V_i-V_i(x_C),V_j\rangle\right|\\
 &\le C_b\sum_{C\in\mathcal D_j}|C|\osc_C V_i\\
 &\le C_b^2\,2^{i-j}|A|.
 \end{aligned}
\]
Here $\langle\cdot,\cdot\rangle$ denotes the Euclidean
inner product on derivative arrays. Summing over the
levels gives
\begin{equation}\label{stop}
 \begin{aligned}
 \int_A|U_k|^2
 &=\sum_{j=1}^k\int_A|V_j|^2
 +2\sum_{1\le i<j\le k}\int_A\langle V_i,V_j\rangle\\
 &\le C_b^2|A|
 \left(k+2\sum_{j=1}^k\sum_{i<j}2^{i-j}\right)\\
 &\le3C_b^2k|A|,\qquad 1\le k\le J.
 \end{aligned}
\end{equation}
This bound holds for every choice of the coefficients.

\step{The stopping rule}
Fix $H>2C_b$. Proceed recursively through the levels.
At level $j$, stop on a cube $C\in\mathcal D_j$ if
one of its ancestors has already been stopped or if
\[
 |U_{j-1}(x_C)|>H\sqrt J.
\]
Set
\[
 \alpha_C=
 \begin{cases}
 0,&\text{if $C$ is stopped},\\
 \sgn(B_C),&\text{otherwise}.
 \end{cases}
\]
Let $\mathcal R_j$ denote the collection of retained
cubes at level $j$.

On every retained cube $C\in\mathcal R_j$,
\[
 \sup_{x\in C}|U_j(x)|
 \le |U_{j-1}(x_C)|+\osc_C U_{j-1}
      +\|V_j\|_\infty
 \le H\sqrt J+2C_b.
\]
If $C$ is stopped and none of its ancestors has been
stopped, all increments from level $j$ onward vanish
on $C^\circ$. Hence, for $x\in C^\circ$,
\[
 |U_J(x)|=|U_{j-1}(x)|
 \ge |U_{j-1}(x_C)|-\osc_C U_{j-1}
 >H\sqrt J-C_b.
\]
Writing $E$ for the union of all stopped cubes and
using \eqref{stop}, we obtain
\[
 \begin{aligned}
 \|U_J\|_\infty&\le H\sqrt J+2C_b,\\
 |E|
 &\le\frac{\int_A|U_J|^2}{(H\sqrt J-C_b)^2}
 \le\frac{12C_b^2}{H^2}|A|.
 \end{aligned}
\]

Let $p_*=\PP\{|N(0,1)|\ge1\}$ and choose $H$ large
enough that $12C_b^2/H^2\le p_*/4$.
Since the cubes at each level have equal volume,
\[
 M_j-|\mathcal R_j|
 \le\frac{|E|}{s_j^d}
 \le\frac{p_*}{4}M_j,\qquad 1\le j\le J.
\]
In particular, this bound holds for every realization
of the design and noise.

\step{Construction of the perturbation}
Set $C_H=H+2C_b$ and define
\[
 T=\frac1{C_H\sqrt J}
 \sum_{j=1}^J\sum_{C\in\mathcal R_j}
 \sgn(B_C)u_C.
\]
The coefficients are measurable functions of the data,
and $T\in C_c^\infty(A^\circ)$. By construction,
\[
 \|D^mT\|_\infty
 =\frac{\|U_J\|_\infty}{C_H\sqrt J}\le1.
\]
For $0\le i<m$, disjointness of the supports within
each level gives
\[
 \|D^iT\|_\infty
 \lesssim\frac1{\sqrt J}\sum_{j=1}^J s_j^{m-i}
 \lesssim\frac{s_1^{m-i}}{\sqrt J}
 \lesssim\frac{n^{-(m-i)/(4m)}}{\sqrt{a_n}}.
\]
Moreover,
\[
 Z_A(T)=\frac1{C_H\sqrt J}
 \sum_{j=1}^J\sum_{C\in\mathcal R_j}|B_C|\ge0.
\]
The triangle inequality and \eqref{onescale} yield
\[
 \begin{aligned}
 \|Z_A(T)\|_{L^2}
 &\le\frac1{C_H\sqrt J}
 \sum_{j=1}^J\sum_{C\in\mathcal D_j}\|B_C\|_{L^2}\\
 &\lesssim\frac{\sigma}{\sqrt{nJ}}
 \sum_{j=1}^J\sum_{C\in\mathcal D_j}|C|
 =\sigma|A|\sqrt{J/n}.
 \end{aligned}
\]

\step{A lower bound for the noise term}
The stopping decisions depend on the noise.
We first count the cubes with sufficiently large
$|B_C|$ among all cubes at each level and then use the
deterministic bound on the number of stopped cubes.

For a sum $N$ of independent Bernoulli random variables
with mean $\mu$, the Chernoff bound gives
\[
 \PP\{N<\mu/2\}\le e^{-\kappa\mu},
 \qquad \kappa=\tfrac12-e^{-1}>0.
\]
Fix a measurable set $G\subset(0,1)^d$ of positive
Lebesgue measure on which $b$ is bounded away from
zero. For $C\in\mathcal D_j$, put
\[
 G_C=z_C+s_jG,\qquad
 N_C=nP_n(G_C),\qquad
 \mu_C=\E N_C\asymp ns_j^d\gtrsim n^{1/5}.
\]
Since $|A|\le p_-^{-1}$ and
$\sum_{j=1}^J M_j\lesssim M_J\lesssim n^{4/5}$,
a union bound gives
\[
 \begin{gathered}
 \Omega=\bigcap_{j=1}^J\bigcap_{C\in\mathcal D_j}
 \{N_C\ge\mu_C/2\},\\
 \PP(\Omega^c)\lesssim n^{4/5}\exp(-cn^{1/5}).
 \end{gathered}
\]

On $\Omega$, uniformly over all cubes and levels,
\[
 \begin{aligned}
 \sqrt{\E_\xi B_C^2}
 &=\sigma\sqrt{P_nu_C^2/n}\\
 &\gtrsim\frac{\sigma s_j^m\sqrt{N_C}}{n}
 \gtrsim\frac{\sigma|C|}{\sqrt n}.
 \end{aligned}
\]
Thus there is a constant $c_2>0$ such that
\[
 \PP_\xi\left\{
 |B_C|\ge\frac{c_2\sigma|C|}{\sqrt n}
 \right\}\ge p_*
 \qquad\text{on }\Omega.
\]
Conditional on $X$, the variables $B_C$ are independent
within each level because the functions $u_C$ have
disjoint supports at that level. Define
\[
 \mathcal G_j=
 \left\{C\in\mathcal D_j:
 |B_C|\ge\frac{c_2\sigma|C|}{\sqrt n}\right\}.
\]
Applying the preceding Chernoff bound conditionally
on $X$ and taking a union bound over the levels gives
\[
 \begin{aligned}
 \PP\left\{\exists j\le J:
 |\mathcal G_j|<p_*M_j/2\right\}
 &\le\PP(\Omega^c)
 +\sum_{j=1}^J e^{-\kappa p_*M_j}\\
 &\lesssim\exp(-c'n^{1/5}),
 \end{aligned}
\]
where we used $M_j\ge c_0n^{1/4}$.

On the complementary event, for every $1\le j\le J$,
\[
 |\mathcal G_j\cap\mathcal R_j|
 \ge|\mathcal G_j|-(M_j-|\mathcal R_j|)
 \ge\frac{p_*}{4}M_j.
\]
Consequently,
\[
 \begin{aligned}
 Z_A(T)
 &\ge\frac1{C_H\sqrt J}
 \sum_{j=1}^J\frac{p_*M_j}{4}
 \frac{c_2\sigma s_j^d}{\sqrt n}\\
 &=\frac{p_*c_2}{4C_H}\sigma|A|\sqrt{J/n}
 \gtrsim\sigma|A|\sqrt{a_n/n}.
 \end{aligned}
\]
This proves the probability bound in \eqref{criticalbump}.
Since $Z_A(T)\ge0$, it also gives
\[
 \sigma|A|\sqrt{a_n/n}
 \lesssim\E Z_A(T)
 \le\|Z_A(T)\|_{L^2}
 \lesssim\sigma|A|\sqrt{a_n/n}.
\]
\end{proof}

\subsection{Point evaluation via nested averages}
\label{nested}

Let $B$ be a cube of side length $w$, $q\in\{1,2\}$
and $d\ge2q$. Suppose that $v\in C^{q-1}(B)$ and
$L_q=\Lip(D^{q-1}v)<\infty$.
We use the Euclidean inner product on derivative arrays
and take $\partial_i\nabla v$ as the $i$th column of
$D^2v$. By Rademacher's theorem,
\[
 \begin{aligned}
 q=1:\quad &|\nabla v|\le L_1\quad\text{a.e.},\qquad
 \int_B|\nabla v|^2\le |B|L_1^2,\\
 q=2:\quad &|D^2v|\le\sqrt d\,L_2\quad\text{a.e.}
 \end{aligned}
\]

For a subcube $C\subseteq B$ of side length $r$
containing $x$, define
\[
 P_Cv(x)=\avg{T_x}{C},\qquad
 T_x(y)=
 \begin{cases}
 v(y),&q=1,\\
 v(y)+(x-y)^\top\nabla v(y),&q=2.
 \end{cases}
\]
For $q=2$, writing $u=x-y$ and integrating along the
segment from $y$ to $x$ gives
\[
 \begin{aligned}
 |v(x)-T_x(y)|
 &=\left|\int_0^1u^\top
 \{\nabla v(y+tu)-\nabla v(y)\}\,dt\right|\\
 &\le L_2|u|^2/2.
 \end{aligned}
\]
Moreover, $\partial_iT_x(y)=u^\top\partial_i\nabla v(y)$
for almost every $y$. Together with the Lipschitz bound
for $q=1$, this yields
\[
 |v(x)-P_Cv(x)|
 \le\frac{L_q}{q!}(\sqrt d\,r)^q.
\]

\step{Halving one coordinate}
For an interval $I=[a,a+r]$, let $A$ denote averaging
over $I$ and $H$ averaging over one of its halves
$I_\epsilon$, where $\epsilon=-1$ for the left half
and $\epsilon=1$ for the right half.
For every absolutely continuous function $u$,
\begin{equation}\label{halves}
 \begin{aligned}
 (H-A)u
 &=\frac{\epsilon}{r}\int_{I_-}
 \{u(t+r/2)-u(t)\}\,dt\\
 &=\frac{\epsilon}{r}\int_{I_-}
 \int_t^{t+r/2}u'(s)\,ds\,dt\\
 &=\epsilon\int_I\tau_I(s)u'(s)\,ds,
 \qquad
 \tau_I(s)=\frac1r\min\{s-a,a+r-s\}.
 \end{aligned}
\end{equation}

Write $C=\prod_{i=1}^d I_i$ and let
$C'=\prod_{i=1}^d J_i$ be the dyadic child containing
$x$, where $J_i$ is the half of $I_i$ containing $x_i$.
At each bisection, assign the midpoint to the right
half. Use this convention throughout to obtain disjoint
partitions. Denote the corresponding coordinate
averaging operators by $A_i$ and $H_i$.

Changing one coordinate at a time gives
\begin{equation}\label{telescope}
 \prod_{i=1}^d H_i-\prod_{i=1}^d A_i
 =\sum_{i=1}^d
 \left(\prod_{k<i}A_k\right)(H_i-A_i)
 \left(\prod_{k>i}H_k\right).
\end{equation}
Since the restrictions of $T_x$ to coordinate lines
are Lipschitz, \eqref{halves}, \eqref{telescope} and
Fubini's theorem give
\[
 \begin{aligned}
 P_{C'}v(x)-P_Cv(x)
 &=\sum_{i=1}^d\int_C b_i(y)\partial_iT_x(y)\,dy\\
 &=\int_C\langle L_{C,x}(y),D^qv(y)\rangle\,dy,
 \end{aligned}
\]
where, for $y\in C$,
\[
 \begin{aligned}
 b_i(y)
 &=\epsilon_i\tau_{I_i}(y_i)
 \prod_{k<i}\frac{\ind_{I_k}(y_k)}r
 \prod_{k>i}\frac{2\ind_{J_k}(y_k)}r,\\
 L_{C,x}(y)
 &=
 \begin{cases}
 b(y),&q=1,\\
 (x-y)b(y)^\top,&q=2,
 \end{cases}
 \qquad b(y)=(b_1(y),\ldots,b_d(y))^\top.
 \end{aligned}
\]
Extend $L_{C,x}$ by zero outside $C$.
Since $|b_i(y)|\le2^{d-i-1}r^{1-d}$,
\begin{equation}\label{N1}
 \begin{gathered}
 |L_{C,x}(y)|\lesssim r^{q-d}\ind_C(y),\\
 |P_{C'}v(x)-P_Cv(x)|
 \lesssim r^{q-d}\int_C|D^qv|.
 \end{gathered}
\end{equation}

\step{Summing over scales}
Fix $0<h\le w/2$. Starting with $C_0=B$, let $C_j$
be the dyadic child of $C_{j-1}$ containing $x$.
Write $r_j=2^{-j}w$ and let $J$ be the smallest
integer such that $r_J\le h$. Put
\[
 L_x=\sum_{j=0}^{J-1}L_{C_j,x}.
\]
For each $y\in B$, the nonzero upper bounds in
\eqref{N1} form a geometric sequence with ratio
$2^{d-q}\ge2$. Hence
\[
 \begin{aligned}
 |L_x(y)|^2
 &\lesssim\sum_{j=0}^{J-1}
 r_j^{2q-2d}\ind_{C_j}(y),\\
 \|L_x\|_{2,B}^2
 &\lesssim\sum_{j=0}^{J-1}r_j^{2q-d}
 \lesssim F_{d,q}(w,h)^2,
 \end{aligned}
\]
where
\[
 F_{d,q}(w,h)=
 \begin{cases}
 \sqrt{\log(ew/h)},&d=2q,\\
 h^{q-d/2},&d>2q.
 \end{cases}
\]
Telescoping the differences of averages and using
the approximation bound on $C_J$ gives
\begin{equation}\label{rep}
 \begin{gathered}
 v(x)=P_Bv(x)+\ell_x(v)+e_v(x),\\
 \ell_x(v)=\int_B\langle L_x,D^qv\rangle,\qquad
 e_v(x)=v(x)-P_{C_J}v(x),\qquad
 |e_v(x)|\lesssim L_qh^q.
 \end{gathered}
\end{equation}
For fixed $h$, the kernel $(x,y)\mapsto L_x(y)$
is bounded and Borel measurable.

\step{Random sums and finite-dimensional representation}
Let $x_1,\ldots,x_n\in B$ be fixed and let
$\zeta_1,\ldots,\zeta_n$ be independent centered
random variables with finite second moments.
By Cauchy--Schwarz and independence,
\[
 \begin{aligned}
 \E\sup_{\|D^qv\|_{2,B}\le1}
 \left|\sum_{i=1}^n\zeta_i\ell_{x_i}(v)\right|^2
 &\le\E\left\|\sum_{i=1}^n\zeta_iL_{x_i}
       \right\|_{2,B}^2\\
 &=\sum_{i=1}^n\E\zeta_i^2\|L_{x_i}\|_{2,B}^2\\
 &\lesssim F_{d,q}(w,h)^2
 \sum_{i=1}^n\E\zeta_i^2.
 \end{aligned}
\]
The supremum is measurable since it is lower
semicontinuous in $(\zeta_1,\ldots,\zeta_n)$.

For a finite collection $\mathcal V$ of functions
satisfying the assumptions above, let $(u_i)_{i=1}^N$
be an orthonormal basis of the span of
$\{D^qv:v\in\mathcal V\}$ in $L^2(B)$.
Define
\[
 a_i(v)=\int_B\langle D^qv,u_i\rangle,\qquad
 (k_x)_i=\int_B\langle L_x,u_i\rangle,
 \qquad 1\le i\le N.
\]
Orthogonal projection gives, for every $v\in\mathcal V$,
\begin{equation}\label{finite}
 \ell_x(v)=k_x^\top a(v),\qquad
 |a(v)|=\|D^qv\|_{2,B},\qquad
 |k_x|\le\|L_x\|_{2,B}.
\end{equation}
On each cell of the final partition, all preceding
choices of halves are fixed. Thus $x\mapsto k_x$ is
constant on each such cell for $q=1$ and affine
for $q=2$.

\subsection{Bounds for the two processes on a slab}

We prove \eqref{slabnoise}. Regard $W$ as a random
signed measure on $A$, with total variation $|W|$.
Partition $A$ into $w^{1-d}$ cubes $B$ of side length
$w$, assigning shared faces to a single cube.
Apply \eqref{rep} with $q=1$ on each cube and put
\[
 K_W(y)=\int_A L_x(y)\,dW(x),
\]
where $L_x$ is extended by zero outside the cube
containing $x$. By Fubini's theorem,
\[
 W(u)=\sum_B\avg{u}{B}W(B)
 +\int_A K_W^\top\nabla u+W(e_u).
\]
Since
\[
 \sum_B\avg{u}{B}^2
 \le w^{-d}\int_Au^2
 \le M^2w^{1-d},
\]
the Cauchy--Schwarz inequality and \eqref{rep} give
\[
 \begin{aligned}
 \sup_{u\in\mathcal U}|W(u)|
 &\le Mw^{(1-d)/2}
 \left(\sum_B W(B)^2\right)^{1/2}\\
 &\quad+G\sqrt w\,\|K_W\|_{2,A}
 +CL_*h|W|(A).
 \end{aligned}
\]

For every deterministic square-integrable vector-valued
function $z$, independence gives
\[
 \begin{aligned}
 n\E|Z_A(z)|^2
 &=\sigma^2P(\ind_A|z|^2),\\
 n\E|(P_n-P)(\ind_Az)|^2
 &=P(\ind_A|z|^2)-|P(\ind_Az)|^2.
 \end{aligned}
\]
Consequently, for either choice of $(W,\lambda)$,
\[
 \E\sum_B W(B)^2\le\frac{\lambda^2P(A)}n,
 \qquad
 \E|W|(A)\le2\lambda P(A).
\]
Moreover, by the kernel bound in
Section~\ref{nested},
\[
 \begin{aligned}
 \E\|K_W\|_{2,A}^2
 &=\int_A\E|W(L_\cdot(y))|^2\,dy\\
 &\le\frac{\lambda^2}{n}
 \int_A\|L_x\|_{2,A}^2\,dP(x)\\
 &\lesssim\frac{\lambda^2P(A)}n
 F_{d,1}(w,h)^2.
 \end{aligned}
\]
Taking expectations and using $P(A)\le p_+w$ yields
\[
 \E\sup_{u\in\mathcal U}|W(u)|
 \lesssim\lambda w\left\{
 \frac{M}{\sqrt{nw^d}}
 +\frac{G}{\sqrt n}F_{d,1}(w,h)+L_*h
 \right\},
\]
which proves \eqref{slabnoise}.

\step{Conditional second moment bound}
For $W=Z_A$, the second moment estimates above also
hold conditionally on $X$ with $P_n$ in place of $P$.
On $Q$, for every design,
\[
 \big\||Z_Q|(Q)\big\|_{L^2(\xi)}
 \le\frac1n\sum_{i=1}^n\|\xi_i\|_{L^2}
 =\sigma.
\]
Thus, taking $w=1$ and using the triangle inequality
in $L^2(\xi)$, we obtain
\[
 \left\|\sup_{u\in\mathcal U}|Z(u)|
 \right\|_{L^2(\xi)}
 \lesssim\sigma\left\{
 \frac{M}{\sqrt n}
 +\frac{G}{\sqrt n}F_{d,1}(1,h)+L_*h
 \right\}.
\]
Since $\B\subseteq\mathcal U(\Gamma,L,L)$ on $Q$,
taking $h=n^{-1/d}$ for all sufficiently large $n$
proves \eqref{noise} for $m=1$.

\step{A direct prediction bound}
In the unit scale, the two processes also give a direct
upper bound on the prediction risk. Put
\[
 u=\widehat f_n-f-\bar\xi.
\]
Then
\[
 P_nu=0,\qquad
 \|u\|_\infty\le2\sqrt d,\qquad
 \Lip(u)\le2,\qquad
 \Lip(u^2)\le8\sqrt d.
\]
On $Q$, define
\[
 \mathcal U_0=\mathcal U(2\sqrt d,2,2),
 \qquad
 \mathcal V_0=\mathcal U(4d,8\sqrt d,8\sqrt d).
\]
Since $u\in\mathcal U_0$ and $u^2\in\mathcal V_0$,
\eqref{basic} gives
\[
 \begin{aligned}
 \|\widehat f_n-f\|_P^2
 &\le2P_nu^2+2|(P_n-P)u^2|+2\bar\xi^2\\
 &\le4\sup_{g\in\mathcal U_0}|Z(g)|
 +2\sup_{v\in\mathcal V_0}|(P_n-P)v|
 +2\bar\xi^2.
 \end{aligned}
\]
Taking expectations and applying \eqref{slabnoise}
with $w=1$ and $h=n^{-1/d}$ gives
\[
 \sup_{f\in\mathcal L_1}R_n(f)\lesssim b_1,
 \qquad d\ge2.
\]

\section{Gaussian sums for convex functions}
\label{moreau}

To prove \eqref{noise} for $m=2$, we use Moreau
envelopes, whose gradients are Lipschitz. For convex
functions with bounded slopes, we compare empirical
squared distances with sums of squared differences
of their Moreau envelopes on a fixed grid, up to a
common additive error. The comparison holds
simultaneously for all pairs and allows us to apply
the representation in Section~\ref{nested} with $q=2$.
For bounded convex functions on a polytope, we apply
the same argument locally after an affine change of
coordinates.

\subsection{The Moreau envelope}\label{envelope}

For $f\in\mathcal C_L(D)$, $a>0$ and $y\in\R^d$, define
\[
 J_{a,y}(x)=f(x)+\frac a2|x-y|^2,\qquad
 u_{a,y}=\arg\min_{x\in D}J_{a,y}(x).
\]
Continuity and compactness give existence of the
minimizer, and strict convexity gives uniqueness.
Put
\[
 x_f(y)=u_{1,y},\qquad
 H_f(y)=J_{1,y}(x_f(y)),\qquad
 \Delta_x(y)=J_{1,y}(x)-H_f(y).
\]
Extending $f$ by $+\infty$ outside $D$, we recognize
$H_f$ as its Moreau envelope with parameter $1$ and
$x_f$ as its proximal operator
\cite[Section~3.1]{moreau}.

\step{Lipschitz continuity of the gradient}
For $u=u_{a,y}$, $x\in D$ and $s\in(0,1)$,
optimality of $u$ and convexity of $f$ give
\[
 \begin{aligned}
 0
 &\le\frac{J_{a,y}(u+s(x-u))-J_{a,y}(u)}s\\
 &\le f(x)-f(u)-a(y-u)^\top(x-u)
      +\frac{as}{2}|x-u|^2.
 \end{aligned}
\]
Letting $s\downarrow0$ yields
\[
 f(x)-f(u)\ge a(y-u)^\top(x-u),
 \qquad x\in D.
\]

Now let $u=x_f(y)$ and $v=x_f(z)$.
Expanding the squares, we obtain
\begin{equation}\label{T2}
 \begin{aligned}
 \Delta_x(y)
 &=f(x)-f(u)-(y-u)^\top(x-u)
   +\tfrac12|x-u|^2\\
 &\ge\tfrac12|x-u|^2,\\
 |u-v|^2
 &\le\Delta_u(z)+\Delta_v(y)
 =(z-y)^\top(v-u),\\
 \tfrac12|u-v|^2
 &\le\Delta_u(z)
 \le(z-y)^\top(v-u)-\tfrac12|v-u|^2\\
 &\le\tfrac12|z-y|^2.
 \end{aligned}
\end{equation}
The second inequality gives $\Lip(x_f)\le1$.
Moreover,
\[
 \begin{aligned}
 0
 &\le H_f(z)-H_f(y)-(y-u)^\top(z-y)\\
 &=\tfrac12|z-y|^2-\Delta_u(z)
 \le\tfrac12|z-y|^2.
 \end{aligned}
\]
Consequently, $H_f$ is convex and differentiable on
$\R^d$, with
\[
 \nabla H_f(y)=y-x_f(y).
\]
Using \eqref{T2} again gives
\[
 \begin{aligned}
 |\nabla H_f(z)-\nabla H_f(y)|^2
 &=|z-y|^2+|v-u|^2-2(z-y)^\top(v-u)\\
 &\le |z-y|^2-|v-u|^2
 \le |z-y|^2.
 \end{aligned}
\]
Thus $\Lip(\nabla H_f)\le1$.

\step{Bounded subgradients and recovery of $f$}
Every $x\in D$, including boundary points, admits a
subgradient $p$ with $|p|\le L$.
Indeed, set
\[
 u_k=u_{k,x},\qquad p_k=k(x-u_k).
\]
The optimality inequality above gives
\[
 k|x-u_k|^2
 \le f(x)-f(u_k)
 \le L|x-u_k|.
\]
Hence $|x-u_k|\le L/k$ and $|p_k|\le L$.
Along a subsequence, $p_k\to p$ for some $|p|\le L$.
Passing to the limit in
\[
 f(v)-f(u_k)\ge p_k^\top(v-u_k),
 \qquad v\in D,
\]
we obtain
\[
 f(v)-f(x)\ge p^\top(v-x),\qquad v\in D.
\]
It follows that
\[
 \begin{aligned}
 J_{1,x+p}(v)-J_{1,x+p}(x)
 &=f(v)-f(x)-p^\top(v-x)+\tfrac12|v-x|^2\\
 &\ge\tfrac12|v-x|^2.
 \end{aligned}
\]
Thus $x_f(x+p)=x$ and
$H_f(x+p)=f(x)+|p|^2/2$.
Conversely, evaluating the objective defining
$H_f(x+q)$ at $x$ gives
\[
 H_f(x+q)\le f(x)+\tfrac12|q|^2,
 \qquad q\in\R^d.
\]
We therefore obtain the recovery formula
\begin{equation}\label{recover}
 f(x)=H_f(x+p)-\tfrac12|p|^2
 =\max_{|q|\le L}
 \left\{H_f(x+q)-\tfrac12|q|^2\right\}.
\end{equation}

\subsection{From level sets to a fixed grid}

For $f,g\in\mathcal C_L(D)$, put
$e=f-g$ and $a=H_f-H_g$.
Fix $\Gamma>0$ and a cube $B_0$ of side length $w\ge4$
containing the closed $(L+\sqrt\Gamma)$-neighborhood
of $D$.

\step{Comparison of level sets}
For each $x\in D$, choose a subgradient $s$ of $f$ at
$x$ with $|s|\le L$ and set $y=x+s$, so that
$x_f(y)=x$ by \eqref{recover}.
Write $\Delta_x^f$ and $\Delta_x^g$ for the quantities
$\Delta_x$ associated with $f$ and $g$, respectively.
For $0<r\le\sqrt\Gamma$ and
$z\in\overline B(y,r)\subseteq B_0$, \eqref{T2} gives
\[
 \begin{aligned}
 |x-x_f(z)|&\le|y-z|\le r,\\
 e(x)&=a(z)+\Delta_x^f(z)-\Delta_x^g(z)
 \le a(z)+r^2/2.
 \end{aligned}
\]
Consequently, for $t\ge0$,
\[
 \omega_dr^d\ind_{\{e(x)>t+r^2/2\}}
 \le\int_{B_0}\ind_{\{a(z)>t\}}
 \ind_{\{|x-x_f(z)|\le r\}}\,dz,
\]
where $\omega_d$ denotes the volume of the Euclidean
unit ball.

Let $\lambda$ be a finite positive Borel measure on
$D$ and define
\[
 M_\lambda(r)=
 \sup_{y\in\R^d}\lambda(D\cap\overline B(y,r)).
\]
Integrate the preceding inequality with respect to
$\lambda$, interchange $f$ and $g$, and add the two
bounds. Since $\{a>t\}$ and $\{a<-t\}$ are disjoint
for $t\ge0$, Fubini's theorem gives
\begin{equation}\label{U2}
 \omega_dr^d\lambda\{|e|>t+r^2/2\}
 \le M_\lambda(r)
 |\{z\in B_0:|a(z)|>t\}|.
\end{equation}
For Lebesgue measure on $D$,
$M_\lambda(r)\le\omega_dr^d$.
Dividing by $\omega_dr^d$, letting $r\downarrow0$
and applying the layer-cake representation yields,
for every $p>0$,
\begin{equation}\label{U3}
 \begin{gathered}
 |\{x\in D:|e(x)|>t\}|
 \le|\{z\in B_0:|a(z)|>t\}|,\qquad t\ge0,\\
 \int_D|e|^p\le\int_{B_0}|a|^p.
 \end{gathered}
\end{equation}

\step{Counting observations}
For $t>0$, put $r^2=t\wedge\Gamma$ and define
\[
 \begin{gathered}
 N_i(t)=\#\{j:|X_j-X_i|\le2r\},\qquad
 J(t)=\{i:N_i(t)>Knr^d\},\\
 K\ge\max\{\Gamma^{-d/2},
 1+(\exp(1)-1)2^dp_+\omega_d\}.
 \end{gathered}
\]
Then $J(t)=\varnothing$ for $t\ge\Gamma$.
Every ball of radius $r$ containing an observation
$X_i$ with $i\notin J(t)$ contains at most
$N_i(t)\le Knr^d$ observations. Thus, for
\[
 \lambda_t=\sum_{i\notin J(t)}\delta_{X_i},
\]
we have $M_{\lambda_t}(r)\le Knr^d$.
Applying \eqref{U2} to $\lambda_t$ and using
$t+r^2/2\le2t$ gives
\begin{equation}\label{count}
 \#\{i:|e(X_i)|>2t\}
 \le |J(t)|+\frac{Kn}{\omega_d}
 |\{z\in B_0:|a(z)|>t\}|.
\end{equation}

Conditional on $X_i$, the variable $N_i(t)-1$ has
a binomial distribution with $n-1$ trials and success
probability at most $2^dp_+\omega_dr^d$.
By the choice of $K$ and the exponential Markov
inequality,
\[
 \begin{aligned}
 \E[\exp\{N_i(t)\}\mid X_i]
 &\le\exp\{1+(K-1)nr^d\},\\
 \PP\{i\in J(t)\}
 &\le\exp(1-nr^d).
 \end{aligned}
\]
For $p>0$, define
\[
 R_{X,p}=p2^p\int_0^\Gamma t^{p-1}|J(t)|\,dt.
\]
Integrating \eqref{count} against $p2^pt^{p-1}\,dt$
over $(0,\infty)$ and using the substitution
$t=n^{-2/d}u$ in the expectation of the remainder
gives
\begin{equation}\label{U4}
 \begin{aligned}
 \sum_{i=1}^n|e(X_i)|^p
 &\le R_{X,p}
 +\frac{2^pKn}{\omega_d}\int_{B_0}|a|^p,\\
 \E R_{X,p}
 &\le p2^p n^{1-2p/d}
 \int_0^\infty u^{p-1}\exp(1-u^{d/2})\,du\\
 &\lesssim_{p,d}n^{1-2p/d}.
 \end{aligned}
\end{equation}
The remainder $R_{X,p}$ depends on the design but
not on $f$ or $g$. Thus the first inequality in
\eqref{U4} holds simultaneously for all
$f,g\in\mathcal C_L(D)$.

\step{Comparison with values on a fixed grid}
Set $\delta=n^{-1/d}$ and partition $B_0$ into cubes
of side length
\[
 \frac{w}{\lceil w/\delta\rceil}
 \in[\delta/2,\delta].
\]
Let $\mathcal Y$ be the set of their vertices.
For a point $x$ in a grid cell, write
$x=\sum_v q_vv$ as a convex combination of its vertices.
By convexity and the $1$-Lipschitz continuity of the
gradient, for $H=H_f,H_g$,
\[
 0\le\sum_vq_vH(v)-H(x)
 \le\frac12\sum_vq_v|v-x|^2
 \le\frac{d\delta^2}{2},
\]
where the first-order terms cancel since
$\sum_vq_v(v-x)=0$. Consequently,
\[
 |a(x)|\le\max_v|a(v)|+d\delta^2/2.
\]
Each vertex belongs to at most $2^d$ cells, each of
volume at most $\delta^d=1/n$. Hence, for
$t\ge d\delta^2$,
\[
 n|\{z\in B_0:|a(z)|>t\}|
 \le2^d\#\{v\in\mathcal Y:|a(v)|>t/2\}.
\]
Substitute this bound into \eqref{count} for
$t\ge d\delta^2$ and bound the left-hand side of
\eqref{count} by $n$ for $0<t<d\delta^2$.
Integrating against $p2^pt^{p-1}\,dt$ gives
\begin{equation}\label{U5}
 \sum_{i=1}^n|e(X_i)|^p
 \le R_{X,p}
 +C_{p,d}K\sum_{z\in\mathcal Y}|a(z)|^p
 +C_{p,d}n\delta^{2p}.
\end{equation}
The comparison holds simultaneously for all
$f,g\in\mathcal C_L(D)$, in every dimension and
without any bound on the intercepts.

\subsection{A Gaussian comparison with an additive error}

The Sudakov--Fernique inequality
\cite[Theorem~7.2.11]{sf} compares expected suprema
of centered Gaussian processes under an ordering of
their increment variances. For second moments, we use
the corresponding comparison for the range of a
Gaussian process \cite[Theorem~1, (2)]{vitale}.

Let $G\in\R^n$ and $H\in\R^k$ be independent standard
Gaussian vectors. Suppose that finite families
$(t_i)_{i=0}^N\subset\R^n$ and
$(v_i)_{i=0}^N\subset\R^k$ satisfy
\[
 t_0=0,\qquad
 |t_i-t_j|\le|v_i-v_j|+a
 \quad(0\le i,j\le N)
\]
for some $a\ge0$.

Choose a maximal subset $I\subseteq\{0,\ldots,N\}$
containing $0$ such that
$|t_i-t_j|>2a$ for distinct $i,j\in I$.
Then
\[
 |t_i-t_j|\le2|v_i-v_j|,
 \qquad i,j\in I.
\]
By maximality, every $t_i$ is within distance $2a$
of some $t_j$ with $j\in I$. Since $t_0=0$,
\[
 \begin{aligned}
 \max_{0\le i\le N}|G^\top t_i|
 &\le\max_{i\in I}|G^\top t_i|+2a|G|\\
 &\le\max_{i,j\in I}G^\top(t_i-t_j)+2a|G|.
 \end{aligned}
\]
Applying \cite[Theorem~1, (2)]{vitale} with the
nondecreasing convex function $s\mapsto s^2$ on
$[0,\infty)$ gives
\[
 \begin{aligned}
 \left\|\max_{i,j\in I}G^\top(t_i-t_j)\right\|_{L^2}
 &\le2\left\|\max_{i,j\in I}
 H^\top(v_i-v_j)\right\|_{L^2}\\
 &\le4\left\|\max_{0\le i\le N}
 |H^\top v_i|\right\|_{L^2}.
 \end{aligned}
\]
Consequently, since $\E|G|^2=n$,
\begin{equation}\label{Q4}
 \left\|\max_i|G^\top t_i|\right\|_{L^2}
 \le4\left\|\max_i|H^\top v_i|\right\|_{L^2}
 +2a\sqrt n.
\end{equation}

In particular, if $v_i=Mz_i$ for a matrix
$M\in\R^{k\times r}$ and vectors $z_i\in\R^r$
with $|z_i|\le1$, then
\begin{equation}\label{ellipsoid}
 \left\|\max_i|H^\top v_i|\right\|_{L^2}
 \le\left(\E|M^\top H|^2\right)^{1/2}
 =\left(\sum_{i,j}M_{ij}^2\right)^{1/2}
 =:\|M\|_{\mathrm F}.
\end{equation}

\subsection{The bound with a slope constraint}

Let $d\ge4$ and fix a finite collection
$\F_0\subseteq\mathcal C_L^\Gamma(D)$ containing
the zero function. By \eqref{U5} with $p=2$,
simultaneously for all $f,g\in\F_0$,
\[
 |f(X)-g(X)|
 \le C_1\left|
 \big(H_f(y)-H_g(y)\big)_{y\in\mathcal Y}
 \right|
 +C_1\sqrt n\,\delta^2+\sqrt{R_{X,2}}.
\]

On $B_0$, the Moreau envelopes satisfy
\[
 \begin{aligned}
 \|H_f\|_{\infty,B_0}
 &\le\Gamma+\tfrac12\diam(B_0)^2,\\
 \|\nabla H_f\|_{\infty,B_0}
 &\le\diam(B_0),\qquad
 \|D^2H_f\|_{2,B_0}^2\le d|B_0|.
 \end{aligned}
\]
Apply \eqref{rep} and \eqref{finite} with $q=2$
and $h=\delta$, using a common orthonormal basis
for the span of $\{D^2H_f:f\in\F_0\}$.
Writing
$P_{B_0}H_f(y)=\alpha_f+\beta_f^\top y$, we obtain
\[
 \begin{aligned}
 H_f(y)
 &=(1,y^\top,k_y^\top)\theta_f+e_{H_f}(y),\\
 \theta_f
 &=(\alpha_f,\beta_f^\top,a(H_f)^\top)^\top,
 \qquad |e_{H_f}(y)|\lesssim\delta^2.
 \end{aligned}
\]
The coefficients of the averaged affine functions
$P_{B_0}H_f$ are uniformly bounded, and
$|a(H_f)|=\|D^2H_f\|_{2,B_0}$ by \eqref{finite}.
Thus $|\theta_f|\le C_2$ for a constant $C_2$
independent of $n$ and $\F_0$.

Set $z_f=\theta_f/C_2$ and let $M$ be the matrix
with rows
\[
 C_1C_2(1,y^\top,k_y^\top),
 \qquad y\in\mathcal Y.
\]
Since $|\mathcal Y|\lesssim n$, we have
\[
 \begin{aligned}
 |f(X)-g(X)|
 &\le |M(z_f-z_g)|+a_X,\\
 a_X&=C\sqrt n\,\delta^2+\sqrt{R_{X,2}},
 \qquad |z_f|\le1.
 \end{aligned}
\]
By \eqref{U4} and the kernel bound in
Section~\ref{nested},
\[
 \begin{aligned}
 \E a_X^2
 &\lesssim n\delta^4+\E R_{X,2}
 \lesssim n^{1-4/d},\\
 \|M\|_{\mathrm F}^2
 &\lesssim\sum_{y\in\mathcal Y}
 (1+|y|^2+|k_y|^2)\\
 &\lesssim n\{1+F_{d,2}(w,\delta)^2\}.
 \end{aligned}
\]
Both bounds are uniform over the choice of $\F_0$.

Conditional on $X$, apply
\eqref{Q4}--\eqref{ellipsoid} with
$t_f=f(X)$, $v_f=Mz_f$ and $G=\xi/\sigma$.
Since $0\in\F_0$, this gives
\[
 \left\|\max_{f\in\F_0}|Z(f)|\right\|_{L^2(\xi)}
 \le\frac{\sigma}{n}
 \left(4\|M\|_{\mathrm F}+2\sqrt n\,a_X\right).
\]
Taking the $L^2$ norm with respect to $X$ and using
$\delta=n^{-1/d}$, we conclude that
\[
 \begin{aligned}
 \frac1\sigma
 \left\|\max_{f\in\F_0}|Z(f)|\right\|_{L^2}
 &\lesssim\frac{\|M\|_{\mathrm F}}n
 +\sqrt{\frac{\E a_X^2}{n}}\\
 &\lesssim\frac{1+F_{d,2}(w,\delta)}{\sqrt n}
 +n^{-2/d}\\
 &\lesssim
 \begin{cases}
 \sqrt{a_n/n},&d=4,\\
 n^{-2/d},&d>4.
 \end{cases}
 \end{aligned}
\]
Passing to the full class by the countable
approximation in Appendix~\ref{meas} and monotone
convergence proves \eqref{noise} for convex functions
with a slope bound.

\subsection{Bounded convex functions on a polytope}
\label{boxes}

Let $D$ be a polytope decomposed into $m_D$
full-dimensional simplices with disjoint interiors.
Such a decomposition can be obtained inductively by
joining an interior point to the simplices in a
decomposition of each facet. Let $P_0$ denote the
uniform probability measure on $D$.

\step{A decomposition in barycentric coordinates}
For a simplex $S$ with vertices $v_0,\ldots,v_d$,
let $\lambda_0,\ldots,\lambda_d$ be its barycentric
coordinates, extended affinely to $\R^d$. Write
\[
 \begin{gathered}
 x=\sum_{j=0}^d\lambda_j(x)v_j,\qquad
 \sum_{j=0}^d\lambda_j(x)=1,\\
 i(x)=\min\arg\max_j\lambda_j(x),\qquad
 \Lambda_i(x)=(\lambda_j(x))_{j\ne i}.
 \end{gathered}
\]
We omit the largest coordinate, which is at least
$1/(d+1)$ on $S$, to allow for subsequent dilation
of the boxes. Set
\[
 \tau=1+\frac1{10(d+1)},\qquad
 I_k=(\tau^{-k-1},\tau^{-k}],\qquad k=0,1,\ldots .
\]
For each $S$, $i$ and collection of indices
$(k_j)_{j\ne i}$, define
\[
 \begin{aligned}
 R&=\Lambda_i^{-1}
 \left(\prod_{j\ne i}\overline I_{k_j}\right),\\
 D_R&=\left\{x\in S^\circ:
 i(x)=i,\ \Lambda_i(x)\in\prod_{j\ne i}I_{k_j}
 \right\}.
 \end{aligned}
\]
Retain only pairs $(R,D_R)$ with $D_R\ne\varnothing$.
The sets $D_R$ partition $D$ up to the simplex boundaries.

For $K\in\N$, let $A_K$ be the union over all simplices
$S$ of the sets
\[
 \{x\in S:\min_j\lambda_j(x)\le\tau^{-K}\}.
\]
Since
\[
 \{x\in S:\lambda_j(x)\ge t\}
 =tv_j+(1-t)S,\qquad 0\le t\le1,
\]
and $k_j<K$ outside $A_K$, we have
\begin{equation}\label{boxcut}
 \begin{gathered}
 P_0(A_K)
 \le(d+1)\{1-(1-\tau^{-K})^d\}
 \le d(d+1)\tau^{-K},\\
 \#\{R:D_R\setminus A_K\ne\varnothing\}
 \le(d+1)m_DK^d.
 \end{gathered}
\end{equation}

\step{Dilation and probability masses}
Let $9R$ denote the dilation of $R$ by a factor of
nine about its center. For $x\in D_R$ and $z\in9R$,
\[
 \begin{aligned}
 |\lambda_j(z)-\lambda_j(x)|
 &\le5|I_{k_j}|
 \le5(\tau-1)\lambda_j(x),
 \qquad j\ne i,\\
 |\lambda_i(z)-\lambda_i(x)|
 &\le5(\tau-1)\sum_{j\ne i}\lambda_j(x)
 \le\tfrac12\lambda_i(x).
 \end{aligned}
\]
Thus $9R\subset S^\circ$. Moreover, for each $j\ne i$,
the interval $I_{k_j}$ must intersect
$[\lambda_j(z)/2,2\lambda_j(z)]$. Consequently,
\[
 \sum_R\ind_{9R}
 \le(d+1)(2+\lceil\log_\tau4\rceil)^d.
\]
Since $|\Lambda_i(S)|=1/d!$, the change of variables
under $\Lambda_i$ gives
\[
 P_0(R)=d!\,P_0(S)\prod_{j\ne i}|I_{k_j}|.
\]
For $0<\theta<1$, geometric summation yields
\begin{equation}\label{boxesmass}
 \begin{aligned}
 \sum_RP_0(R)^\theta
 &\le(d+1)(d!)^\theta
 \left(\frac{(1-\tau^{-1})^\theta}
 {1-\tau^{-\theta}}\right)^d
 \sum_S P_0(S)^\theta\\
 &\le C_{d,\theta}m_D^{1-\theta},
 \end{aligned}
\end{equation}
where the last inequality follows from concavity and
$\sum_S P_0(S)=1$.
Under \eqref{model},
$P(E)\le(p_+/p_-)P_0(E)$ for every measurable
$E\subseteq D$. Hence the probability bounds in
\eqref{boxcut} and \eqref{boxesmass} also hold for
$P$ up to constants depending on $p_+/p_-$.

\step{Local Lipschitz bounds}
Let $c_R$ be the center of $R$. The affine map
\[
 T_R(t)=c_R+\frac12\sum_{j\ne i}
 |I_{k_j}|t_j(v_j-v_i)
\]
maps $[-1,1]^d$ onto $R$ and $[-9,9]^d$ onto $9R$.
For every $f\in\mathcal C^\Gamma(D)$, the function
$f\circ T_R$ is convex and bounded in absolute value
by $\Gamma$ on the larger cube. Extending any chord
of the smaller cube by one unit at each end and using
monotonicity of secant slopes gives
\[
 f\circ T_R\in\mathcal C_{2\Gamma}^\Gamma([-1,1]^d),
\]
uniformly over the shapes of the simplices and boxes.

\step{The Gaussian bound}
Suppose $d\ge4$ and let $N_R=nP_n(R)$.
Conditional on $N_R=k$, the $k$ observations in $R$,
transformed by $T_R^{-1}$, are independent with density
\[
 p_R(t)=\frac{|R|}{2^dP(R)}p(T_R(t)),
 \qquad t\in[-1,1]^d.
\]
In particular,
\[
 2^{-d}\frac{p_-}{p_+}
 \le p_R(t)\le
 2^{-d}\frac{p_+}{p_-}
 \quad\text{a.e.}
\]
Put $B(0)=0$ and $B(k)=k b_2(k,d)$ for $k\ge1$,
where $b_2(k,d)$ is defined by \eqref{rates} at
sample size $k$. Since
\[
 \frac{B(k)^2}{k}=
 \begin{cases}
 \log(ek),&d=4,\\
 k^{1-4/d},&d>4,
 \end{cases}
\]
this ratio is nondecreasing. Hence
\[
 \E B(N_R)^2
 \le\frac{B(n)^2}{n}\E N_R
 =n^2b_2^2P(R).
\]

For each $f$, the conditional expectation of $Z_R(f)$
given the design and the noises corresponding to
observations in $D_R$ is $Z_{D_R}(f)$.
By conditional Jensen's inequality and the bound
for convex functions with a slope constraint, applied
on the rescaled cube,
\[
 \begin{aligned}
 \left\|\sup_{f\in\mathcal C^\Gamma(D)}
 |Z_{D_R}(f)|\right\|_{L^2}
 &\le\left\|\sup_{f\in\mathcal C^\Gamma(D)}
 |Z_R(f)|\right\|_{L^2}\\
 &\lesssim\frac{\sigma}{n}
 \{\E B(N_R)^2\}^{1/2}\\
 &\le\sigma b_2\sqrt{P(R)}.
 \end{aligned}
\]
The implicit constant is uniform over $R$, after
enlarging it to cover finitely many small sample sizes.
Since the simplex boundaries have zero $P$-measure,
the triangle inequality and \eqref{boxesmass} with
$\theta=1/2$ give
\[
 \left\|\sup_{f\in\mathcal C^\Gamma(D)}
 |Z(f)|\right\|_{L^2}
 \lesssim\sigma b_2\sum_RP(R)^{1/2}
 \lesssim\sigma b_2.
\]
This completes the proof of \eqref{noise}.

\subsection{The boundary strip and the signed error}
\label{boundary}

We use the notation of Section~\ref{interior}, with
$d\ge4$ and $b=b_2$.

\step{The boundary strip}
For every $x\in S_0$, a grid cell $C$ containing $x$
satisfies $3C\not\subseteq\operatorname{int}D$.
Hence $\dist(x,\partial D)\le2\sqrt d\,h$.
Choose $\overline B(x_0,r)\subset D$ and set
$\epsilon=3\sqrt d\,h/r<1$.
By convexity,
\[
 (1-\epsilon)D+\epsilon\overline B(x_0,r)\subset D.
\]
Thus every point of $(1-\epsilon)D+\epsilon x_0$
is at distance at least $\epsilon r$ from $\partial D$.
Consequently,
\[
 (1-\epsilon)D+\epsilon x_0\subseteq D\setminus S_0,
 \qquad
 P(S_0)\le p_+|D|\{1-(1-\epsilon)^d\}\lesssim h.
\]

With a slope bound, use the single piece $F=D$.
Otherwise, use the pieces $F=D_R$ constructed in
Section~\ref{boxes}. Put
\[
 N_F=nP_n(S_0\cap F),\qquad
 \beta=1-\frac2d,\qquad
 \ell_d(n)=
 \begin{cases}
 a_n,&d=4,\\
 1,&d>4.
 \end{cases}
\]
Since $\mu\in\B$, the triangle inequality and the
arbitrary-design bound \eqref{A4} below, applied
after rescaling the full box when $F=D_R$, give
\[
 \begin{aligned}
 \E_\xi\sup_{g\in\B}|Z_{S_0\cap F}(g-\mu)|
 &\le2\E_\xi\sup_{g\in\B}|Z_{S_0\cap F}(g)|\\
 &\lesssim\frac{\sigma}{n}N_F^\beta\ell_d(n).
 \end{aligned}
\]
The bound also holds when $N_F=0$.
By concavity,
\[
 \E N_F^\beta\le\{nP(S_0\cap F)\}^\beta.
\]
Using $P(S_0\cap F)^2\le P(S_0)P(F)$ and
\eqref{boxesmass} with $\theta=\beta/2$, we obtain
\[
 \begin{aligned}
 \E\sup_{g\in\B}|Z_{S_0}(g-\mu)|
 &\lesssim n^{-2/d}\ell_d(n)
 \sum_F P(S_0\cap F)^\beta\\
 &\le n^{-2/d}\ell_d(n)P(S_0)^{\beta/2}
 \sum_F P(F)^{\beta/2}\\
 &\lesssim b\sqrt{a_n}\,h^{\beta/2}
 =o(b),
 \end{aligned}
\]
where $h=(Ab)^{1/4}$ with $A$ fixed.

\step{The signed error}
Let $M=\|v\|_\infty$ and recall from
Section~\ref{signed} that
\[
 \Lambda=\sup_{g\in\B}|(P_n-P)(gv)|.
\]
Let $P_n'$ be the empirical measure of an independent
copy $(X_i')_{i=1}^n$ of the design.
Let $(\epsilon_i)$ be independent Rademacher variables
and $(G_i)$ independent standard Gaussian variables,
independent of each other and of both samples.
Put $m_1=\E|G_1|$.

By symmetrization and Gaussian comparison,
\[
 \begin{aligned}
 \E\Lambda
 &\le\E\sup_{g\in\B}|(P_n-P_n')(gv)|\\
 &\le\frac2n\E\sup_{g\in\B}
 \left|\sum_{i=1}^n\epsilon_i v(X_i)g(X_i)\right|\\
 &\le\frac2{nm_1}\E\sup_{g\in\B}
 \left|\sum_{i=1}^nG_i v(X_i)g(X_i)\right|\\
 &\le\frac{2M}{nm_1}\E\sup_{g\in\B}
 \left|\sum_{i=1}^nG_i g(X_i)\right|\\
 &\lesssim Mb.
 \end{aligned}
\]
The first inequality follows from Jensen's inequality
conditional on $X$. The second uses independence
across the pairs $(X_i,X_i')$, exchangeability within
each pair and the triangle inequality. The third
follows from Jensen's inequality conditional on $X$
and the Gaussian signs.

For the fourth inequality, let $(G_i')$ be an
independent copy of $(G_i)$. Conditional on $X$,
the variables
\[
 G_i v(X_i)+G_i'\sqrt{M^2-v(X_i)^2},
 \qquad 1\le i\le n,
\]
are independent $N(0,M^2)$ random variables.
Apply Jensen's inequality conditional on $X$ and
$(G_i)$. The last inequality follows from
\eqref{noise} with $\sigma=1$.

Since $\|v\|_\infty\lesssim\sqrt b$,
\[
 \E\Lambda\lesssim b\|v\|_\infty
 \lesssim b^{3/2}=o(b).
\]
This proves the bound on the remainder in \eqref{PB}.

\section{Finite approximations and minimax risk}
\label{entropy}

We use covering numbers in the empirical norm to
control the noise conditional on the design and
bracketing numbers in the population norm to compare
empirical and prediction errors. We begin with a
construction common to both regression models.

\subsection{Covering numbers via grid discretization}

Let $N(u,\B,\rho)$ denote the minimum number of closed
balls of radius $u$ in the metric or pseudometric
$\rho$, with centers in $\B$, needed to cover $\B$.
Set
\[
 \B_1=\{f\in\mathcal L_L:\|f\|_\infty\le\Gamma\},
 \qquad
 \B_2=\mathcal C_L^\Gamma(D),\qquad
 \alpha=d/m.
\]
For $m\in\{1,2\}$, we have
\begin{equation}\label{A1}
 \log N(u,\B_m,\|\cdot\|_\infty)
 \le Cu^{-d/m},\qquad 0<u\le1.
\end{equation}
For the classical entropy bound in the convex case,
see Bronshtein \cite[Theorem~6]{bron} and Gao and
Wellner \cite[Section~2.2]{gw}.
We give a direct proof for both classes using
quantized function values on a grid.

\step{Convex functions}
For $m=2$, fix a cube $z+[0,w]^d$ containing the
closed $L$-neighborhood of $D$, with $w\ge2$.
Define
\[
 K=\left\lceil w\sqrt{(d+2)/u}\right\rceil,\qquad
 a=w/K,\qquad
 V=z+a\{0,\ldots,K\}^d.
\]
For $f\in\B_2$, record the integers
\[
 b_v=\left\lfloor\frac{H_f(v)}{a^2}
                   +\frac12\right\rfloor,
 \qquad v\in V.
\]
For each $x\in D$, choose $y$ with $x_f(y)=x$
and $|y-x|\le L$ as in \eqref{recover}, and let
$v$ be a nearest grid vertex to $y$.
By \eqref{T2},
\[
 0\le f(x)+\tfrac12|x-v|^2-H_f(v)
 \le\tfrac12|y-v|^2\le\tfrac d2a^2.
\]
Since $|a^2b_v-H_f(v)|\le a^2/2$ and
$H_f(v')\le f(x)+|x-v'|^2/2$ for every $v'\in V$,
\[
 \begin{aligned}
 f(x)-\tfrac12(d+1)a^2
 &\le\max_{v'\in V}
 \left\{a^2b_{v'}-\tfrac12|x-v'|^2\right\}\\
 &\le f(x)+\tfrac12a^2.
 \end{aligned}
\]
Thus any two functions with the same record are
within $(d+2)a^2/2\le u$ in the supremum norm.

For three consecutive grid vertices in coordinate
direction $e_i$, convexity of $H_f$ and
$\Lip(\nabla H_f)\le1$ give
\[
 0\le
 \frac{H_f(v+ae_i)-2H_f(v)+H_f(v-ae_i)}{a^2}
 \le1.
\]
Rounding changes this second difference by at most
two in absolute value. Hence
\[
 -2\le b_{v+ae_i}-2b_v+b_{v-ae_i}\le3.
\]

\step{Lipschitz functions}
For $m=1$, take
\[
 K=\left\lceil\frac{4\sqrt d(1+L)}u\right\rceil,
 \qquad a=1/K,\qquad V=a\{0,\ldots,K\}^d,
\]
and record
\[
 b_v=\left\lfloor\frac{2f(v)}u+\frac12\right\rfloor,
 \qquad v\in V.
\]
For each $x\in Q$ and a nearest grid vertex $v$,
\[
 \left|f(x)-\frac u2b_v\right|
 \le L\sqrt d\,a+\frac u4\le\frac u2.
\]
Thus equal records again imply supremum distance
at most $u$. For adjacent vertices,
\[
 |b_{v+ae_i}-b_v|\le\frac{2La}{u}+1\le2.
\]

\step{Counting the records}
In both cases, $a\asymp u^{1/m}$ and
$|b_v|\le C/u$ uniformly over the function class.
First record the $m^d$ entries indexed by
$\{0,\ldots,m-1\}^d$. Order the remaining entries
by increasing sum of their coordinate indices.
For each new entry, at least one coordinate index
is at least $m$, so the preceding $m$ entries in
that direction are already known. The difference
bounds above allow at most six choices for the new
entry.

Choosing one function from each nonempty class of
functions with the same record gives a cover with
centers in $\B_m$. Therefore
\[
 \begin{aligned}
 \log N(u,\B_m,\|\cdot\|_\infty)
 &\le m^d\log(C/u)
 +\{(K+1)^d-m^d\}\log6\\
 &\lesssim u^{-d/m},
 \end{aligned}
\]
which proves \eqref{A1}.

\subsection{Brackets with unequal widths}\label{brackets}

A bracket $[l,r]$ consists of all functions $g$
satisfying $l\le g\le r$ pointwise, where $l$ and $r$
are measurable functions. For a probability measure
$H$, its $L^2(H)$ width is $\|r-l\|_H$.
Let $N_{[\,]}(u,\B,L^2(H))$ denote the bracketing
number, the minimum number of brackets of width at
most $u$ needed to cover $\B$.
Choosing a member of $\B$ from each nonempty bracket,
or adding and subtracting $u/2$ at each point of a
uniform $u/2$-net, gives
\[
 N(u,\B,\|\cdot\|_H)
 \le N_{[\,]}(u,\B,L^2(H))
 \le N(u/2,\B,\|\cdot\|_\infty).
\]
Together with \eqref{A1}, this gives the required
bounds for $\B_1$ and $\B_2$.

\step{Choice of local widths}
For $\B=\mathcal C^\Gamma(D)$ on a polytope, use
the decomposition in Section~\ref{boxes}.
Suppose that $H$ assigns zero mass to the simplex
boundaries. Put
\[
 \alpha=d/2,\qquad
 \theta=\frac{\alpha}{2+\alpha},\qquad
 q_R=H(D_R),\qquad
 S_H=\sum_Rq_R^\theta.
\]
Suppose first that $S_H<\infty$.
For each $R$ with $q_R>0$, define
\[
 w_R=\frac{q_R^\theta}{S_H},\qquad
 u_R=u\sqrt{\frac{w_R}{q_R}}
 =\frac{u q_R^{-1/(2+\alpha)}}{\sqrt{S_H}}.
\]
Then
\[
 q_Ru_R^2=u^2w_R,\qquad
 u_R^{-\alpha}
 =u^{-\alpha}S_H^{1+\alpha/2}w_R.
\]
In particular,
\[
 \sum_{q_R>0}q_Ru_R^2=u^2,\qquad
 \sum_{q_R>0}u_R^{-\alpha}
 =u^{-\alpha}S_H^{1+\alpha/2}.
\]

These widths minimize the sum of inverse powers
subject to the quadratic constraint on the widths.
Indeed, for any $v_R>0$ with
$\sum_{q_R>0}q_Rv_R^2\le u^2$, H\"older's inequality
gives
\[
 \begin{aligned}
 S_H
 &=\sum_{q_R>0}
 (q_Rv_R^2)^\theta(v_R^{-\alpha})^{1-\theta}\\
 &\le\left(\sum_{q_R>0}q_Rv_R^2\right)^\theta
 \left(\sum_{q_R>0}v_R^{-\alpha}\right)^{1-\theta}.
 \end{aligned}
\]
Since $\theta/(1-\theta)=\alpha/2$, it follows that
\[
 \sum_{q_R>0}v_R^{-\alpha}
 \ge u^{-\alpha}S_H^{1+\alpha/2}
 =\sum_{q_R>0}u_R^{-\alpha}.
\]

\step{Construction of the brackets}
Only pieces satisfying
\[
 q_R>
 \left(\frac{u}{2\Gamma\sqrt{S_H}}\right)^{2+\alpha}
\]
have $u_R<2\Gamma$. Since $\sum_Rq_R=1$, there are
at most $(2\Gamma\sqrt{S_H}/u)^{2+\alpha}$ such pieces.

On each of these pieces, use a uniform net of radius
$u_R/(4\Gamma)$ for
\[
 \frac{f\circ T_R}{2\Gamma}
 \in\mathcal C_1^{1/2}([-1,1]^d).
\]
Transform the centers back to the original scale,
restrict them to $D_R$ and add and subtract $u_R/2$.
Use the bracket $[-\Gamma,\Gamma]$ elsewhere.
Combining the local brackets over the disjoint pieces
and applying \eqref{A1} gives
\begin{equation}\label{bracketbound}
 \begin{aligned}
 \|r-l\|_H^2
 &=\sum_{q_R>0}q_R\min\{u_R,2\Gamma\}^2
 \le u^2,\\
 \log N_{[\,]}(u,\B,L^2(H))
 &\le C_d\sum_{\substack{q_R>0\\u_R<2\Gamma}}
 (\Gamma/u_R)^\alpha\\
 &\le C_d(\Gamma/u)^\alpha S_H^{1+\alpha/2}.
 \end{aligned}
\end{equation}

By Jensen's inequality and \eqref{boxesmass},
\[
 \E S_{P_n}
 =\sum_R\E P_n(D_R)^\theta
 \le S_P\lesssim m_D^{1-\theta}.
\]
Since $(1-\theta)(1+\alpha/2)=1$, we obtain
\[
 \log N_{[\,]}(u,\B,L^2(P))
 \lesssim m_D(\Gamma/u)^{d/2}.
\]
Moreover, $S_{P_n}$ has at most $n$ positive terms.

\step{The case of infinite $S_H$}
The assumption that $H$ assigns zero mass to the
simplex boundaries does not by itself imply that
$S_H<\infty$. For example, assigning masses
proportional to $j^{-1/\theta}$ to distinct pieces
gives a divergent harmonic series for $S_H$.

In this case, choose a finite nonempty collection $I$
of positive-mass pieces such that
\[
 \sum_{R\notin I}q_R\le\frac{u^2}{8\Gamma^2}.
\]
Use the bracket $[-\Gamma,\Gamma]$ outside these
pieces and repeat the preceding construction on $I$
with $u/\sqrt2$ in place of $u$ and
$S_I=\sum_{R\in I}q_R^\theta$ in place of $S_H$.
Then
\[
 \begin{aligned}
 \|r-l\|_H^2
 &\le\frac{u^2}{2}
 +4\Gamma^2\sum_{R\notin I}q_R
 \le u^2,\\
 \log N_{[\,]}(u,\B,L^2(H))
 &\lesssim_d(\Gamma/u)^\alpha S_I^{1+\alpha/2}.
 \end{aligned}
\]

\subsection{Comparison of empirical and population norms}

Suppose that $\|g\|_\infty\le B$ for every $g\in\B$,
where $B>0$, and that
\[
 \log N_{[\,]}(u,\B,L^2(P))
 \le C_0u^{-\alpha},\qquad 0<u\le1.
\]
For each such $u$, choose a deterministic cover of
$\B$ by $k=k(u)$ brackets $[l_i,r_i]$ of $L^2(P)$
width at most $u$, with $\log k\le C_0u^{-\alpha}$.
Clipping the endpoints to $[-B,B]$ preserves the
cover and does not increase the bracket widths.

\step{Brackets for absolute differences}
For $g\in[l_i,r_i]$ and $h\in[l_j,r_j]$, put
\[
 \begin{aligned}
 a_{ij}&=\max\{0,l_i-r_j,l_j-r_i\},\\
 b_{ij}&=\max\{r_i-l_j,r_j-l_i\}.
 \end{aligned}
\]
Then
\[
 \begin{gathered}
 0\le a_{ij}\le|g-h|\le b_{ij}\le2B,\\
 b_{ij}-a_{ij}\le(r_i-l_i)+(r_j-l_j),
 \qquad \|b_{ij}-a_{ij}\|_P\le2u.
 \end{gathered}
\]

For any deterministic measurable function $Z$ with
$0\le Z\le1$, convexity of the exponential function
gives
\[
 Pe^{\pm Z}\le1+(e^{\pm1}-1)PZ.
\]
By independence,
\[
 \begin{aligned}
 \E e^{n(P_nZ-2PZ)}
 &\le e^{n(e-3)PZ}\le1,\\
 \E e^{n(PZ/2-P_nZ)}
 &\le e^{n(e^{-1}-1/2)PZ}\le1.
 \end{aligned}
\]
Set
\[
 Z_{ij,-}=\frac{a_{ij}^2}{4B^2},\qquad
 Z_{ij,+}=\frac{b_{ij}^2}{4B^2},
\]
and define
\[
 D_u=\max_{1\le i,j\le k}
 \left\{0,\,
 \tfrac12PZ_{ij,-}-P_nZ_{ij,-},\,
 P_nZ_{ij,+}-2PZ_{ij,+}\right\}.
\]
Summing the exponential moment bounds and applying
a union bound to the corresponding tail probabilities
gives
\begin{equation}\label{Au}
 \begin{gathered}
 \E e^{nD_u}\le1+2e^{2C_0u^{-\alpha}},\\
 \PP(D_u>v)\le2e^{2C_0u^{-\alpha}-nv},
 \qquad v>0.
 \end{gathered}
\end{equation}

\step{Uniform comparison of the norms}
For every $g,h\in\B$, choosing brackets containing
$g$ and $h$ as above gives
\[
 \begin{aligned}
 \|g-h\|_P
 &\le\|a_{ij}\|_P+2u\\
 &\le\sqrt2\|g-h\|_n+2u+2\sqrt2 B\sqrt{D_u},\\
 \|g-h\|_n
 &\le\|b_{ij}\|_n\\
 &\le\sqrt2\|g-h\|_P+2\sqrt2 u+2B\sqrt{D_u}.
 \end{aligned}
\]
In the notation of \eqref{normcomp}, we therefore have
\[
 D_+\vee D_-
 \le2\sqrt2\bigl(u+B\sqrt{D_u}\bigr),
 \qquad D_+\vee D_-\le2B.
\]

Put $r=n^{-1/(2+\alpha)}$, so that
$r^{-\alpha}=nr^2$. By Jensen's inequality and
\eqref{Au},
\[
 \begin{aligned}
 \E D_r
 &\le\frac1n\log\E e^{nD_r}
 \le\frac{\log3+2C_0r^{-\alpha}}n,\\
 \E D_+^2+\E D_-^2
 &\le32(r^2+B^2\E D_r)
 \lesssim r^2.
 \end{aligned}
\]
Moreover, \eqref{Au} gives
\[
 \PP(D_u>u^2)\le2e^{-nu^2/2},
 \qquad (4C_0)^{1/(2+\alpha)}r\le u\le1.
\]
For $t\ge\max\{4\sqrt2,\sqrt{128C_0}\,B\}r$,
taking $u=r$ in the uniform comparison yields
\[
 \begin{aligned}
 \PP(D_+\vee D_->t)
 &\le\PP\left(D_r>\frac{t^2}{32B^2}\right)\\
 &\le2\exp\left\{2C_0r^{-\alpha}
                 -\frac{nt^2}{32B^2}\right\}\\
 &\le2\exp\left(-\frac{nt^2}{64B^2}\right).
 \end{aligned}
\]

For any fixed measurable $A\subseteq\X$, multiplication
by $\ind_A$ does not increase bracket widths.
Applying the same argument to
$\{\ind_Ag:g\in\B\}$ gives the corresponding bounds
for $D_{+,A}$ and $D_{-,A}$, including the analogue
of \eqref{Au} for the restricted class.
Measurability of the suprema for the classes considered
here follows from the countable approximation in
Appendix~\ref{meas}.

Since $r^2=q_m$ for $\alpha=d/m$, this proves
\eqref{normcomp}. For $\B_1$ and $\B_2$, the argument
requires no density assumption on $P$.

\subsection{A truncated chaining bound for Gaussian sums}
\label{chain}

We adapt the chaining argument underlying Dudley's
entropy bound \cite{dudley}, retaining the approximation
error at the final scale. See also
\cite[Section~8.1]{sf}.

\step{Gaussian maxima}
Let $(G_i)$ be a finite or countable family of centered
Gaussian random variables with
$\E G_i^2=s_i^2\le\tau_i^2$, where $\tau_i\ge0$.
With the convention $0/0=0$,
\[
 \E\exp\left(\frac{G_i^2}{4\tau_i^2}\right)
 =\left(1-\frac{s_i^2}{2\tau_i^2}\right)^{-1/2}
 \le\sqrt2.
\]
Consequently, by Jensen's inequality,
\[
 \left\|\max_{1\le i\le k}|G_i|\right\|_{L^2}
 \le2\max_{1\le i\le k}\tau_i
 \sqrt{\log(\sqrt2 k)}.
\]
More generally, for deterministic weights $\ell_i$
satisfying $\sum_i e^{-\ell_i}\le1$, put
\[
 W=\sup_i\left(\frac{G_i^2}{4\tau_i^2}-\ell_i\right)_+.
\]
Then
\[
 \E e^W
 \le1+\sum_i e^{-\ell_i}
 \E\exp\left(\frac{G_i^2}{4\tau_i^2}\right)
 \le1+\sqrt2.
\]
Neither bound requires independence.

\step{Truncated chaining}
For $N\ge1$, let $\xi\sim N(0,\sigma^2 I_N)$ and put
\[
 Z_N(v)=\frac1N\sum_{i=1}^N\xi_i v_i,\qquad
 \|v\|_N^2=\frac1N\sum_{i=1}^N v_i^2.
\]
Fix $t,\alpha>0$ and a nonempty deterministic set
$H_t\subseteq\{v\in\R^N:\|v\|_N\le t\}$ satisfying
\[
 \log N(u,H_t,\|\cdot\|_N)
 \le Au^{-\alpha},\qquad u>0.
\]
Set $u_j=2^{-j}t$ for $j\ge0$ and
$\mathcal N_0=\{0\}$. For each $j\ge1$, fix a
$u_j$-net $\mathcal N_j$ of $H_t$ of minimum
cardinality. For each $v\in H_t$, set $v_0=0$
and choose $v_j\in\mathcal N_j$ with
$\|v-v_j\|_N\le u_j$.

Since $u_{j-1}+u_j=3u_j$, every pair
$(v_j,v_{j-1})$ belongs to
\[
 \mathcal P_j
 =\{(w,z)\in\mathcal N_j\times\mathcal N_{j-1}:
       \|w-z\|_N\le3u_j\},
 \qquad
 |\mathcal P_j|\le\exp(2Au_j^{-\alpha}).
\]
For $(w,z)\in\mathcal P_j$,
\[
 \E Z_N(w-z)^2
 =\frac{\sigma^2}{N}\|w-z\|_N^2
 \le\frac{9\sigma^2u_j^2}{N}.
\]
Apply the preceding exponential moment bound to
the countable family of increments
$Z_N(w-z)$, $(w,z)\in\mathcal P_j$, $j\ge1$,
with
\[
 \tau_j=\frac{3\sigma u_j}{\sqrt N},\qquad
 \ell_j=2Au_j^{-\alpha}+j.
\]
Indeed,
\[
 \sum_{j\ge1}|\mathcal P_j|e^{-\ell_j}
 \le\sum_{j\ge1}e^{-j}<1.
\]
Thus a single nonnegative random variable $W$ with
$\E e^W\le1+\sqrt2$ satisfies
\[
 \max_{(w,z)\in\mathcal P_j}|Z_N(w-z)|
 \le\frac{6\sigma u_j}{\sqrt N}
 \sqrt{2Au_j^{-\alpha}+j+W}
 \qquad(j\ge1).
\]

By telescoping and Cauchy--Schwarz, simultaneously
for all $v\in H_t$, $J\ge1$ and $x\ge1\vee W$,
\begin{equation}\label{N3}
 \begin{aligned}
 |Z_N(v)|
 &\le\sum_{j=1}^J|Z_N(v_j-v_{j-1})|
      +u_J\|\xi\|_N\\
 &\le\frac{6\sigma}{\sqrt N}
 \sum_{j=1}^J
 \left\{\sqrt{2A}\,u_j^{1-\alpha/2}
       +u_j(\sqrt j+\sqrt W)\right\}
       +u_J\|\xi\|_N\\
 &\le\frac{C\sigma}{\sqrt N}
 \left(\sqrt A\sum_{j=1}^Ju_j^{1-\alpha/2}
       +t\sqrt x\right)
       +u_J\|\xi\|_N.
 \end{aligned}
\end{equation}
The last inequality uses
$\sum_{j\ge1}2^{-j}\sqrt j\le2$.
Moreover,
\[
 \PP(W>x)\le(1+\sqrt2)e^{-x}\quad(x\ge0),
 \qquad
 \E W\le\log(1+\sqrt2).
\]

\step{Arbitrary design points}
Let $d\ge4$ and let $x_1,\ldots,x_N\in D$ be
arbitrary. Apply \eqref{N3} with
\[
 H_t=\{(g(x_i))_{i=1}^N:g\in\B_2\},\qquad
 t=\Gamma,\qquad
 \alpha=d/2,\qquad
 \beta=1-1/\alpha=1-2/d.
\]
Since the empirical norm is bounded by the uniform
norm, \eqref{A1} gives the required entropy bound
for $0<u\le1$. The bound extends to all $u>0$
after increasing $A$, by monotonicity of the
covering number and the fact that $0\in H_t$
and $H_t$ lies in the ball of radius $t$ centered
at zero.

Set
\[
 J=1\vee\left\lceil\frac{\log_2 N}{\alpha}\right\rceil,
 \qquad
 \ell_d(N)=
 \begin{cases}
 \log(eN),&d=4,\\
 1,&d>4.
 \end{cases}
\]
Then $2^J\asymp N^{1/\alpha}$,
$Nu_J\le tN^\beta$ and
\[
 \begin{aligned}
 \sum_{j=1}^J u_j^{1-\alpha/2}
 &=t^{1-\alpha/2}
 \begin{cases}
 J,&\alpha=2,\\[2pt]
 \displaystyle
 \frac{2^{J(\alpha/2-1)}-1}
      {1-2^{1-\alpha/2}},&\alpha>2
 \end{cases}\\
 &\lesssim N^{1/2-1/\alpha}\ell_d(N).
 \end{aligned}
\]
Taking $x=1+W$ in \eqref{N3}, multiplying by $N$
and using $\E W\lesssim1$ and
$\E\|\xi\|_N^2=\sigma^2$, we obtain
\begin{equation}\label{A4}
 \begin{aligned}
 \left\|\sup_{g\in\B_2}
 \left|\sum_{i=1}^N\xi_i g(x_i)\right|
 \right\|_{L^2(\xi)}
 &\lesssim
 \sigma\{N^\beta\ell_d(N)+\sqrt N+Nu_J\}\\
 &\lesssim \sigma N^\beta\ell_d(N),
 \end{aligned}
\end{equation}
where the last inequality uses $\beta\ge1/2$.
For $N=0$, the sum on the left is identically zero.

\subsection{Least squares below the critical dimension}
\label{small}

Suppose that $\alpha=d/m<2$. Let $\B$ be the bounded
class of Section~\ref{upper} and set
\[
 S=
 \begin{cases}
 S_{P_n},&\text{for bounded convex functions without
 a slope bound},\\
 1,&\text{otherwise}.
 \end{cases}
\]
By \eqref{A1} and \eqref{bracketbound}, almost surely,
\begin{equation}\label{D1}
 \log N(u,\B,\|\cdot\|_n)
 \lesssim S^{1+\alpha/2}u^{-\alpha}
 \quad(u>0),\qquad
 S\ge1,\qquad \E S\lesssim1.
\end{equation}
Indeed, in the absence of a slope bound,
$S_{P_n}\ge\sum_R P_n(D_R)=1$ almost surely,
and $\E S_{P_n}\le S_P\lesssim1$.
For the other classes, the entropy bound extends
from $0<u\le1$ to all $u>0$ by monotonicity and
uniform boundedness.

\step{A localized Gaussian bound}
Fix $f^*\in\B$ and let $t=t(X)>0$ be measurable.
Put
\[
 H_t=\{(g-f^*)(X):g\in\B,\ \|g-f^*\|_n\le t\},
 \qquad
 M_t=\sup_{v\in H_t}|Z_n(v)|.
\]
Translate a $u/2$-net of $\B$ in the empirical norm
by $-f^*$ and replace the center of each ball
meeting $H_t$ by a point in the intersection.
The resulting $u$-net gives
\[
 \log N(u,H_t,\|\cdot\|_n)
 \le\log N(u/2,\B,\|\cdot\|_n)
 \lesssim S^{1+\alpha/2}u^{-\alpha}.
\]
Apply \eqref{N3} conditionally on $X$ with
$x=1+W$ and let $J\to\infty$. Since $\alpha<2$,
\[
 \sum_{j\ge1}u_j^{1-\alpha/2}
 =\frac{t^{1-\alpha/2}}{2^{1-\alpha/2}-1},
 \qquad u_j=2^{-j}t.
\]
It follows that
\[
 M_t\le\frac{C\sigma}{\sqrt n}
 \left\{S^{(2+\alpha)/4}t^{1-\alpha/2}
       +t\sqrt{1+W}\right\},
 \qquad
 \E_\xi e^W\le1+\sqrt2.
\]
The nets and $W$ may be chosen separately for
each fixed design and radius, since only conditional
bounds are used. Appendix~\ref{meas} establishes
the measurability of $M_t$.

\step{Localization of the least squares error}
Set
\[
 r=\sqrt S\,n^{-1/(2+\alpha)},\qquad
 v=(g^*-f^*)(X),
\]
where $f^*$ and $g^*$ are as in Section~\ref{upper}.
By \eqref{basic},
\[
 \|v\|_n^2\le2Z_n(v).
\]
If $\|v\|_n>r$, convexity of $\B$ gives
\[
 f^*+\frac{r}{\|v\|_n}(g^*-f^*)\in\B,
\]
and hence
\[
 M_r\ge\frac{r}{\|v\|_n}Z_n(v)
 \ge\frac r2\|v\|_n.
\]
Since
\[
 r^{1+\alpha/2}
 =\frac{S^{(2+\alpha)/4}}{\sqrt n},
 \qquad nr^2\ge1,
\]
we obtain in both cases
\[
 \|v\|_n
 \le r+\frac{2M_r}{r}
 \le C\left(r+\sqrt{\frac{1+W}{n}}\right).
\]
The conditional exponential moment bound on $W$
therefore gives
\[
 \begin{aligned}
 \E_\xi\|v\|_n^2&\lesssim r^2,\\
 \PP_\xi\left\{\|v\|_n>
 C\left(r+\sqrt{\frac{2x}{n}}\right)\right\}
 &\le(1+\sqrt2)e^{-x},
 \qquad x\ge1.
 \end{aligned}
\]
In particular, taking $x=nt^2/(8C^2)$ yields
\[
 \PP_\xi\{\|v\|_n>t\}
 \le(1+\sqrt2)\exp\{-nt^2/(8C^2)\},
 \qquad t\ge4Cr.
\]

\step{Prediction risk}
The vector
\[
 v=\Pi_{K_X}Y-f(X)-c\ind
\]
is measurable by Appendix~\ref{meas} and is the
same for every minimizing extension.
Averaging the conditional second moment bound
and using \eqref{D1}, we obtain
\[
 \E_f\|v\|_n^2
 \lesssim\E r^2
 =(\E S)q_m
 \lesssim q_m.
\]
For every fixed measurable $A\subseteq\X$,
\eqref{normcomp} gives
\[
 \|\widehat f_n-f\|_{P,A}
 \le2\|v\|_n+D_++|c|.
\]
Consequently,
\[
 \begin{aligned}
 R_n(f;A)
 &\le12\E_f\|v\|_n^2
      +3\E D_+^2+3\E c^2\\
 &\lesssim q_m+n^{-1}
 \lesssim q_m.
 \end{aligned}
\]
The bound is uniform over $f\in\F$ and applies
to every minimizing extension with measurable
loss on $A$. This proves the remaining upper
risk bounds.

\subsection{Minimax upper bounds from finite nets}
\label{minimax}

We return to arbitrary dimensions, with $m\in\{1,2\}$
and $\alpha=d/m$. A single Gaussian integral yields
risk bounds in both the empirical and population
norms. For the use of metric entropy in deriving
minimax bounds for regression, see Yang and Barron
\cite[Section~3.2]{yb}.

\step{Hellinger affinity}
Let $p_f$ denote the joint density of the observations
with respect to
$d\mu(x,y)=dP^{\otimes n}(x)\,dy$.
Under $f$, for any deterministic $v\in L^2(P)$,
\[
 \begin{aligned}
 \sqrt{\frac{p_{f+v}}{p_f}}(X,f(X)+\xi)
 &=\exp\left\{\frac{n}{4\sigma^2}
 \left(\|\xi\|_n^2-\|\xi-v\|_n^2\right)\right\}\\
 &=\exp\left\{\frac{n}{2\sigma^2}F(v)\right\}.
 \end{aligned}
\]
Since $Z(v)\mid X\sim N(0,\sigma^2\|v\|_n^2/n)$,
\[
 \mathcal A_X(v)
 :=\E_\xi\exp\left\{\frac{n}{2\sigma^2}F(v)\right\}
 =\exp\left\{-\frac{n}{8\sigma^2}\|v\|_n^2\right\}.
\]
Independence of the design points gives the
Hellinger affinity
\begin{equation}\label{affinity}
 \mathcal A(v)
 =\int\sqrt{p_fp_{f+v}}\,d\mu
 =\E_X\mathcal A_X(v)
 =\left(Pe^{-v^2/(8\sigma^2)}\right)^n.
\end{equation}

\step{Construction of the estimator}
We first consider the classes with a Lipschitz
bound and the class $\mathcal C^B(D)$ when $D$ is
a polytope. For a free intercept, we use the
centering argument of Kur et al.\
\cite[arXiv:2006.02044v2, proof of Proposition~2.1]{kg}.

Set $u=\sqrt{q_m}$, so that $u^{-\alpha}=nu^2$.
Let $\kappa=1$ for a free intercept and $\kappa=0$
otherwise, and put
\[
 \begin{aligned}
 f_*&=f-\kappa Pf,\qquad
 a=\kappa(\bar Y-Pf),\\
 Y_i^*&=Y_i-\kappa\bar Y
 =f_*(X_i)+\xi_i-a,
 \qquad
 \bar Y=\frac1n\sum_{i=1}^nY_i.
 \end{aligned}
\]
Then
\[
 \E_f a^2
 =\frac{\kappa}{n}\{\Var_P(f)+\sigma^2\}
 \lesssim n^{-1}.
\]

Choose a deterministic list $\mathcal N$ of
$k$ uniformly bounded functions such that
\[
 \log k\lesssim u^{-\alpha},\qquad
 \sup_{f\in\G}\min_{g\in\mathcal N}
 \|g-f_*\|_P\le u.
\]
For a free intercept,
$\|f_*\|_\infty\le L\diam\X$.
Thus, for every class with a Lipschitz bound,
\eqref{A1} provides a uniform net independent
of the design law.

For $\mathcal C^B(D)$ on a polytope, take one
representative from each nonempty bracket in
the cover constructed in Appendix~\ref{brackets}.
In particular, if $P_0$ denotes uniform probability
on $D$, then
\[
 \|g\|_P\le\sqrt{p_+|D|}\,\|g\|_{P_0},
\]
so brackets of $L^2(P_0)$ width
$u/\sqrt{p_+|D|}$ suffice under \eqref{model}.
Choose Borel versions as in Appendix~\ref{meas}.

Define
\[
 \widehat g\in\arg\min_{g\in\mathcal N}
 \|Y^*-g(X)\|_n^2,\qquad
 \widetilde f=\widehat g+\kappa\bar Y,
\]
taking the first minimizer in a fixed ordering
of $\mathcal N$. The quantity $Pf$ enters only
the analysis of the estimator.

\step{Risk bounds}
For $g\in\mathcal N$, write $e_g=g-f_*$ and
let $B_*>0$ be a uniform bound on $\|e_g\|_\infty$,
independent of $n$ and $f$. Put
\[
 \begin{aligned}
 L_n(g)
 &=\tfrac12\left\{\|Y^*-f_*(X)\|_n^2
                 -\|Y^*-g(X)\|_n^2\right\}\\
 &=F(e_g)-aP_ne_g.
 \end{aligned}
\]
Since $a$ may depend on the noise, we first use
\[
 |aP_ne_g|\le a^2+\tfrac14\|e_g\|_n^2
\]
to obtain
\[
 L_n(g)-a^2
 \le Z(e_g)-\tfrac14\|e_g\|_n^2
 =2F(e_g/2).
\]
Set
\[
 \lambda=\frac1{4\sigma^2},\qquad
 c_{P_n}=\frac1{32\sigma^2},\qquad
 c_P=\frac{1-e^{-c_{P_n}B_*^2}}{B_*^2}.
\]
By convexity,
\[
 e^{-c_{P_n}t}\le1-c_Pt,\qquad
 0\le t\le B_*^2.
\]
The Gaussian integral above and \eqref{affinity}
therefore give
\[
 \begin{aligned}
 \E_\xi\exp\{n\lambda(L_n(g)-a^2)\}
 &\le\mathcal A_X(e_g/2)
 =e^{-nc_{P_n}\|e_g\|_n^2},\\
 \E_f\exp\{n\lambda(L_n(g)-a^2)\}
 &\le\mathcal A(e_g/2)\\
 &=\left(Pe^{-c_{P_n}e_g^2}\right)^n\\
 &\le e^{-nc_P\|e_g\|_P^2}.
 \end{aligned}
\]

For $H=P_n,P$, put
\[
 U_H(g)=n\left\{c_H\|e_g\|_H^2
                  +\lambda(L_n(g)-a^2)\right\}.
\]
Applying the first bound conditionally on $X$
for $H=P_n$ and the second directly for $H=P$
gives $\E_f e^{U_H(g)}\le1$.
By Jensen's inequality,
\[
 \exp\{\E_f U_H(\widehat g)\}
 \le\E_f e^{U_H(\widehat g)}
 \le\sum_{g\in\mathcal N}\E_f e^{U_H(g)}
 \le k.
\]

Choose a deterministic $g_*\in\mathcal N$ with
$\|e_{g_*}\|_P\le u$. Since
$L_n(\widehat g)\ge L_n(g_*)$,
$\E_f Z(e_{g_*})=0$ and
\[
 2|aP_ne_{g_*}|
 \le a^2+\|e_{g_*}\|_n^2,
\]
we obtain
\begin{equation}\label{finiteoracle}
 \begin{aligned}
 c_H\E_f\|e_{\widehat g}\|_H^2
 &\le\frac{\log k}{n}
      +\lambda\E_f\{a^2-L_n(g_*)\}\\
 &\le\frac{\log k}{n}
      +\lambda\left\{\tfrac32\E_f a^2
                      +\|e_{g_*}\|_P^2\right\}\\
 &\lesssim u^2.
 \end{aligned}
\end{equation}
Finally, $\widetilde f-f=e_{\widehat g}+a$.
Hence, for either $H=P_n$ or $H=P$ and every
fixed measurable $A\subseteq\X$,
\[
 \begin{aligned}
 \sup_{f\in\G}\E_f\|\widetilde f-f\|_{H,A}^2
 &\le2\sup_{f\in\G}
 \left\{\E_f\|e_{\widehat g}\|_H^2+\E_f a^2\right\}\\
 &\lesssim q_m.
 \end{aligned}
\]

\step{Interior risk on an arbitrary convex body}
Let $f\in\mathcal C^B(D)$, where $D$ is an arbitrary
convex body, and put
$\rho=\dist(D_0,\partial D)>0$.
Extending each chord of $D_0$ by $\rho$ at both
ends and using monotonicity of secant slopes gives
\[
 \Lip(f|_{D_0})\le2B/\rho.
\]
By \eqref{A1}, there is a uniform $u$-net of
$\mathcal C_{2B/\rho}^B(D_0)$ with logarithmic
cardinality of order at most $u^{-d/2}$.

Extend the net functions by zero outside $D_0$
and set $f^0=\ind_{D_0}f$. For each extended
candidate $g$, put $e_g^0=g-f^0$.
Since $(f-f^0)e_g^0=0$, we have
\[
 \begin{aligned}
 &\tfrac12\left\{\|Y-f^0(X)\|_n^2
                 -\|Y-g(X)\|_n^2\right\}\\
 &\qquad=F(e_g^0)+P_n\{(f-f^0)e_g^0\}
 =F(e_g^0).
 \end{aligned}
\]
Thus the preceding argument applies with
$\kappa=0$ and $e_g^0$ in place of $e_g$.
The resulting estimator satisfies
\[
 \sup_{f\in\mathcal C^B(D)}
 \E_f\|\widetilde f-f\|_{P,D_0}^2
 =
 \sup_{f\in\mathcal C^B(D)}
 \E_f\|\widetilde f-f^0\|_P^2
 \lesssim q_2.
\]
The zero extensions are admissible in the minimax
comparison because the infimum in \eqref{riskdef}
ranges over all measurable estimators.
This completes the proof of the minimax upper bounds.

\subsection{Minimax lower bounds from smooth alternatives}

We use Assouad's method \cite{assouad}.
For convex regression, take $A=D_0$ or $D$, and
for Lipschitz regression take $A=Q$.
All the alternatives constructed below are restrictions
of functions in $C^\infty(\R^d)$.

\step{Construction of the alternatives}
Fix a cube contained in $D_0^\circ$ for $m=2$ or
in $Q^\circ$ for $m=1$. For all sufficiently small
$h>0$, place $M\asymp h^{-d}$ pairwise disjoint
cubes $C_j=z_j+[0,h]^d$ inside this cube.
With the smooth profile $b$ of
Appendix~\ref{multiscale}, define
\[
 \begin{gathered}
 f_\omega(x)
 =q(x)+c'h^m\sum_{j=1}^M
 \omega_j b((x-z_j)/h),
 \qquad \omega\in\{0,1\}^M,\\
 q(x)=
 \begin{cases}
 0,&m=1,\\
 c|x|^2,&m=2.
 \end{cases}
 \end{gathered}
\]
The perturbations have disjoint supports, so
\[
 \|D^\ell(f_\omega-q)\|_\infty
 \le c'h^{m-\ell}\|D^\ell b\|_\infty,
 \qquad 0\le\ell\le m.
\]

For $m=2$, put $R_D=\sup_{x\in D}|x|$ and choose
$c>0$ sufficiently small that
\[
 cR_D^2\le B/2,\qquad 2cR_D\le L/2.
\]
An absent bound may be assigned any fixed positive
value for this construction.
For sufficiently small $c'>0$ and $0<h\le1$,
\[
 \begin{aligned}
 D^2f_\omega
 &\succeq(2c-c'\|D^2b\|_\infty)I_d
 \succeq cI_d,\\
 \|f_\omega\|_{\infty,D}
 &\le cR_D^2+c'h^2\|b\|_\infty\le B,\\
 \Lip(f_\omega)
 &\le2cR_D+c'h\|\nabla b\|_\infty\le L.
 \end{aligned}
\]
For $m=1$, choose $c'>0$ sufficiently small that
\[
 \Lip(f_\omega)
 \le c'\|\nabla b\|_\infty
 \le L/2\le(1-\delta)L
 \qquad(0\le\delta\le\delta_0).
\]
Thus $f_\omega\in\G$ for every $\omega$, with
constants independent of $n$, $\omega$ and $\delta$.

\step{Comparison of neighboring alternatives}
Fix $j\in\{1,\ldots,M\}$ and the remaining
$M-1$ coordinates $\eta\in\{0,1\}^{M-1}$.
For $i=0,1$, let $f^{(i)}$ denote the alternative
whose $j$th coordinate is $i$ and whose remaining
coordinates are given by $\eta$.
Write $p_i=p_{f^{(i)}}$ and
\[
 v_j=f^{(1)}-f^{(0)}
 =c'h^m b((\cdot-z_j)/h).
\]
In particular, $v_j$ does not depend on $\eta$.
By the density bounds in \eqref{model},
\[
 \begin{aligned}
 \Delta_j^2
 &:=\|v_j\|_{P,C_j}^2
 =\|v_j\|_P^2\\
 &=(c')^2h^{d+2m}
 \int_{[0,1]^d}b(t)^2p(z_j+ht)\,dt\\
 &\asymp h^{d+2m},
 \end{aligned}
\]
uniformly in $j$.

Take $h=c_0n^{-1/(d+2m)}$, with $c_0>0$
sufficiently small that $n\Delta_j^2\le\sigma^2/4$
for every $j$. By \eqref{affinity} and Jensen's
inequality,
\[
 \mathcal A(v_j)
 \ge\exp\left\{-\frac{n\Delta_j^2}{8\sigma^2}\right\}
 \ge e^{-1/32}.
\]
For any measurable estimator $\widetilde f$, put
$d_i=\|\widetilde f-f^{(i)}\|_{P,C_j}$.
The triangle inequality and Cauchy--Schwarz give
\[
 \begin{aligned}
 \Delta_j\mathcal A(v_j)
 &\le\int(d_0+d_1)\sqrt{p_0p_1}\,d\mu\\
 &\le\left\{\int(p_0d_0^2+p_1d_1^2)\,d\mu
       \right\}^{1/2}
       \left\{\int(p_0+p_1)\,d\mu\right\}^{1/2}\\
 &=\left(2\sum_{i=0}^1\E_{f^{(i)}}d_i^2
       \right)^{1/2}.
 \end{aligned}
\]
Consequently,
\[
 \frac12\sum_{i=0}^1\E_{f^{(i)}}d_i^2
 \ge\frac14\Delta_j^2\mathcal A(v_j)^2
 \ge\frac14e^{-1/16}\Delta_j^2.
\]

\step{Summation over the cubes}
Averaging over $\eta$ gives, for each $j$,
\[
 2^{-M}\sum_{\omega\in\{0,1\}^M}
 \E_{f_\omega}
 \|\widetilde f-f_\omega\|_{P,C_j}^2
 \ge\frac14e^{-1/16}\Delta_j^2.
\]
Since the cubes are disjoint and contained in $A$,
\begin{equation}\label{lower}
 \begin{aligned}
 \sup_{f\in\G\cap C^\infty(\X)}
 \E_f\|\widetilde f-f\|_{P,A}^2
 &\ge2^{-M}\sum_\omega
 \E_{f_\omega}
 \|\widetilde f-f_\omega\|_{P,A}^2\\
 &\ge\frac14e^{-1/16}
 \sum_{j=1}^M\Delta_j^2\\
 &\gtrsim Mh^{d+2m}
 \asymp h^{2m}
 \asymp q_m.
 \end{aligned}
\end{equation}

Taking the infimum over measurable estimators and
combining \eqref{lower} with Appendix~\ref{minimax}
proves all the minimax assertions in
Theorems~\ref{conv} and~\ref{lip}, including those
for smooth truths without a common bound on
higher derivatives.

For the least squares models and loss regions
in \eqref{C} and \eqref{L}, Appendix~\ref{meas}
gives $M_n(\G;A)\le R_n(\G;A)$ whenever the same
selection rule has measurable loss on $A$ for
every $f\in\G$. Hence, for $d<2m$, \eqref{lower}
and Appendix~\ref{small} yield
\[
 q_m\lesssim M_n(\G;A)
 \le R_n(\G;A)
 \lesssim q_m=b_m.
\]
This completes the proofs of \eqref{C} and \eqref{L}.

\section{Noise weights at a line of maximal slope}
\label{edges}

We prove \eqref{band} and \eqref{Wnorm}.
Within each band, we express the noise term through
differences of cell averages at successive scales.
In dimensions three and higher, we bound the
contribution of each scale separately. In the plane,
summing these bounds would introduce a factor
proportional to the number of scales. We therefore
combine the contributions before taking absolute
values.

\subsection{Consecutive cells in dimensions three and higher}

For $d\ge3$, the choice of scales in \eqref{ells}
also permits a grid whose cell volume is independent
of the band width. For $w=2^{-i}\in[64r^4,1/4]$, put
\[
 q=\left\lceil\frac{3i}{4d}\right\rceil,\qquad
 \ell'=r^2 2^{-Dq},\qquad h'=r^3 2^q.
\]
Then
\begin{equation}\label{oldgrid}
 \begin{aligned}
 n\ell'(h')^D&=nr^{3d-1},&
 \ell'/w&\le r^2/\sqrt w\le1/8,\\
 \ell'/\sqrt w
 &=r^2 2^{i/2-Dq}\le r^2w^\theta,&
 w(h')^2/\ell'
 &=r^4 2^{-i+(d+1)q}
 \le2^{d+1}r^4w^\theta.
 \end{aligned}
\end{equation}
Indeed, before rounding, both exponents in the
second line equal $-i\theta$.

We use the grid in \eqref{ells} throughout, so that
the same choice of end strips applies in all
dimensions. Since $w_{\min}\ge r^{4/3}\ge64r^4$
for all sufficiently large $n$, the preceding
calculation applies to every band under consideration.
Dyadic rounding gives $h=h'$ and
$\ell'\le\ell\le2^D\ell'$. Consequently,
\[
 1\le nr^{3d-1}\le nv\le2^Dnr^{3d-1}\le C_d,
 \qquad v=\ell h^D.
\]

Let $\mathcal D_k$ be the level-$k$ grid of
\eqref{ells}, with side lengths
$\ell_k=2^k\ell$ and $h_k=2^kh$.
Write $C'\prec C$ if $C'$ is a child of $C$.
For $C\in\mathcal D_k$, put
\[
 b_C=
 \begin{cases}
 \displaystyle n^{-1}\sum_{X_i\in C}|\xi_i|,
 &k=0,\\[4pt]
 \displaystyle\sum_{C'\prec C}|Z_{C'}(1)|,
 &k>0,
 \end{cases}
 \qquad o_C=\osc_C e.
\]
The difference between the averages of $e$ over
a child and its parent is bounded in absolute
value by the oscillation of $e$ on the parent.
Thus
\begin{equation}\label{weights}
 \begin{aligned}
 |Z_A(e-e_K)|
 &\le |Z_A(e-e_0)|
      +\sum_{k=1}^K|Z_A(e_{k-1}-e_k)|\\
 &\le\sum_{k=0}^K\sum_{C\in\mathcal D_k}b_Co_C.
 \end{aligned}
\end{equation}

\step{A tail bound for consecutive cells}
Fix $k$ and put
\[
 \lambda=\ell_k,\qquad s=h_k,\qquad
 \alpha_k=2^{-kd/2}.
\]
Fix a first-coordinate interval $I$ of length
$\lambda$ and group $N$ consecutive cells in one
transverse coordinate direction. For their union
$U=I\times B$, write
\[
 b(U)=\sum_{\substack{C\in\mathcal D_k\\C\subseteq U}}b_C,
 \qquad
 n\alpha_k^2|U|=nvN\in[N,C_dN].
\]

Within $U$, group the observations individually
when $k=0$ and by child cell when $k>0$.
Writing $G$ for the resulting groups of indices
and $M_U=nP_n(U)$, we have
\[
 nb(U)=\sum_G\left|\sum_{i\in G}\xi_i\right|,
 \qquad \sum_G|G|=M_U.
\]
The number of groups is at most
$2^dN+\alpha_k^2M_U$.
Conditional on $X$, the sums over distinct groups
are independent. Using $e^{|x|}\le e^x+e^{-x}$
and setting $c_1=\log2+1/2$, we obtain
\begin{align*}
 \E_\xi e^{\alpha_k nb(U)/\sigma}
 &\le\prod_G 2e^{\alpha_k^2|G|/2}
 \le2^{2^dN}e^{c_1\alpha_k^2M_U},\\
 \E e^{\alpha_k nb(U)/\sigma}
 &\le2^{2^dN}
 \{1+P(U)(e^{c_1\alpha_k^2}-1)\}^n\\
 &\le\exp\{2^dN\log2
       +np_+|U|\alpha_k^2(e^{c_1}-1)\}\\
 &\le e^{CN}.
\end{align*}
Here we used the binomial distribution of $M_U$
and the inequality $e^{c_1x}-1\le x(e^{c_1}-1)$
for $0\le x\le1$.
With $\tau=\sigma\alpha_k$, Markov's inequality
gives
\begin{equation}\label{raw}
 \PP\{b(U)>t\tau|U|\}
 \le\exp\{CN-tn\alpha_k^2|U|\}
 \le e^{-Nt/2},
 \qquad t\ge t_0=1\vee(2C).
\end{equation}

\step{From the tail bound to a bound on each row}
First consider a band away from the ends.
The following argument applies to any nonnegative
weights satisfying \eqref{raw} for fixed $\tau>0$
and $t_0\ge1$.

Within $I\times Q'$, repeatedly pair adjacent boxes
in the chosen transverse direction until they span
that coordinate. Each resulting box $U=I\times B$
consists of $N$ cells and has longest transverse
side $Ns$. For $Ns<1$, its parent $U^+$ has
longest transverse side $2Ns$. Put
\[
 c_U=\frac{D(Ns)^2}{\lambda},\qquad
 a_U=
 \begin{cases}
 \displaystyle\inf_{z\in B}D_I(z),&Ns<1,\\
 0,&Ns=1,
 \end{cases}
 \qquad
 E_U=(b(U)-t_0\tau|U|)_+.
\]
For every cell $C\subseteq U$, \eqref{row} gives
$o_C\le a_U+c_U$ when $Ns<1$.
When $Ns=1$, the same bound follows from
\[
 o_C\le2\sqrt d\le D/\lambda=c_U,
\]
since $\Lip(e)\le2$ and $\lambda\le w/2\le1/8$.

As $a_{U^+}\le a_U$ and $c_{U^+}=4c_U$,
\[
 \begin{aligned}
 0\le(o_C\wedge a_U)-(o_C\wedge a_{U^+})
 &\le\min\{a_U-a_{U^+},4c_U\}
 =:\delta_U,\\
 o_C&\le c_C+
 \sum_{\substack{U\supseteq C\\Ns<1}}\delta_U,\\
 b(U)\delta_U
 &\le t_0\tau|U|(a_U-a_{U^+})+4c_UE_U.
 \end{aligned}
\]
The second inequality follows by telescoping from
$C$ to the largest box containing it, where $a_U=0$.
The last inequality uses the two bounds on
$\delta_U$ for the contributions below and above
the threshold $t_0\tau|U|$, respectively.

Since the children partition their parent,
\[
 \sum_{U:\,Ns<1}|U|(a_U-a_{U^+})
 =\sum_{C\subseteq I\times Q'}|C|a_C
 \le\lambda\int_{Q'}D_I(y)\,dy.
\]
Multiplying the bound on $o_C$ by $b_C$ and
summing over the row gives
\begin{equation}\label{rowmass}
 \begin{aligned}
 \sum_{C\subseteq I\times Q'}b_Co_C
 &\le t_0\tau\lambda\int_{Q'}D_I(y)\,dy+V_I,\\
 V_I&=\sum_{C\subseteq I\times Q'}c_Cb_C
       +4\sum_{U:\,Ns<1}c_UE_U.
 \end{aligned}
\end{equation}

At each stage, the boxes consisting of $N$ cells
have total volume $\lambda$ in the row.
Integrating \eqref{raw} yields
\begin{align*}
 \E E_U
 &\le\tau|U|\int_{t_0}^\infty e^{-Nt/2}\,dt
 =\frac{2\tau|U|}{N}e^{-Nt_0/2},\\
 \E b_C&\le(t_0+2)\tau|C|,\\
 \E V_I
 &\le D\tau s^2
 \left(t_0+2+8\sum_{j\ge0}2^j e^{-2^jt_0/2}\right)
 \lesssim\tau s^2.
\end{align*}

\step{Summation over rows and scales}
Write $V_{I,k}$ for $V_I$ at level $k$ and put
$V_A=\sum_{k,I}V_{I,k}$.
Summing \eqref{rowmass} over the $w/\ell_k$ rows
and using \eqref{row} and \eqref{weights} gives
\[
 \begin{aligned}
 |Z_A(e-e_K)|
 &\le12t_0\sigma\frac{R_w}{\sqrt w}
       \sum_{k=0}^K\alpha_k\ell_k+V_A,\\
 \E V_A
 &\lesssim\sigma\sum_{k=0}^K
       \alpha_k\frac{wh_k^2}{\ell_k}\\
 &=\sigma\frac{wh^2}{\ell}
       \sum_{k=0}^K2^{k(1-d/2)}.
 \end{aligned}
\]
For the reflected band, apply the same argument
to $-e(1-t,y)$.

On an end strip, $h\asymp\ell$ and
$o_C\lesssim2^k\ell$ by the Lipschitz bound.
Thus we may take
\[
 \begin{aligned}
 V_A&=C\ell\sum_{k=0}^K2^k
             \sum_{C\in\mathcal D_k}b_C,\\
 \E V_A
 &\lesssim\sigma w\ell
       \sum_{k=0}^K2^{k(1-d/2)}.
 \end{aligned}
\]
Since $\alpha_k\ell_k=\ell\,2^{k(1-d/2)}$ and
the geometric series converges for $d\ge3$,
\eqref{ells} gives
\[
 |Z_A(e-e_K)|
 \le C\sigma\frac{\ell R_w}{\sqrt w}+V_A,
 \qquad
 \E V_A\lesssim\sigma\frac{wh^2}{\ell}
 \lesssim\sigma\rho^2\gamma,
\]
where $R_w=0$ on an end strip.
The random variable $V_A$ is the same for every
$g\in\mathcal L_1$. This proves \eqref{band}
for $d\ge3$. 

\subsection{Combining the levels in the plane}

For $d=2$, the geometric sum in the preceding
subsection equals $K+1$. We combine the signed
coefficients across levels before taking absolute
values. Orthogonality reduces the resulting
dependence on $K$ to a factor of order $\sqrt K$,
which the larger cell volume in \eqref{ells}
allows us to absorb.

In the plane, $w_{\min}=z$, $w=2^jz$ and
$\gamma=2^{-j/8}$. By \eqref{ells},
\[
 \ell=\up{z^2 2^{3j/8}},\qquad
 h=\up{z^2 2^{-3j/8}},\qquad
 nv=n\ell h\ge nz^4\ge a_n,\qquad
 1+K\lesssim a_n.
\]

\step{Differences of adjacent cell averages}
Orient each edge $E=(C,C')$ between adjacent
level-zero cells in $A$ in the direction of
increasing coordinate and put
\[
 \Delta_E e=\avg{e}{C'}-\avg{e}{C}.
\]
Since the closures of the two cells share a face,
$|\Delta_E e|\le o_C+o_{C'}$.
We derive a single coefficient for each such
difference by summing over all levels.

For $M=2^k$, $1\le k\le K$, let $\mathsf A$
denote averaging over $z_1,\ldots,z_M$ and
$\mathsf H$ averaging over the left or right half
$I_s$, with $s=-1$ or $+1$, respectively.
Set $\lambda_i=\min\{i,M-i\}/M$ for $0\le i\le M$.
Since $\lambda_0=\lambda_M=0$, the discrete
counterpart of \eqref{halves} is
\[
 \begin{aligned}
 (\mathsf H-\mathsf A)z
 &=\frac1M\sum_{i=1}^M
       (2\ind_{I_s}(i)-1)z_i\\
 &=s\sum_{i=1}^M(\lambda_{i-1}-\lambda_i)z_i\\
 &=s\sum_{i=1}^{M-1}\lambda_i(z_{i+1}-z_i).
 \end{aligned}
\]

In the level-$k$ block containing $x$, arrange the
fine cell averages in an $M\times M$ array
$\mathbf u=(\avg{e}{C_{il}})_{i,l=1}^M$.
In coordinate $i$, let $\mathsf H_i$ average over
the half $I_{s_i}$ corresponding to the child
containing $x$. By \eqref{telescope},
\begin{equation}\label{edgeid}
 \begin{aligned}
 e_{k-1}(x)-e_k(x)
 &=[(\mathsf H_1-\mathsf A_1)\mathsf H_2
    +\mathsf A_1(\mathsf H_2-\mathsf A_2)]\mathbf u\\
 &=\sum_E c_{kE}(x)\Delta_E e,\\
 c_{kE}(x)
 &=
 \begin{cases}
 \displaystyle
 \frac{2s_1}{M}\lambda_i\ind_{I_{s_2}}(l),
 &E=(C_{il},C_{i+1,l}),\\[4pt]
 \displaystyle\frac{s_2}{M}\lambda_l,
 &E=(C_{il},C_{i,l+1}),\\[4pt]
 0,&\text{otherwise}.
 \end{cases}
 \end{aligned}
\end{equation}
Extend the coefficients by zero outside $A$.

\step{Orthogonality across levels}
For a fixed edge $E$, let $B_k(E)$ be the level-$k$
block containing both cells, or the empty set if
no such block exists. The coefficient $c_{kE}$
is supported on $B_k(E)$ and has integral zero,
since its sign changes between the two halves
in the direction of the edge.

Moreover, $c_{kE}$ is constant on each child of
$B_k(E)$. For $k<l$, a nonempty $B_k(E)$ lies
in a single child of $B_l(E)$, so $c_{lE}$ is
constant on $B_k(E)$. Consequently,
\[
 \int_A c_{kE}(x)c_{lE}(x)\,dx=0
 \qquad(k\ne l).
\]
By \eqref{edgeid}, the absolute coefficient is
bounded by $1/M$ on half the block in the first
direction and by $1/(2M)$ on the entire block
in the second. Hence
\[
 \|c_{kE}\|_{2,A}^2
 \le M^2v\max\left\{\frac1{2M^2},
                         \frac1{4M^2}\right\}
 =\frac v2.
\]

Put $c_E=\sum_{k=1}^Kc_{kE}$. Using orthogonality
with respect to Lebesgue measure before applying
the density upper bound, we obtain
\begin{equation}\label{orth}
 \begin{aligned}
 e_0-e_K&=\sum_E c_E\Delta_E e
 \quad\text{on }A,\\
 |c_E|&\le\sum_{k=1}^K2^{-k}\ind_{B_k(E)}\le1,\\
 c_E^2&\le4\sum_{k=1}^K4^{-k}\ind_{B_k(E)},\\
 P(c_E^2)
 &\le p_+\int_A c_E^2
 =p_+\sum_{k=1}^K\|c_{kE}\|_{2,A}^2
 \le p_+Kv/2.
 \end{aligned}
\end{equation}
The third bound follows because the sum of the
nonzero powers of two at any point is at most
twice the largest term.

\step{Exponential moment bounds}
For each fine cell $C$ and each edge $E$, put
\[
 H_C=\frac1{\sigma nv}\sum_{X_i\in C}|\xi_i|,
 \qquad
 H_E=\frac{|Z(c_E)|}{\sigma v},
 \qquad
 o_E=|\Delta_E e|.
\]
Let $a$ index either a cell or an edge.
With $G_i=\xi_i/\sigma$, write
\[
 U_{i,a}=
 \begin{cases}
 \ind_C(X_i)|G_i|,&a=C,\\
 c_E(X_i)G_i,&a=E,
 \end{cases}
 \qquad
 H_a=\frac1{nv}\left|\sum_{i=1}^n U_{i,a}\right|.
\]
For each fixed $a$, the variables $U_{i,a}$ are
independent and identically distributed.
By \eqref{orth} and $P(C)\le p_+v$,
\[
 |\E U_{i,a}|\lesssim v,\qquad
 \E\big[U_{i,a}^2e^{|U_{i,a}|}\big]
 \lesssim(1+K)v.
\]
Taking $t=1/(nv)\le1$ and using
$e^x\le1+x+x^2e^{|x|}$ gives
\[
 \begin{aligned}
 \E e^{H_a}
 &\le\sum_\pm\left(\E e^{\pm tU_{1,a}}\right)^n\\
 &\le2\exp\{Cn(tv+t^2(1+K)v)\}\\
 &=2\exp\left\{C\left(1+\frac{1+K}{nv}\right)\right\}
 \lesssim1,
 \end{aligned}
\]
since $1+K\lesssim a_n\le nv$.

\step{Summation over cells and edges}
Each fine cell has at most four neighbors.
Thus \eqref{sumosc} and \eqref{ells} give
\begin{equation}\label{weightedosc}
 \begin{aligned}
 \sum_a v o_a
 &\le5\sum_C v o_C\\
 &\lesssim\ell R_w/\sqrt w+wh^2/\ell\\
 &\lesssim2^{-j/8}(\rho R_w+\rho^2),
 \qquad o_a\lesssim\ell.
 \end{aligned}
\end{equation}
The individual oscillation bound follows from
$\Lip(e)\le2$ and $h\lesssim\ell$.
On an end strip, take $R_w=0$ and use
$w\ell\asymp wh^2/\ell$.

Set $T_j=j+1$. The exponential moment bound gives
\[
 \E(H_a-2T_j)_+
 \le e^{-2T_j}\E e^{H_a}
 \lesssim e^{-2j}.
\]
There are at most $3w/v$ cells and edges in total.
Splitting $e-e_K=(e-e_0)+(e_0-e_K)$ and using
\eqref{orth}, we obtain
\[
 \begin{aligned}
 |Z_A(e-e_K)|
 &\le\sigma\sum_a v H_a o_a\\
 &\le2\sigma T_j\sum_a v o_a+V_A,\qquad
 V_A=C\sigma\ell v\sum_a(H_a-2T_j)_+,\\
 \E V_A
 &\lesssim\sigma\ell w e^{-2j}\\
 &\lesssim\sigma\rho^2\gamma\,2^{3j/2}e^{-2j}
 \lesssim\sigma\rho^2\gamma.
 \end{aligned}
\]
The last line uses $w=2^jz$, $\rho=z^{3/2}$ and
$\ell\asymp\rho\sqrt w\,\gamma$.
The random variable $V_A$ is the same for every
$g\in\mathcal L_1$. Together with
\eqref{weightedosc}, this proves \eqref{band}
in the plane.

\subsection{A norm comparison with leading constant one}
\label{normone}

We prove \eqref{Wnorm} in all dimensions.
The key is to approximate $|v|$ on each cell by
its conditional root mean square, thereby preserving
the population norm exactly.

Let $\mathcal D_j$ be the dyadic partition of $Q$
into cubes of side $2^{-j}$. For $C\in\mathcal D_j$,
define
\[
 A_j u(x)=\frac{P(\ind_C u)}{P(C)},\qquad x\in C,
\]
where $P(C)>0$ by \eqref{model}. Put
\[
 \begin{gathered}
 J=\lfloor d^{-1}\log_2 n\rfloor,\qquad
 s_j=\sqrt d\,2^{-j},\\
 D_j^2=\sum_{C\in\mathcal D_j}
 \frac{\{P_n(C)-P(C)\}^2}{P(C)},\qquad
 D_*=\sum_{j=1}^J s_{j-1}D_j.
 \end{gathered}
\]

For Lipschitz functions $u,v$, write
$L_u=\Lip(u)$ and $L_v=\Lip(v)$.
If $x$ belongs to a level-$j$ cell and $y$ to
its parent, then
\[
 |u(x)v(x)-u(y)v(y)|
 \le s_{j-1}\{L_u|v(y)|+L_v|u(x)|\}.
\]
Averaging over $x$ in the child and $y$ in the
parent under their respective conditional
distributions and applying Jensen's inequality
gives
\[
 \begin{aligned}
 |A_j(uv)-A_{j-1}(uv)|
 &\le s_{j-1}
 \{L_u A_{j-1}|v|+L_v A_j|u|\},\\
 \|A_j(uv)-A_{j-1}(uv)\|_P
 &\le s_{j-1}
 (L_u\|v\|_P+L_v\|u\|_P).
 \end{aligned}
\]
For any function $z$ constant on each cell of
$\mathcal D_j$, Cauchy--Schwarz gives
\[
 |(P_n-P)z|\le D_j\|z\|_P.
\]
Since $A_0(uv)$ is constant, telescoping over
the levels and applying the pointwise bound
within each final cell yield
\begin{equation}\label{prod}
 \begin{aligned}
 |(P_n-P)A_J(uv)|
 &\le\sum_{j=1}^J
 D_j\|A_j(uv)-A_{j-1}(uv)\|_P\\
 &\le D_*(L_u\|v\|_P+L_v\|u\|_P),\\
 |P_n\{uv-A_J(uv)\}|
 &\le s_J\{L_u P_n A_J|v|+L_v\|u\|_n\}.
 \end{aligned}
\end{equation}

Now take $u=v$ and put $b_J=\sqrt{A_J(v^2)}$.
For $x\in C\in\mathcal D_J$, the reverse triangle
inequality in $L^2(P(\cdot\mid C))$ gives
\[
 \bigl|b_J(x)-|v(x)|\bigr|
 \le\left\{\frac1{P(C)}
 \int_C|v(y)-v(x)|^2\,dP(y)\right\}^{1/2}
 \le L_v s_J.
\]
In particular,
\[
 \big|\|v\|_n-\|b_J\|_n\big|\le L_v s_J.
\]
Since $Pb_J^2=Pv^2$, \eqref{prod} gives
\[
 \begin{aligned}
 &\big|\|b_J\|_n-\|v\|_P\big|
       (\|b_J\|_n+\|v\|_P)\\
 &\qquad=|(P_n-P)b_J^2|
 \le2D_*L_v\|v\|_P.
 \end{aligned}
\]
Dividing by $\|b_J\|_n+\|v\|_P$ when positive,
we obtain
\[
 \big|\|v\|_n-\|v\|_P\big|
 \le L_v W,\qquad
 W=s_J+2D_*.
\]
The random variable $W$ depends only on the design,
so the bound holds simultaneously for all
Lipschitz functions $v$.

By the binomial variance formula,
\[
 \E D_j^2
 =\frac1n\sum_{C\in\mathcal D_j}\{1-P(C)\}
 =\frac{2^{jd}-1}{n}.
\]
Minkowski's inequality therefore gives
\[
 \begin{aligned}
 \sqrt{\E W^2}
 &\le s_J+2\sum_{j=1}^J
       s_{j-1}\sqrt{\E D_j^2}\\
 &\lesssim 2^{-J}
       +n^{-1/2}\sum_{j=1}^J 2^{j(d/2-1)}.
 \end{aligned}
\]
Summing the geometric series and using
$2^{-J}\asymp n^{-1/d}$ yields
\[
 \begin{array}{c|cccc}
 &d=1&d=2&d=3&d\ge4\\ \hline
 \E W^2\ \lesssim
 &n^{-1}
 &a_n^2/n
 &n^{-2/3}
 &n^{-2/d}\\[3pt]
 \E W^2/B_n\ \lesssim
 &a_n^{-1}
 &a_n^{5/4}n^{-1/4}
 &a_n^{-1}n^{-1/6}
 &n^{-2(d-1)/[d(3d-1)]}
 \end{array}
\]
In particular, $\E W^2=o(B_n)$ in every dimension.
This proves \eqref{Wnorm}.

\section{Concentration, geometry and measurable fits}
\label{meas}

\subsection{Replacing one observation}

Let $S$ be an integrable function of the independent
pairs $(X_i,\xi_i)$ in \eqref{model}, and let $S^{(i)}$
be obtained by replacing the $i$th pair by an
independent copy. For a bounded nonnegative
deterministic measurable function $H$, put
\[
 B_i=H(X_i)(1+|\xi_i|)
\]
and let $B_i'$ denote the corresponding independent
copy. Suppose that
\[
 |S-S^{(i)}|\le\frac{B_i+B_i'}n
 \qquad(1\le i\le n)
\]
almost surely. If $P(H^2)>0$, then for every $t>0$,
\begin{equation}\label{replace}
 \PP\{|S-\E S|\ge t\}
 \le2\exp\left[
 -c_\sigma n\min\left\{
 \frac{t^2}{P(H^2)},\frac{t}{\|H\|_\infty}
 \right\}\right].
\end{equation}
For $H=M\ind_A$, the denominators are $M^2P(A)$
and $M$, respectively. If $P(H^2)=0$, then $S$
is constant almost surely.

Let $\E_i$ denote conditional expectation given
the first $i$ pairs, with $\E_0=\E$, and put
$m_B=\E B_i$. By independence,
$\E_i S^{(i)}=\E_{i-1}S$. Hence the martingale
differences satisfy
\[
 \begin{aligned}
 d_i&=(\E_i-\E_{i-1})S=\E_i(S-S^{(i)}),\\
 |d_i|&\le(B_i+m_B)/n,\qquad \E_{i-1}d_i=0.
 \end{aligned}
\]
If $P(H^2)=0$, all the differences vanish almost
surely. Otherwise, set $K=\|H\|_\infty>0$ and
$V_i=1+|\xi_i|$. Then
\[
 B_i/K\le V_i,\qquad
 m_B/K\le\E V_i,\qquad
 m_B^2\le P(H^2)(\E V_i)^2.
\]
Independence of $X_i$ and $\xi_i$ gives
\[
 \begin{aligned}
 \E\left[(B_i+m_B)^2e^{(B_i+m_B)/K}\right]
 &\le2e^{\E V_i}
 \left\{P(H^2)\E[V_i^2e^{V_i}]
       +m_B^2\E e^{V_i}\right\}\\
 &\le C_\sigma P(H^2).
 \end{aligned}
\]
Since $B_i$ is independent of the first $i-1$
pairs, the inequality $e^x\le1+x+x^2e^{|x|}$
yields, for $|u|\le n/K$,
\[
 \begin{aligned}
 \E_{i-1}e^{ud_i}
 &\le1+u^2\E_{i-1}[d_i^2e^{|ud_i|}]\\
 &\le\exp\{C_\sigma u^2P(H^2)/n^2\}.
 \end{aligned}
\]
Successive conditioning therefore gives
\[
 \E e^{u(S-\E S)}
 \le\exp\{C_\sigma u^2P(H^2)/n\}.
\]
Applying Markov's inequality with
\[
 u=\pm n\min\left\{\frac1K,
           \frac{t}{2C_\sigma P(H^2)}\right\}
\]
proves \eqref{replace}.

\subsection{Convex domains and supporting planes}

For $B(o,r)\subset D$ and $0<s<1$, convexity gives
$(1-s)D+so+B(0,sr)\subseteq D$. Hence
\[
 |\partial D|
 \le |D|\{1-(1-s)^d\}\longrightarrow0
 \qquad(s\downarrow0).
\]

Let $g\in\mathcal C^\Gamma(D)$ and let distinct
$x,y\in D$ be at distance at least $r>0$ from
$\partial D$. With $u=(y-x)/|y-x|$, monotonicity
of secant slopes gives
\[
 -\frac{2\Gamma}{r}
 \le\frac{g(x)-g(x-ru)}r
 \le\frac{g(y)-g(x)}{|y-x|}
 \le\frac{g(y+ru)-g(y)}r
 \le\frac{2\Gamma}{r}.
\]
We also use the elementary fact that a continuous,
locally convex function on a segment is convex.

With a Lipschitz bound, Appendix~\ref{envelope}
provides supporting planes at every point of $D$.
For $g\in\mathcal C^B(D)$ and
$X_i\in\operatorname{int}D$, put
$r_i=\dist(X_i,\partial D)$.
Apply the same argument on
$\overline B(X_i,r_i/2)$, where $g$ is Lipschitz
by the preceding bound, to obtain a supporting
slope $p_i$ at $X_i$.

For every $x\in D$ and sufficiently small $s>0$,
\[
 s p_i^\top(x-X_i)
 \le g(X_i+s(x-X_i))-g(X_i)
 \le s\{g(x)-g(X_i)\}.
\]
Thus $p_i$ supports $g$ on $D$, and
\[
 r_i|p_i|
 =\sup_{|u|\le r_i}p_i^\top u
 \le\sup_{|u|\le r_i}\{g(X_i+u)-g(X_i)\}
 \le2B.
\]

\step{Counting simplices}
A $d$-dimensional polytope described by $r$
linear inequalities admits a decomposition into
at most $r^{d-1}$ simplices with disjoint interiors.
For $d=1$ this is immediate. For $d\ge2$, there
are at most $r$ facets, each described in its
affine hull by at most $r-1$ inequalities.
By induction, decomposing the facets and joining
the resulting simplices to a common interior
point gives at most
\[
 r(r-1)^{d-2}\le r^{d-1}
\]
simplices with disjoint interiors.

Intersecting the polytope with a grid cell adds
at most $2d$ inequalities. Each full-dimensional
intersection therefore requires at most
$(r+2d)^{d-1}$ simplices. Since a fixed polytope
meets $O(h^{-d})$ grid cells of side $h$, the
total number of simplices is $O(h^{-d})$,
ignoring intersections of zero volume.

\subsection{Countable approximation and a measurable fit}

For a Lipschitz class, first bound the absolute
value at a fixed point by a positive integer,
then take the union over all such integers.
For $\mathcal C^B(D)$, consider the nonempty sets
\[
 D^{(j)}=\{x\in D:\dist(x,\partial D)\ge1/j\},
\]
on which the common Lipschitz bound is $2Bj$.

On a compact set with a common Lipschitz bound
$L'$ and a common value bound, round the function
values on a finite $1/k$-net to the nearest
multiples of $1/k$. Choose one representative
from the class for each realized pattern.
For functions $g,u$ with the same pattern and
a nearest net point $z$ to $x$,
\[
 \begin{aligned}
 |g(x)-u(x)|
 &\le |g(x)-g(z)|+|g(z)-u(z)|+|u(z)-u(x)|\\
 &\le(2L'+1)/k.
 \end{aligned}
\]

For $\mathcal C^B(D)$, set each representative
equal to $B$ on $\partial D$. This preserves
convexity because a strict convex combination
on the boundary must have both endpoints there.
Continuity on the interior makes the resulting
representatives Borel measurable.

Taking the union over all indices gives a
countable family dense under uniform convergence
on compact subsets of the interior, and under
uniform convergence on the entire domain for
Lipschitz classes. The same construction applies
to the classes in \eqref{slabnoise}, since
\[
 \|u\|_{\infty,A}
 \le |A|^{-1}\int_A|u|+L_*\diam A
 \le M+L_*\diam A.
\]

\step{A measurable least squares fit}
Enumerate the countable family for $\F$ as
$(g_i)_{i\ge1}$ and put
\[
 \ell_i=\|Y-g_i(X)\|_n^2,\qquad
 \ell_*=\inf_{i\ge1}\ell_i.
\]
By the preceding approximation,
\[
 \ell_*=\inf_{g\in\F}\|Y-g(X)\|_n^2
\]
for every design in the Lipschitz classes and
whenever all observations lie in the interior
for $\mathcal C^B(D)$. The latter event has
probability one under \eqref{model}.

For $j\ge1$, choose the measurable index
\[
 i(j)=\min\{i\ge1:\ell_i<\ell_*+1/j\}.
\]
By the projection inequality, on the designs
specified above,
\[
 \|g_{i(j)}(X)-\Pi_{K_X}Y\|_n^2
 \le\ell_{i(j)}-\ell_*<1/j.
\]
Thus $g_{i(j)}(X)\to\Pi_{K_X}Y$.
The selected functions are uniformly bounded,
since in the free-intercept case
\[
 \sup_j\|g_{i(j)}\|_\infty
 \le\sup_j|g_{i(j)}(X_1)|+L\diam\X<\infty.
\]
As in Section~\ref{projection},
\[
 \widehat f_n(x)=\limsup_{j\to\infty}g_{i(j)}(x)
\]
belongs to $\F$ and has fitted vector
$\Pi_{K_X}Y$. This construction is jointly
Borel measurable in the data and $x$.
For $\mathcal C^B(D)$, set the fit equal to zero
on the null event of a boundary observation.
The resulting fit is a least squares minimizer
almost surely.
For the Lipschitz classes, the construction
applies to every design, including ties.

\step{Measurability of the suprema}
For $M_t$ in Appendix~\ref{small}, let $(g_i)$
be the countable family for $\B$.
If $\|g-f^*\|_n\le t$ and $t>0$, convexity gives
\[
 g_s=(1-s)g+sf^*\in\B,\qquad
 \|g_s-f^*\|_n\le(1-s)t<t
 \qquad(0<s<1).
\]
Approximating $g_s$ on the sample by members of
the countable family and then letting $s\downarrow0$
gives, almost surely,
\[
 M_t=\sup_{\substack{i\ge1\\\|g_i-f^*\|_n<t}}
       |Z_n((g_i-f^*)(X))|.
\]
For $t=0$, the supremum is zero.
The unrestricted suprema used above admit the
same countable reduction by uniform approximation
or bounded convergence, including those involving
a fixed measurable indicator.

\subsection{A selection rule with measurable loss}

Consider the classes of truths and loss regions
in \eqref{C} and \eqref{L}. Suppose that a single
selection rule has measurable loss
\[
 L_h=\|\widehat f_n-h\|_{P,A}^2
\]
under $\PP_h$ for every $h\in\G$.
The data laws have strictly positive densities
with respect to $dP^{\otimes n}(x)\,dy$ and hence
have the same null sets.

For $\epsilon>0$, choose a finite list of truths
whose span $T$ in $L^2(A,P)$ satisfies
\[
 \sup_{f\in\G}\inf_{h\in T}\|f-h\|_{P,A}
 \le\epsilon.
\]
For bounded classes, use the brackets of
Appendix~\ref{brackets} or, for interior loss
on an arbitrary convex body, the uniform net of
Appendix~\ref{minimax}. For a free intercept,
use a finite uniform net of the centered truths
$f-f(x_*)$, together with the constant function
one. Both the centered truths and the constant
function belong to $\G$. In each case, a cover
of radius $\epsilon/2$ yields the required list
by choosing a truth from each nonempty ball.

Choose a basis $h_1,\ldots,h_k$ of $T$ from
the list and let $G$ be its Gram matrix,
\[
 G_{ij}=\langle h_i,h_j\rangle_{P,A},
 \qquad
 \langle u,v\rangle_{P,A}=P(\ind_Auv).
\]
Since $0\in\G$, the inner products with the fit
can be recovered from the losses,
\[
 2\langle\widehat f_n,h_j\rangle_{P,A}
 =L_0-L_{h_j}+\|h_j\|_{P,A}^2.
\]
The orthogonal projection onto $T$ is therefore
given by
\[
 \Pi_T\widehat f_n
 =\sum_{i,j=1}^k h_i(G^{-1})_{ij}
       \langle\widehat f_n,h_j\rangle_{P,A}.
\]
Choose common Borel versions of the finitely many
coefficients and Borel representatives of the
basis functions. This gives a jointly measurable
estimator $\widetilde f_\epsilon$ that agrees with
$\Pi_T\widehat f_n$ in $L^2(A,P)$ almost surely
under every $\PP_f$, $f\in\G$.

By orthogonality,
\[
 \begin{aligned}
 \|\widetilde f_\epsilon-f\|_{P,A}^2
 &=\|\Pi_T(\widehat f_n-f)\|_{P,A}^2
   +\|f-\Pi_T f\|_{P,A}^2\\
 &\le L_f+\epsilon^2.
 \end{aligned}
\]
Consequently,
\[
 \begin{aligned}
 M_n(\G;A)
 &\le\sup_{f\in\G}
       \E_f\|\widetilde f_\epsilon-f\|_{P,A}^2\\
 &\le R_n(\G;A)+\epsilon^2.
 \end{aligned}
\]
Letting $\epsilon\downarrow0$ proves
$M_n(\G;A)\le R_n(\G;A)$.

\section*{Declaration of AI use}

The author used OpenAI's ChatGPT as an auxiliary tool
to check references, refine the exposition and review
the proofs for completeness throughout the manuscript.
ChatGPT was also used for mathematical discussions
concerning Section~\ref{lineproof} and
Appendices~\ref{moreau} and~\ref{edges}.
The author takes full responsibility for the content
of this paper.

\pdfbookmark[1]{References}{bibliography}
\begingroup
\linespread{1}\small
\setlength{\bibsep}{2.6pt plus .6pt}

\endgroup
\end{document}